\documentclass[11pt]{article}
\usepackage[utf8]{inputenc}
\usepackage[T1]{fontenc}
\usepackage{tgpagella}
\usepackage{amsmath,amssymb,amsthm,mathtools}
\usepackage{thm-restate}
\usepackage[margin=1in]{geometry}
\usepackage{tikz-cd}
\usepackage{tikz}
\usetikzlibrary{patterns,arrows.meta,decorations.pathreplacing}
\usepackage{booktabs,array}
\usepackage{enumitem}
\usepackage{xcolor}
\usepackage{microtype}
\usepackage[colorlinks=true,linkcolor=blue!50!black,citecolor=green!40!black,urlcolor=blue!50!black]{hyperref}
\usepackage{cleveref}

\hypersetup{pdftitle={The Adams spectral sequence in homotopy type theory}, pdfauthor={Arseniy Kryazhev}}

\newtheorem{theorem}{Theorem}[section]
\theoremstyle{definition}
\newtheorem{thm}[theorem]{Theorem}
\newtheorem{prp}[theorem]{Proposition}
\newtheorem{lem}[theorem]{Lemma}
\newtheorem{cor}[theorem]{Corollary}
\newtheorem{de}[theorem]{Definition}
\newtheorem{re}[theorem]{Remark}
\newtheorem{exa}[theorem]{Example}
\crefname{thm}{Theorem}{Theorems}
\crefname{prp}{Proposition}{Propositions}
\crefname{lem}{Lemma}{Lemmas}
\crefname{cor}{Corollary}{Corollaries}
\crefname{de}{Definition}{Definitions}
\crefname{re}{Remark}{Remarks}
\crefname{exa}{Example}{Examples}
\crefname{section}{Section}{Sections}
\crefname{subsection}{Section}{Sections}
\crefname{part}{Part}{Parts}
\crefname{appendix}{Appendix}{Appendices}
\crefname{subappendix}{Appendix}{Appendices}
\crefname{table}{Table}{Tables}
\crefname{figure}{Figure}{Figures}

\newcommand{\F}{\mathbb{F}_2}
\newcommand{\Fp}{\mathbb{F}_p}
\newcommand{\Pp}[1]{\mathcal{P}^{#1}}
\newcommand{\ZZ}{\mathbb{Z}}
\newcommand{\A}{\mathcal{A}}
\newcommand{\Abar}{\bar{\mathcal{A}}}
\newcommand{\Sq}[1]{\mathrm{Sq}^{#1}}
\newcommand{\rH}{\widetilde{H}}
\DeclareMathOperator{\Hom}{Hom}
\DeclareMathOperator{\Ext}{Ext}
\DeclareMathOperator{\fib}{fib}
\DeclareMathOperator{\im}{im}
\DeclareMathOperator{\coker}{coker}
\DeclareMathOperator{\ev}{ev}
\DeclareMathOperator{\pr}{pr}
\DeclareMathOperator{\exc}{exc}
\newcommand{\id}{\mathrm{id}}
\newcommand{\U}{\mathcal{U}}
\newcommand{\pto}{\to_*}
\newcommand{\trunc}[2]{\lVert #2 \rVert_{#1}}
\newcommand{\cls}[1]{\lvert #1 \rvert}
\newcommand{\pcol}{\psi^{\mathrm{col}}}
\newcommand{\prow}{\psi^{\mathrm{row}}}
\newcommand{\sgtn}{\mathbf{1}}
\newcommand{\depfun}[2]{\textstyle\prod_{#1}{#2}}
\newcommand{\tot}[2]{\textstyle\sum_{#1}{#2}}
\newcommand{\inv}{^{-1}}
\newcommand{\refl}{\mathsf{refl}}

\newcommand{\Fib}{\fib}

\newcommand{\Ztwo}{\F}

\newcommand{\ap}{\operatorname{ap}}
\newcommand{\funext}{\operatorname{funext}}
\newcommand{\ptd}[1]{\operatorname{pted}_{#1}}
\newcommand{\stee}[1]{\Sq{#1}}
\newcommand{\susp}{\Sigma}
\newcommand{\trp}[2]{\operatorname{tr}^{#1}(#2)}

\setlist{itemsep=2pt,topsep=4pt}
\newcommand{\pist}[1]{\pi_{#1}^{\mathrm{st}}}

\title{The Adams spectral sequence\\ in homotopy type theory}
\author{Arseniy Kryazhev\\ \normalsize\href{mailto:akriazhev@gmail.com}{\texttt{akriazhev@gmail.com}}}
\date{December 2026}

\begin{document}
\maketitle

\begin{abstract}
The Adams spectral sequence is the main tool for computing the stable homotopy groups of spheres. Working in homotopy type theory, we construct this spectral sequence at the prime~$2$, together with its products, and as an application, we compute the $2$-primary part of these groups through degree~$13$. To do this, we develop a computational perspective on the Steenrod algebra: we define the Steenrod squares as transgressions in the Serre spectral sequence, and find all operations in mod~$2$ cohomology and all relations between them by computing the cohomology of Eilenberg--Mac Lane spaces.
\end{abstract}

\tableofcontents

\section{Introduction}\label{s:intro}

Algebraic topology is concerned with the study of geometric spaces, such as the sphere~$S^2$, using algebraic tools. Usually, one only considers properties that are preserved by continuous deformations, such as stretching, bending and shrinking. Such a deformation is called a \emph{homotopy}, and two spaces that can be deformed into each other are said to be \emph{homotopy equivalent}. For example, a ball can be shrunk to its center, so it is homotopy equivalent to a point.

Classically, a space is defined as a set of points with an additional structure, a topology, which makes precise what it means for points to be close to each other. \emph{Homotopy type theory} (HoTT) \cite{UF} takes a different approach, in which spaces and homotopy are primitive notions. HoTT is a formal language for mathematics that is based on the type theory of Martin-L\"of, and it can be used as a foundation of mathematics in place of set theory. The basic objects of this language are \emph{types} and their elements, and one writes $x : X$ to say that $x$ is an element of the type~$X$. For any two elements $x, y : X$ there is another type, denoted by $x = y$, whose elements are the \emph{equalities} between $x$ and~$y$. The main idea of HoTT is to regard a type as a space, its elements as the points of this space, and an equality $p : x = y$ as a path from $x$ to~$y$. Just as there can be many paths between two points, there can be many equalities between two elements. Since these equalities are again elements of a type, we can compare them as well: an equality between two paths is a homotopy, i.e.\ a deformation of one path into the other. In the same way, there are equalities between homotopies, and so on.

HoTT adds two principles to type theory that reflect this idea. The \emph{univalence axiom} of Voevodsky says that equalities between two types correspond to equivalences between them. In particular, homotopy equivalent spaces are equal. \emph{Higher inductive types} allow us to define a type by generators, and these generators can be equalities as well as elements. For example, the circle is the type generated by one element and one equality between this element and itself.

Homotopy theory that is developed in this language is called \emph{synthetic homotopy theory}. The notion of homotopy is a part of the language, which often makes proofs shorter and more conceptual. Moreover, the results hold in greater generality, because HoTT can be interpreted not only in spaces, but in any $\infty$-topos \cite{Shu}. Finally, the proofs can be checked by a computer, with proof assistants such as Rocq (Coq) and Agda. On the other hand, some classical methods are not available. We can only use notions that are invariant under homotopy equivalence, and the logic is constructive, i.e.\ it does not include the law of excluded middle or the axiom of choice. This is why even well-known theorems of homotopy theory often need a new proof in HoTT.

While some spaces can be explicitly shown to be homotopy equivalent, it is not clear a priori how one could prove that certain spaces are \textit{not} equivalent. Algebraic topology puts forward the notion of an \textit{algebraic invariant} in order to achieve this. Namely, it ``naturally'' assigns algebraic objects, such as rings, to topological spaces, in a homotopy-invariant way. Thus, if such algebraic shadows of two spaces are different, one can conclude that one cannot be deformed into the other.

The central invariants of this kind in classical homotopy theory are the \emph{homotopy groups}~$\pi_n$, which assign to a space~$X$ with a basepoint the set $\pi_n(X)$ of maps $S^n \to X$, up to homotopy. On the one hand, the spheres are the simplest nontrivial spaces, and mapping out of them encapsulates the intuitive idea of measuring the holes in a space. On the other hand, the spheres are the building blocks from which any reasonable topological space can be obtained, and understanding the maps out of an arbitrary space can be reduced to understanding the maps out of these building blocks. Finally, type theory tells us that homotopy groups are concerned with equalities: the first homotopy group $\pi_1(X)$ consists of the self-equalities of the basepoint of~$X$, up to equality, and likewise the higher homotopy groups admit a description in terms of equalities of higher order. 

Despite this simple definition, homotopy groups are extremely complicated and hard to compute. In particular, even the homotopy groups of~$S^2$ are not completely known. The homotopy groups of spheres thus remain a central question of algebraic topology.
In HoTT, only homotopy groups of spheres in low dimensions have been computed so far, such as $\pi_4(S^3) \cong \ZZ/2$ \cite{Bru,LM23}.

Spectral sequences are the main computational tool in algebraic topology. In HoTT, only the most basic ones have been constructed, most notably the Serre spectral sequence for cohomology \cite{vD}. The present paper imports into HoTT the \emph{Adams spectral sequence}, the main tool for computing the homotopy groups of spheres in a certain range, called the \emph{stable homotopy groups} of spheres, or \emph{stable stems}.

So far, constructing the Adams spectral sequence in HoTT has been challenging, since HoTT lacks some of the algebraic tools and topological results that are used classically. However, recent developments, namely the proof that the homotopy groups of spheres are finitely presented \cite{BC,BLMM} and the introduction of the multiplicative structure on the Serre spectral sequence \cite{Mult}, have paved the way for the present work, which combines some preexisting approaches in a way that turns out to be just enough.

More precisely, we follow the classical route of Fomenko and Fuchs \cite[Lectures 28--30 and 34]{FF}. The input for the Adams spectral sequence is the algebra of stable operations in mod~$2$ cohomology, which is called the \emph{Steenrod algebra} and is generated by the \emph{Steenrod squares}. In HoTT, the definition of the Steenrod squares was suggested by Brunerie \cite{BruSq}, and Ljungstr\"om and W\"arn \cite{LjuWar} developed their construction using unordered joins, successfully proving their key properties: stability, the Cartan formula and the Adem relations. We construct the squares in a different way, using the multiplicative Serre spectral sequence. This perspective is more ``computational'', which suits our needs. Moreover, this gives a positive answer to two questions of \cite[\S VII]{LjuWar}: whether the Steenrod squares generate all maps between the Eilenberg--Mac Lane spaces $K(\ZZ/2,n)$, and whether the identities proved in \cite{LjuWar} generate all relations between the squares (\cref{cor:complete}). After that, we construct the Adams spectral sequence of the sphere at the prime~$2$, show that its second page consists of $\Ext$ groups over the Steenrod algebra, and prove that it converges to the $2$-primary part of the stable stems. As an application, we compute the $2$-primary part of the stable stems through degree~$13$.

\paragraph{Outline.}
\Cref{s:conv} fixes conventions, proves the K\"unneth theorem, and recalls the spectral sequence of a tower and the Serre spectral sequence of \cite{Mult}. Part~\ref{part:steenrod} defines the Steenrod squares (\cref{s:squares}) and develops the Steenrod algebra (\cref{s:borel,s:serre,s:adem}). Part~\ref{part:adams} constructs the Adams spectral sequence (\cref{s:tower,s:E2,s:convergence}), discusses its multiplicative structure (\cref{s:mult}), and carries out the computation (\cref{s:stems}). The \hyperref[part:appendix]{appendix} contains the ``boring'' proofs.

\paragraph{AI usage statement.}
Most of the results in this paper have been obtained by prompting the AI model Claude. I was hopeful about the prospects of constructing the Adams spectral sequence in HoTT after working through most of the results of Part~\ref{part:steenrod} by hand. The rest seemed like an appropriate ask for AI once it becomes sufficiently capable -- and indeed the model gracefully managed the somewhat ``dirty'' task of finishing this job. Note that this is more than a compilation of known results rebranded for constructive mathematicians: for example, our proof of convergence required creativity to avoid homology and infinite towers (\cref{s:convergence}).

My contributions are:
\begin{itemize}
    \item 
    Proving most of the theorems of Part~\ref{part:steenrod}.
    \item
    Eliciting the proofs for the remaining theorems from an AI model.
    \item
    Checking the proofs and making sure this text is written in ``human language''. Some of the AI-generated text was so good that I did not feel the need to edit anything, while a lot of other parts required rewriting from scratch.    
\end{itemize}

\subsection{Overview for a specialist}\label{ss:overview}

Much of the material in this paper is not very specific to HoTT, and a specialist in stable homotopy theory will likely recognize most of it. For such a specialist, we provide a high-level overview of the path taken in the paper, and of how working in HoTT affects it.

Two features of HoTT account for most of the differences from the classical proofs. First, all notions are homotopy invariant. A general type has neither cells nor cochains, so we work with maps into Eilenberg--Mac Lane spaces instead. For example, $H^n(X)$ is defined as the set of maps from $X$ to $K_n = K(\ZZ/2,n)$, up to homotopy. Moreover, diagrams only commute up to homotopy, and these homotopies are a part of the data. Second, the logic is constructive, so we have to avoid arguments by contradiction and infinitely many choices. For each of the main steps of the paper, \cref{tab:overview} gives a classical reference, which in most cases contains the argument that we adapt, and says which HoTT-specific considerations are relevant.

\begin{table}[!htbp]
\centering
\small
\renewcommand{\arraystretch}{1.12}
\begin{tabular}{@{}>{\raggedright}p{2.8cm}>{\raggedright}p{4.3cm}>{\raggedright\arraybackslash}p{8.4cm}@{}}
\toprule
Step & Classical reference & What is specific to HoTT \tabularnewline
\midrule
Serre spectral sequence (\cref{ss:ss}) & Products in the spectral sequence of a tower \cite{Dug1} & A type has no skeleta, so one cannot filter the base by them. The construction of \cite{Mult} uses the Whitehead towers of the mapping spaces $F_x \to K_N$ instead, where the $F_x$ are the fibers. \tabularnewline
K\"unneth theorem (\cref{thm:kunneth}) & Splitting of the mapping space $Y \to K_n$ into Eilenberg--Mac Lane spaces \cite{Thom57} & The type $Y$ does not need to have cells: the proof only uses homotopy groups and Whitehead's theorem, which holds in HoTT for truncated types, such as $Y \to K_n$. \tabularnewline
Steenrod squares (\cref{de:sq}) & Transgression in the path fibration of $K_n$ \cite[28.4, 29.2]{FF} & Only the proof of the transgression lemma (\cref{lem:transgression}). Classically, one describes the transgression through $H^\bullet(E,F)$, which needs a filtration of the total space~$E$. We use naturality and a universal example instead. \tabularnewline
Cohomology of $K_n$ (\cref{thm:serre}) & Borel's theorem \cite{Zeeman58} and induction on~$n$ \cite[30.3]{FF} & The argument of \cite{Zeeman58} is already constructive, once the generators and their transgressions are given explicitly. \tabularnewline
Cartan formula, Adem relations (\cref{s:adem}) & Reduction to $K_m \wedge K_n$ and to products of $\mathbb{RP}^\infty$ \cite[29.3, 30.5]{FF}, \cite{BM} & Only that we need \cref{thm:serre} first, because the K\"unneth theorem needs that $H^\bullet(K_n)$ is of finite type. \tabularnewline
\midrule
Adams tower (\cref{de:tower}) & Tower of spaces in the stable range, without spectra \cite[34.1]{FF} & An infinite tower would require infinitely many choices. We fix a number~$K$ and work in internal degrees $t \le K$, so that finitely many choices are enough. \tabularnewline
Second page (\cref{thm:E2}) & $E_2 = \Ext_\A(\F,\F)$ \cite[34.4]{FF} and comparison of two towers \cite[34.7]{FF} & We can only prove that a tower exists, and cannot pick one. Thus, we define the pages in such a way that they do not depend on the tower (\cref{ss:choices}). \tabularnewline
Homotopy groups from cohomology (\cref{lem:W,lem:A,lem:B}) & Universal coefficient theorem and Hurewicz theorem modulo a class of groups \cite[34.6]{FF} & HoTT has no universal coefficient theorem so far \cite{vD,CS}. We use only that in the bottom degree, $H^n(X) \cong \Hom(\pi_n(X),\F)$ by representability. In general, we go up the Postnikov tower of the target: a composite $A_r \to \cdots \to A_0 \to B$ is zero on~$\pi_n$ if all the maps $A_{i+1} \to A_i$ are zero in mod~$2$ cohomology, the homotopy groups of~$B$ are finite $2$-groups, and $r$ is large enough. \tabularnewline
Convergence (\cref{thm:convergence}) & Reduction to finite homotopy groups by means of the cofiber of~$2^k$ \cite[Thm.~5.47]{HatcherSS} & Our towers are finite, so we need an explicit bound: the elements of filtration $\ge 2k(n+1)$ in the $n$th stable stem are divisible by~$2^k$. \tabularnewline
Products (\cref{thm:mult}) & Composition pairing \cite{Moss68}, \cite[\S 5.6]{Rog12} and smash product pairing \cite[Thm.~2.3.3]{Rav} & A pairing of towers has to come with homotopies, and with homotopies between them, and for smash products these are hard to construct. We use the tower of all maps between two Adams towers, because its evaluation pairing comes with all these homotopies by definition. \tabularnewline
Stable stems (\cref{s:stems}) & $\Ext$, products and a few differentials \cite[\S 5.2]{HatcherSS}, \cite[Ch.~3]{Rav} & Nothing changes through degree~$13$, nor for $d_2(h_4) = h_0h_3^2$. The next differentials need tools that have not been developed in HoTT so far (\cref{re:expensive}). \tabularnewline
\bottomrule
\end{tabular}
\caption{The main steps of the paper: classical references, and what is specific to HoTT.}
\label{tab:overview}
\end{table}

\subsection{Formalization}\label{ss:formalization}

See the repository \url{https://github.com/BorelConstruction/HoTT-ASS} for the formalization status.

\section{Preliminaries}\label{s:conv}

We work in book HoTT \cite{UF}, i.e.\ Martin-L\"of type theory with univalence and higher inductive types, and use the notation of \cite{UF} and \cite{Mult}. In particular, a pointed map $f : (X,x_0) \pto (Y,y_0)$ comes with a path $\ptd{f} : f(x_0) = y_0$, called its \emph{pointing}. This section fixes conventions and recalls the spectral sequence of a tower and the Serre spectral sequence of \cite{Mult} in the form in which we use it. Technical proofs are in the appendix.

\subsection{Linear algebra}\label{ss:linalg}

\begin{de}\label{de:basis}
Let $V$ be a vector space over a field $k$. A finite list $v_1, \ldots, v_d$ of elements of $V$ is called a \emph{basis} of $V$ if the linear map $k^d \to V$, $(c_1, \ldots, c_d) \mapsto c_1v_1 + \cdots + c_dv_d$, is bijective. A vector space is said to be \emph{finite-dimensional} if it merely has a basis, and \emph{basised}\footnote{While grammatically questionable, this term avoids confusion with ``based'' as ``provided with a basepoint''.} if a basis is given. By a basis of a graded vector space $V = (V^n)_{n \in \ZZ}$ (such as $H^\bullet(X)$) we mean a basis of each~$V^n$.
\end{de}

\begin{re}[{Decidable equality}]\label{re:deceq}
Let $k$ be a field with decidable equality, i.e.\ in which every element is $0$ or invertible, such as $\F$. Then every basised vector space over $k$ has decidable equality, because an element is determined by its coordinates.
\end{re}

All vector spaces in this paper will be over $\F$.

The following facts are proved as in any linear algebra textbook, by Gaussian elimination, which only uses that every element of $\F$ is $0$ or invertible.

\begin{lem}[Linear algebra]\label{lem:linalg}
Let $f : V \to W$ be a linear map between basised vector spaces.
\begin{enumerate}[label=(\alph*)]
\item The spaces $\ker f$, $\im f$ and $\coker f$ are basised.
\item Any two bases of $V$ have the same number of elements, which is called the \emph{dimension} $\dim V$. Thus, $\dim V$ is defined whenever $V$ is finite-dimensional. Moreover $\dim V = \dim\ker f + \dim\im f$ (rank--nullity), and if $\dim V = \dim W$, then $f$ is injective if and only if it is surjective.
\end{enumerate}
\end{lem}

An abelian group of exponent~$2$ is a vector space; in particular so is $H^n(X)$ for every type~$X$. A statement such as ``this linear map is an isomorphism'' is a proposition, so in proving it we may choose bases of finite-dimensional spaces, as well as representatives of cohomology classes, linear orders on finite sets, and other data that merely exist. We will do this without further comment.

\subsection{Cohomology}\label{ss:recollections}

Throughout, cohomology has coefficients in $\F$ unless said otherwise. Recall that to an abelian group $A$ and $m \ge 0$ one can functorially assign an $(m-1)$-connected and $m$-truncated space $K_m(A)$ whose $\pi_m$ is isomorphic to $A$~\cite{LF14}. $K_m(A)$ is called an \emph{Eilenberg--Mac Lane space}. We put $K_m :\equiv K_m(\Ztwo)$, and define the cohomology groups via $H^m(X) :\equiv \trunc{0}{X \to K_m}$ and $\rH^m(X) :\equiv \trunc{0}{X \pto K_m}$. See \cite{LjuMor} for a detailed overview of cohomology.

We write $e_n \in H^n(K_n)$ for the class of $\id_{K_n}$ and $\sigma_m : K_m(A) \xrightarrow{\sim} \Omega K_{m+1}(A)$ for the standard pointed equivalences, as in \cite[\S 4]{Mult}.

\begin{re}\label{re:reduced}
    We identify $\rH^m(X)$ with $H^m(X)$ for any pointed type $X$ and $m \geq 1$. This is justified by the fact that forgetting the pointing is a bijection $\rH^m(X) \to H^m(X)$. It is surjective because $K_m$ is connected, so that every $f : X \to K_m$ merely admits a pointing $f(\ast) = \ast$. It is injective because two pointed maps with the same underlying map $f$ and pointings $p$, $p'$ are equal as soon as the loop $p \cdot p'^{-1}$ at $f(\ast)$ is the value at~$\ast$ of a self-homotopy of~$f$. For $m \geq 2$ the constant self-homotopy will do, since every such loop is merely trivial, $K_m$ being $1$-connected. For $m = 1$, since $\F$ is abelian, note that every loop at the basepoint of $K_1$ is the value at the basepoint of a self-homotopy of $\id_{K_1}$ \cite{BvDR}. Whiskering it with $f$ gives a self-homotopy of $f$ with the required value.
\end{re}

\begin{lem}[Pointed maps into Eilenberg--Mac Lane spaces]\label{lem:W}
    Let $m \geq 1$, let $M$ be a pointed $(m-1)$-connected type, and let $A$ be an abelian group. Then the type $M \pto K_m(A)$ is a set, and $h \mapsto h_*$ is a bijection
    $$(M \pto K_m(A)) \xrightarrow{\sim} \Hom(\pi_m M, A),$$ which is additive and natural in $M$. For $A = \F$, it is an isomorphism $\rH^m(M) \cong \Hom(\pi_m M, \F)$. In particular:
    \begin{enumerate}
        \item Two pointed maps $M \pto K_m(A)$ are equal as soon as they induce the same homomorphism on $\pi_m$, and the type of such equalities is a proposition.
        \item The equivalences $\sigma_m$ are natural: for every homomorphism $h : A \to A'$ we have $\Omega K_{m+1}(h) \circ \sigma_m = \sigma_m \circ K_m(h)$ as pointed maps, since both sides induce $h$ on $\pi_m$ (for $m = 0$ this holds by construction).
        \item For $m \geq 1$, $H^m(K_m) \cong \rH^m(K_m) \cong \Hom(\Ztwo,\Ztwo) = \{0, \id\}$ (Remark~\ref{re:reduced}), and $e_m$ corresponds to $\id$.
    \end{enumerate}
\end{lem}
\begin{proof}
We have a chain of equivalences:
\[
(M \pto K_m(A)) \simeq (\trunc{m}{M} \pto K_m(A)) \simeq \Hom(\pi_m \trunc{m}{M}, A) = \Hom(\pi_m M, A).
\]
Here the first one is by the universal property of $\trunc{m}{M}$. The second one holds by \cite[Cor.~11 and~12]{Warn} (see also \cite{BvDR}), because $\trunc{m}{M}$ is $(m-1)$-connected and $m$-truncated. The composite sends $h$ to $h_*$. It is additive, because the addition of $K_m(A)$ induces the addition of $\pi_m(K_m(A)) \cong A$.
\end{proof}

This is the only ``universal coefficient theorem'' used in this paper: it concerns the bottom degree, where it is a consequence of representability.

For $x = \cls{a} \in H^m(X)$ and $x' = \cls{a'} \in H^{m'}(X)$, the class $x \smile x' :\equiv \cls{\lambda v.\, \mu(a(v), a'(v))} \in H^{m+m'}(X)$ is called the \emph{cup product} of $x$ and~$x'$, and we also denote it by $xx'$. Here $\mu : K_m \times K_{m'} \to K_{m+m'}$ is the cup product map of \cite{LjuMor}; we also write $w \smile z$ for $\mu(w,z)$. The map $\mu$ is pointed in each variable \cite[Prop.~25]{LjuMor}, i.e.\ $w \smile \ast = \ast$ for all $w : K_m$, and $\ast \smile z = \ast$ for all $z : K_{m'}$. The cup product makes $H^\bullet(X)$ a graded commutative ring, and $\rH^\bullet(X)$ a module over it. The degree of a class $x$ is denoted by~$|x|$.

\subsection{The K\"unneth theorem}\label{ss:kunneth}

We formulate and prove that the cohomology ring functor behaves ``multiplicatively''. Note that no hypothesis on $X$ is needed.

\begin{thm}[K\"unneth]\label{thm:kunneth}
Let $X, Y$ be types and $n \ge 0$, and assume $H^q(Y)$ is finite-dimensional for $q \le n$. Then the cross product
\[
\times : \bigoplus_{p+q=n} H^p(X) \otimes H^q(Y) \longrightarrow H^n(X \times Y), \qquad x \otimes y \mapsto x \times y :\equiv \pr_1^*(x) \smile \pr_2^*(y),
\]
is an isomorphism, and $(x \times y)(x' \times y') = xx' \times yy'$.
\end{thm}

So if $H^q(Y)$ is finite-dimensional for all $q$, the cross product is an isomorphism of rings $H^\bullet(X) \otimes H^\bullet(Y) \cong H^\bullet(X \times Y)$. Here, we regard the left-hand side as a ring by
\[
(x \otimes y)(x' \otimes y') :\equiv (-1)^{|y||x'|}\, xx' \otimes yy',
\]
and in our case there are no signs due to working mod 2.

In \cite[\S 5.1]{Mult} this theorem was anticipated as a consequence of the multiplicative spectral sequence machinery (see \cref{re:kunnethSS}), but in fact, the formula has a ``space-level'' manifestation:

\begin{lem}[Splitting]\label{lem:splitting}
    Let $Y$ be a type and $n \ge 0$. Assume $H^q(Y)$, for $q \le n$, has dimension $d_q < \infty$. Then the types $Y \to K_n$ and $\prod_{q=0}^{n} K_{n-q}^{d_q}$ are merely equivalent.

    More explicitly, let $y_{q,1}, \ldots, y_{q,d_q}$ be a basis of $H^q(Y)$, with representatives $\hat y_{q,j} : Y \to K_q$, for $q \le n$. Then the map
    \[
    S : \prod_{q=0}^{n} K_{n-q}^{d_q} \longrightarrow (Y \to K_n), \qquad (z_{q,j})_{q,j} \longmapsto \lambda v.\, \textstyle\sum_{q,j} z_{q,j} \smile \hat y_{q,j}(v),
    \]
    is an equivalence.
\end{lem}

Classically, this splitting is a theorem of Thom \cite{Thom57}. For $Y = \mathbb{RP}^\infty$, with the powers of the generator as basis, it is \cite[Lemma~15]{LjuWar}, where it is proved by induction on $n$ from the Thom isomorphism $(\mathbb{RP}^\infty \to K_n) \simeq (\mathbb{RP}^\infty \pto K_{n+1})$.

\begin{proof}[Proof of the K\"unneth formula, assuming \cref{lem:splitting}]
Choose bases $y_{q,j}$ of the $H^q(Y)$ and representatives $\hat y_{q,j}$ as in \cref{lem:splitting}; then $S$ is an equivalence. Consequently
\[
\begin{aligned}
H^n(X \times Y) &= \trunc{0}{X \times Y \to K_n} \cong \trunc{0}{X \to (Y \to K_n)}\\
&\cong \trunc{0}{X \to \textstyle\prod_q K_{n-q}^{d_q}} \cong \bigoplus_{p+q=n} H^p(X) \otimes H^q(Y),
\end{aligned}
\]
using that $\trunc{0}{-}$ commutes with finite products. Following $x \otimes y_{q,j}$, with $x = \cls{\hat x}$, back through these isomorphisms gives $\cls{\lambda(u,v).\, \hat x(u) \smile \hat y_{q,j}(v)} = x \times y_{q,j}$. Indeed, $x \otimes y_{q,j}$ corresponds to the map $X \to \prod_q K_{n-q}^{d_q}$ with component $\hat x$ at $(q,j)$ and the constant map at~$\ast$ elsewhere, and in the sum defining $S$ these other components contribute $\ast \smile \hat y_{q',j'}(v) = \ast$.
\end{proof}

\begin{proof}[Proof of \cref{lem:splitting}]
We use the notation of the previous proof with the basis $y_{\bullet, \bullet}$. To show that $S$ is an equivalence, we want to invoke the truncated Whitehead theorem \cite[Thm.~8.8.3]{UF}. For this, we need to prove that $S$ induces isomorphisms on all homotopy groups, for every choice of a basepoint~$a$ of the domain. Since $S$ is clearly an additive map of group spaces, it is enough to consider the case $a = 0$.

On the source, only the factor $K_k^{d_{n-k}}$ contributes to $\pi_k$, so $\pi_k$ of the source is $\F^{d_{n-k}}$. On the target, $\pi_k(Y \to K_n) = \trunc{0}{Y \to \Omega^k K_n} \cong H^{n-k}(Y)$, using the equivalences~$\sigma$. Since the cup product is compatible with $\sigma$ in the first variable \cite[Lemma~4.1]{Mult}, the map $S_*$ on $\pi_k$ is $\F^{d_{n-k}} \to H^{n-k}(Y)$, $(c_j)_j \mapsto \sum_j c_j\, y_{n-k,j}$. This is bijective because the $y_{n-k,j}$ form a basis.
\end{proof}

There is also a reduced version of the cross product and the Kunneth formula.
Let $A, B$ be pointed, let $i : A \vee B \to A \times B$ be the inclusion, and let $\rho : A \times B \to A \wedge B$ be the canonical map. The long exact sequence of reduced cohomology groups of the cofiber sequence
$$A \vee B \to A \times B \xrightarrow{\rho} A \wedge B$$
splits into short exact sequences, because $i^*$ has a section. Indeed, the maps $A \to A \vee B$ and $B \to A \vee B$ give rise to an isomorphism $\rH^\bullet(A \vee B) \cong \rH^\bullet(A) \oplus \rH^\bullet(B)$, under which the section is $(a,b) \mapsto \pr_1^*a + \pr_2^*b$. Thus, $\rho^* : \rH^n(A \wedge B) \to \rH^n(A \times B)$ is injective for $n \ge 1$, and its image is $\ker i^*$.

\begin{de}
For $a \in \rH^p(A)$ and $b \in \rH^q(B)$ with $p + q \ge 1$, define $a \wedge b \in \rH^{p+q}(A \wedge B)$ as the preimage of $a \times b$ under $\rho^*$.
\end{de}
This makes sense, because $a \times b \in \ker i^*$: a class $b \in \rH^q(B)$ restricts to $0$ on the base point of $B$, so $\pr_2^*b$ restricts to $0$ on $A$, and hence so does $a \times b = \pr_1^*a \smile \pr_2^*b$. Likewise $a \times b$ restricts to $0$ on $B$.

\begin{cor}[Reduced version]\label{cor:smashkunneth}
Let $n \ge 1$, and let $H^q(B)$ be finite-dimensional for $q \le n$. Then the reduced cross product
\[
\bigoplus_{p+q=n} \rH^p(A) \otimes \rH^q(B) \longrightarrow \rH^n(A \wedge B), \qquad a \otimes b \longmapsto a \wedge b,
\]
is an isomorphism.
\end{cor}
\begin{proof}
Consider the following diagram:
\[
\begin{tikzcd}[column sep=1.15em, row sep=2.1em, ampersand replacement=\&]
0 \arrow[r] \& \displaystyle\bigoplus_{p+q=n} \rH^p(A) \otimes \rH^q(B) \arrow[r] \arrow[d, "a \otimes b \,\mapsto\, a \wedge b"'] \& \displaystyle\bigoplus_{p+q=n} H^p(A) \otimes H^q(B) \arrow[r] \arrow[d, "\times"', "\cong"] \& H^n(A) \oplus H^n(B) \arrow[r] \arrow[d, equal] \& 0 \\
0 \arrow[r] \& \rH^n(A \wedge B) \arrow[r, "\rho^*"] \& H^n(A \times B) \arrow[r, "i^*"] \& H^n(A) \oplus H^n(B) \arrow[r] \& 0
\end{tikzcd}
\]
The lower row is the short exact sequence from above, since $\rH^n(A \vee B) \cong H^n(A) \oplus H^n(B)$. The upper right map is $x \otimes y \mapsto (y|_\ast\,x,\ x|_\ast\,y)$. Here $x|_\ast$ and $y|_\ast$ are the restrictions of $x$ and $y$ to the base points. They lie in $H^\bullet(\ast) = \F$, i.e.\ they are scalars, and they are~$0$ for classes of positive degree. The upper row is exact, because $H^\bullet(A)$ is the direct sum of $\rH^\bullet(A)$ and the multiples of $1 \in H^0(A)$, and similarly for~$B$. The left square commutes by the definition of $a \wedge b$, and the right one because $i^*(x \times y) = (y|_\ast\,x,\ x|_\ast\,y)$. The map in the middle is an isomorphism by \cref{thm:kunneth}, and hence so is the map on the left.
\end{proof}

\begin{cor}\label{cor:RPinfty}
$H^\bullet(K_1^N) \cong \F[x_1, \ldots, x_N]$ with $|x_i| = 1$.
\end{cor}
\begin{proof}
$K_1 \simeq \mathbb{RP}^\infty$ \cite{BRrp} and $H^\bullet(\mathbb{RP}^\infty) \cong \F[x]$ \cite{LjuMor}; iterate \cref{thm:kunneth}.
\end{proof}

\begin{re}[The spectral sequence proof]\label{re:kunnethSS}
The plan of \cite[\S 5.1]{Mult}, using the Serre spectral sequence of the constant family $\lambda\_.\,Y$ over $X$, also works. Naturality along $X \to \sgtn$ and the Leibniz rule show that all differentials vanish, and multiplicative convergence identifies $E_\infty = E_1 \cong \bigoplus_{p+q=n} H^p(X) \otimes H^q(Y)$ with $H^n(X \times Y)$ via the cross product.
\end{re}

\subsection{Towers and their spectral sequences}\label{ss:towerss}

We review how spectral sequences are constructed in HoTT. For reference, see \cite[\S 3.2]{Mult}, \cite{Shulman13} and \cite[Ch.~5]{vD}. We assume basic familiarity with spectral sequences: exact couples, differentials, convergence etc. See the above sources, or \cite[Ch.~3]{FF}, \cite{HatcherSS} and \cite[Part~I]{McC} for a classic textbook account.

A sequence of pointed types and pointed maps
\[
\cdots \to W_{q+1} \xrightarrow{\ t_q\ } W_q \to \cdots, \qquad q \in \ZZ,
\]
is called a \emph{tower}, and the maps $t_q$ are called its \emph{structure maps} \cite[Def.~3.21]{Mult}. Let $F_q :\equiv \fib(t_q)$ be the fiber of $t_q$. To each fiber sequence $F_q \to W_{q+1} \to W_q$ we can assign a long exact sequence of homotopy groups \cite[\S 8.4]{UF},
\[
\cdots \to \pi_n(F_q) \xrightarrow{\ k\ } \pi_n(W_{q+1}) \xrightarrow{\ i\ } \pi_n(W_q) \xrightarrow{\ j\ } \pi_{n-1}(F_q) \to \cdots,
\]
where $i :\equiv (t_q)_*$, the map $k$ is induced by the inclusion of the fiber, and $j$ is the boundary map.

(Assume that all the $\pi_n(F_q)$ are abelian groups, to avoid discussing corner cases in low degrees. This holds, for instance, if every $F_q$ is a loop space $\Omega Z_q$ with $\pi_1(Z_q)$ abelian, and it holds for all towers in this paper.)

Together, these sequences form an exact couple, and its spectral sequence \cite[\S\S 5.2--5.3]{vD} is called the \emph{spectral sequence of the tower}. Its first page consists of the homotopy groups of the fibers, $E_1 = \pi_n(F_q)$ for $n \ge 0$, with $d_1 :\equiv j \circ k : \pi_n(F_q) \to \pi_n(W_{q+1}) \to \pi_{n-1}(F_{q+1})$.

The later pages are subquotients of the first.
The whole mechanism can be read off the following grid of interlocking exact sequences:

\[
\begin{tikzcd}[column sep=1.5em, row sep=1.7em, ampersand replacement=\&, les/.style={line width=1.1pt, -{Straight Barb[length=2.6pt, width=5.5pt]}}]
\& \vdots \arrow[d] \& \& \vdots \arrow[d] \& \& \vdots \arrow[d] \& \\
\cdots \arrow[r] \& \pi_{n+1}(W_{q+1}) \arrow[r, "j"] \arrow[d, les, "i"'] \& \pi_n(F_{q+1}) \arrow[r, "k"] \& \pi_n(W_{q+2}) \arrow[r, "j"] \arrow[d, "i"'] \& \pi_{n-1}(F_{q+2}) \arrow[r, "k"] \& \pi_{n-1}(W_{q+3}) \arrow[r] \arrow[d, "i"'] \& \cdots \\
\cdots \arrow[r] \& \pi_{n+1}(W_q) \arrow[r, les, "j"] \arrow[d, "i"'] \& \pi_n(F_q) \arrow[r, les, "k"] \& \pi_n(W_{q+1}) \arrow[r, "j"] \arrow[d, les, "i"'] \& \pi_{n-1}(F_{q+1}) \arrow[r, "k"] \& \pi_{n-1}(W_{q+2}) \arrow[r] \arrow[d, "i"'] \& \cdots \\
\cdots \arrow[r] \& \pi_{n+1}(W_{q-1}) \arrow[r, "j"] \arrow[d] \& \pi_n(F_{q-1}) \arrow[r, "k"] \& \pi_n(W_q) \arrow[r, les, "j"] \arrow[d] \& \pi_{n-1}(F_q) \arrow[r, les, "k"] \& \pi_{n-1}(W_{q+1}) \arrow[r] \arrow[d, les] \& \cdots \\
\& \vdots \& \& \vdots \& \& \vdots \&
\end{tikzcd}
\]
Here the paths down-right-right-down-\ldots{} are exact; the thick one is the long exact sequence of $F_q \to W_{q+1} \to W_q$. The differentials work as follows. For $r \ge 1$ let $i^{r-1}$ be the composite of $r-1$ of the maps~$i$. Consider the diagram
\[
\begin{tikzcd}[column sep=2.6em, row sep=1.9em, ampersand replacement=\&]
\& \& \pi_n(W_{q+r}) \arrow[r, "j"] \arrow[d, "i^{r-1}"] \& \pi_{n-1}(F_{q+r}) \\
\pi_{n+1}(W_q) \arrow[r, "j"] \arrow[d, "i^{r-1}"'] \& \pi_n(F_q) \arrow[r, "k"'] \arrow[urr, dashed, bend left=48, "d_r"] \& \pi_n(W_{q+1}) \& \\
\pi_{n+1}(W_{q-r+1}). \& \& \&
\end{tikzcd}
\]
The differential $d_1$ is ``right-right''. For $r \ge 2$, the differential $d_r$ then is determined on elements whose images under ``right-(up $r-2$ times)-right'' are zero; it is defined by lifting the image ``right-(up $r-2$ times)'' up one more time, using exactness, and then going right. The elements that get mapped to zero this way can be lifted up one more time, again by exactness. Restricting to these elements allows us to continue in a similar way, in the limit getting elements that lift up indefinitely, such as the elements in the image of $\pi_n(\lim_r W_{q+r})$. This is why we restrict to kernels; additionally, quotienting helps us account for ambiguities in the above process, and we end up with a sequence of groups, each of which is the homology of the previous one. Formally, we capture this as follows.
Put
\[
Z_r :\equiv k\inv(\im i^{r-1}), \qquad B_r :\equiv j(\ker i^{r-1}), \qquad E_r :\equiv Z_r/B_r, \qquad d_r :\equiv j \circ (i^{r-1})\inv \circ k.
\]
Then $B_r \subseteq B_{r+1} \subseteq Z_{r+1} \subseteq Z_r$, the relation $d_r$ is a well defined homomorphism on $E_r$, and $E_{r+1} \cong \ker d_r/\im d_r$. All of this is the usual algebra of exact couples \cite[\S\S 5.2--5.3]{vD}, \cite[Prop.~3.24]{Mult}. A family of pointed maps $W_q \to W'_q$ that commute with the structure maps is called a \emph{map of towers} $W_\bullet \to W'_\bullet$. It induces maps of the fibers and of the long exact sequences, hence a map of spectral sequences that commutes with all $d_r$ \cite[Prop.~3.35]{Mult}.

\begin{re}[The dual spectral sequence]\label{re:dualss}
Let $W$ be the colimit of the tower, for $q \to -\infty$. The spectral sequence of the tower has signature
\[
E_1 = \pi_n(F_q) \Longrightarrow \pi_{n+1}(W),
\]
and it converges if the $t_q$ are equivalences for all sufficiently small~$q$ and, for every~$n$, the group $\pi_n(W_q)$ vanishes for all sufficiently large~$q$ \cite[Prop.~3.29]{Mult}. Notice that the construction can be dualized: take cohomology in place of homotopy groups and cofibers in place of fibers. All we used were the exact sequences of $\pi_\bullet$ associated to the fiber sequences; thus, everything will also work with the exact sequences of $H^\bullet$ associated to cofiber sequences. Let $C_q$ be the cofiber of $t_q : W_{q+1} \to W_q$. The long exact sequences
\[
\cdots \to \rH^n(C_q) \to \rH^n(W_q) \xrightarrow{\ t_q^*\ } \rH^n(W_{q+1}) \to \rH^{n+1}(C_q) \to \cdots
\]
form an exact couple as well. Its spectral sequence has signature
\[
E^1_{q,n} = \rH^n(C_q) \Longrightarrow \rH^n(W), \qquad d^r : E^r_{q,n} \to E^r_{q-r,n+1},
\]
where $d^1$ is the composite $\rH^n(C_q) \to \rH^n(W_q) \to \rH^{n+1}(C_{q-1})$. We write the page number as an upper index and the bidegree as lower indices, to distinguish this spectral sequence from the previous one. It converges if the $t_q$ are equivalences for all sufficiently small~$q$ and, for every~$n$, the group $\rH^n(W_q)$ vanishes for all sufficiently large~$q$.
\end{re}

\subsection{The Serre spectral sequence}\label{ss:ss}

Let $F : X \to \U$ be a type family with total space $E :\equiv \tot{x:X}{F_x}$. The Serre spectral sequence relates the cohomology of~$E$ to the cohomology of~$X$ and of the fibers~$F_x$. It has signature
\[
E_1^{p,q} = H^p(X;\lambda x.\,H^q(F_x)) \Longrightarrow H^{p+q}(E), \qquad d_r : E_r^{p,q} \to E_r^{p+r+1,q-r},
\]
where $H^p(X;A) :\equiv \trunc{0}{\depfun{x:X}{K_p(A_x)}}$ for a family $A$ of abelian groups over~$X$. Note that our $E_r$ is $E_{r+1}$ in the classical indexing. If the family is not clear from the context, we write $E_r^{p,q}(X,F)$ for $E_r^{p,q}$. In HoTT, this spectral sequence was constructed in~\cite[\S 5.4]{vD}, and its products were constructed in~\cite{Mult}.

\paragraph{The tower.}
The Serre spectral sequence comes from a tower of connected covers.

\begin{de}[Connected covers]\label{de:cover}
Let $Y$ be a pointed type and $t \ge 0$. The fiber of the map $Y \to \trunc{t-1}{Y}$ is called the \emph{$(t-1)$-connected cover} of~$Y$ and is denoted by~$Y^t$.
\end{de}

By the long exact sequence of homotopy groups, $Y^t$ has the same homotopy groups as $Y$ in degrees $\ge t$, and its homotopy groups in degrees $< t$ are trivial. The connected covers form a tower
\[
\cdots \to Y^{t+1} \to Y^t \to \cdots \to Y^1 \to Y^0 \simeq Y,
\]
which is called the \emph{Whitehead tower} of~$Y$. By the long exact sequence again, for $t \ge 1$ the only nontrivial homotopy group of the fiber of $Y^{t+1} \to Y^t$ is $\pi_t(Y)$, in degree $t-1$: this fiber is the Eilenberg--Mac Lane space $K_{t-1}(\pi_t(Y))$.

Now let $N$ be larger than all degrees that we are interested in, and for $x : X$ consider the type $Y_x :\equiv (F_x \to K_N)$, pointed by the constant map. Its homotopy groups are the cohomology groups of~$F_x$: we have $\pi_{N-q}(Y_x) \cong H^q(F_x)$. The Serre spectral sequence is the spectral sequence (\cref{ss:towerss}) of the tower on the left-hand side of the following picture, which is the product over $x : X$ of the Whitehead towers of the types~$Y_x$:
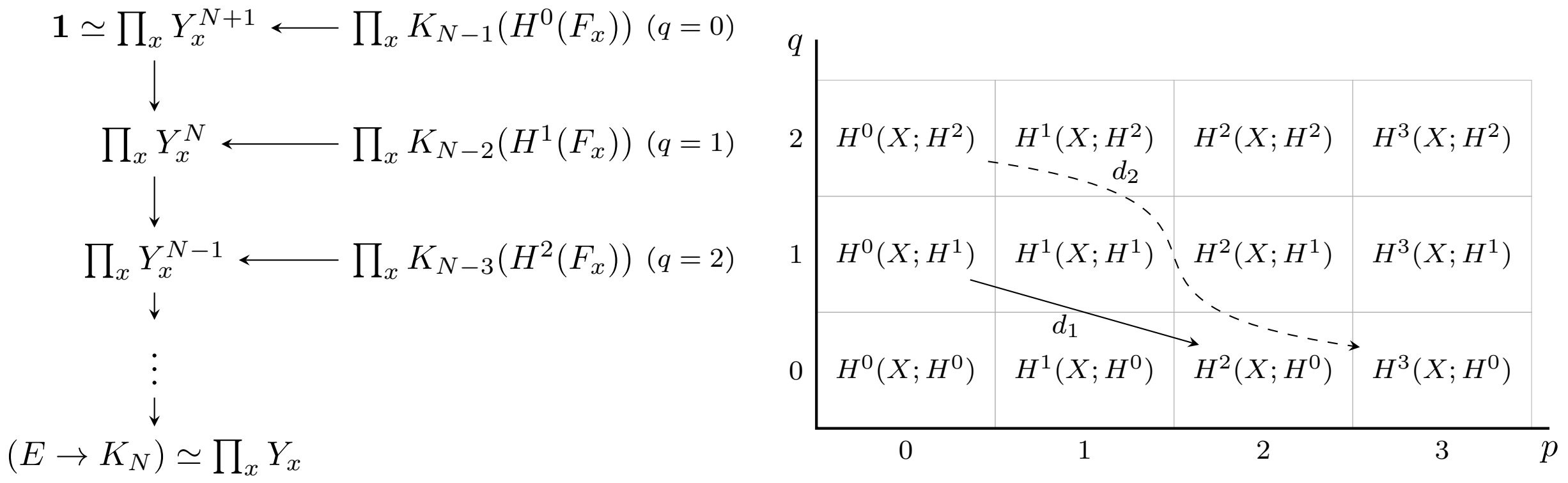
\begin{center}
\begin{tikzpicture}[x=1cm, y=1.2cm, >=stealth, every node/.style={font=\small}]
  \node (s) at (0,3) {$\sgtn \simeq \depfun{x}{Y_x^{N+1}}$};
  \node (a0) at (0,2) {$\depfun{x}{Y_x^N}$};
  \node (a1) at (0,1) {$\depfun{x}{Y_x^{N-1}}$};
  \node (d) at (0,0.15) {$\vdots$};
  \node (e) at (0,-0.7) {$(E \to K_N) \simeq \depfun{x}{Y_x}$};
  \draw[->] (s) -- (a0); \draw[->] (a0) -- (a1); \draw[->] (a1) -- (d); \draw[->] (d) -- (e);
  \node (k0) at (3.5,3) {$\depfun{x}{K_{N-1}(H^0(F_x))}$};
  \node (k1) at (3.5,2) {$\depfun{x}{K_{N-2}(H^1(F_x))}$};
  \node (k2) at (3.5,1) {$\depfun{x}{K_{N-3}(H^2(F_x))}$};
  \draw[->] (k0) -- (s); \draw[->] (k1) -- (a0); \draw[->] (k2) -- (a1);
  \foreach \q in {0,1,2} {\node at (5.55,3-\q) {\scriptsize ($q = \q$)};}
  \begin{scope}[shift={(6.85,0.05)}, x=1.85cm]
    \foreach \p in {0,...,3} {\foreach \q in {0,1,2} {\draw[gray!60, very thin] (\p,\q-0.5) rectangle ++(1,1); \node at (\p+0.5,\q) {\scriptsize $H^{\p}(X;H^{\q})$};}
      \node[below] at (\p+0.5,-0.5) {\scriptsize $\p$};}
    \foreach \q in {0,1,2} {\node[left] at (0,\q) {\scriptsize $\q$};}
    \draw[thick] (0,2.85) -- (0,-0.5) -- (4.1,-0.5);
    \node[below] at (4.1,-0.5) {$p$};
    \node[left] at (0,2.8) {$q$};
    \draw[->] (0.86,0.78) -- node[below, pos=.42, inner sep=2pt] {\scriptsize $d_1$} (2.14,0.22);
    \draw[->, dashed] (0.96,1.8) .. controls (2.75,1.4) and (1.25,0.6) .. node[above right, pos=.17, inner sep=1.5pt] {\scriptsize $d_2$} (3.04,0.2);
  \end{scope}
\end{tikzpicture}
\end{center}
The tower ends at $\depfun{x}{Y_x} \simeq (E \to K_N)$, whose homotopy groups are the cohomology groups of~$E$, and it starts with a contractible type, because the types $Y_x$ are $N$-truncated. The second column consists of the fibers of the structure maps. They are products of Eilenberg--Mac Lane spaces, and their homotopy groups are the cohomology groups of~$X$ with coefficients in the groups $H^q(F_x)$:
\[
E_1^{p,q} = \pi_{N-p-q-1}\bigl(\depfun{x}{K_{N-q-1}(H^q(F_x))}\bigr) \cong H^p(X;\lambda x.\,H^q(F_x)).
\]
In other words, each of these fibers gives us one row of the first page. This is the right-hand side of the picture, where we write $H^q$ for the family $\lambda x.\,H^q(F_x)$. The differential~$d_r$ goes $r$ stages up in the tower, and thus $r$ rows down on the page. We draw $d_2$ as a dashed arrow, because it is only defined on the second page.

The choice of~$N$ does not matter, as long as $N$ is large enough. For the details of this construction, see \cref{s:natproofs}.

\paragraph{What we will use.}
Recall from \cref{ss:towerss} that $E_r^{p,q} = Z_r^{p,q}/B_r^{p,q}$, where $B_r^{p,q} \subseteq Z_r^{p,q}$ are subgroups of~$E_1^{p,q}$. We will use the following facts, which are proved in \cite[\S 3.2 and Thm.~4.7]{Mult}. We omit all signs, because we work mod~$2$.
\begin{enumerate}
    \item[(E1)] $E_1^{p,q} = 0$ if $p < 0$ or $q < 0$.
    \item[(E2)] By~(E1), no differential hits the column $p = 0$, i.e.\ $B_r^{0,q} = 0$. Thus, $E_r^{0,q} = Z_r^{0,q}$ is a subgroup of $E_1^{0,q}$. We call $z \in E_1^{0,q}$ \emph{transgressive} if $z \in Z_q^{0,q}$. The differential $d_q : Z_q^{0,q} \to E_q^{q+1,0}$ is called the \emph{transgression}.
    \item[(E3)] For fixed $(p,q)$, the group $E_r^{p,q}$ does not change for $r > \max(p,q)$, again by~(E1). This common value is denoted by~$E_\infty^{p,q}$.
    \item[(E4)] (Products.) There are products $E_r^{p,q} \otimes E_r^{p',q'} \to E_r^{p+p',q+q'}$ with $d_r(xy) = d_r(x)\,y + x\,d_r(y)$ and $xy = yx$. If $x, y \in Z_r$, then $xy \in Z_r$ and $[x][y] = [xy]$. On $E_1$, the product is the cup product of $H^\bullet(X; \lambda x.\,H^\bullet(F_x))$.
    \item[(E5)] (Convergence.) For every $n$ there is a filtration $H^n(E) = F^0H^n(E) \supseteq F^1H^n(E) \supseteq \cdots \supseteq F^{n+1}H^n(E) = 0$ with $F^pH^n(E)/F^{p+1}H^n(E) \cong E_\infty^{p,n-p}$, compatible with products. In particular, if $E$ is contractible, then $E_\infty^{p,q} = 0$ for $p+q \geq 1$.
\end{enumerate}

\paragraph{The column $p = 0$ and the row $q = 0$.}
Suppose that $X$ is $1$-connected, with basepoint~$x_0$. Then every section of the family of sets $\lambda x.\,H^q(F_x)$ is determined by its value at~$x_0$, and this value can be chosen freely \cite[Lemma~7.5.7]{UF}. Since $E_1^{0,q}(X,F) \cong \depfun{x:X}{H^q(F_x)}$, we get an isomorphism
\[
\pcol : H^q(F_{x_0}) \xrightarrow{\ \sim\ } E_1^{0,q}(X,F).
\]
If moreover all the fibers $F_x$ are connected, then $H^0(F_x) \cong \F$ for all~$x$, and we get an isomorphism
\[
\prow : H^p(X) \xrightarrow{\ \sim\ } E_1^{p,0}(X,F).
\]
By~(E4), $\pcol$ and $\prow$ are compatible with products.

\paragraph{Path families.}
For a pointed type $(B, b_0)$ let $P_B : B \to \U$, $P_B(b) :\equiv (b_0 = b)$, and write $E_r(B) :\equiv E_r(B, P_B)$. The fiber over $b_0$ is~$\Omega B$. The total space is contractible \cite[Lemma~3.11.8]{UF}, so $E_\infty^{p,q}(B) = 0$ for $p+q \geq 1$ by~(E5). If $B$ is $m$-connected, then all the fibers $P_B(b)$ are $(m-1)$-connected \cite[Lemma~7.5.11]{UF}. Hence, if $B$ is $1$-connected, we have $\pcol : H^q(\Omega B) \cong E_1^{0,q}(B)$ and $\prow : H^p(B) \cong E_1^{p,0}(B)$.

For a pointed type $B$ and $q \geq 1$, the map
\[
    \sigma^* : H^{q+1}(B) \to H^q(\Omega B), \qquad \sigma^*(\cls{g}) :\equiv \cls{\sigma_q\inv \circ \Omega g}
\]
for pointed $g : B \pto K_{q+1}$, is called the \emph{cohomology suspension}; it is well defined by Remark~\ref{re:reduced}.

\begin{lem}[Cohomology of an $m$-connected type]\label{lem:vanishing}
    Let $(X, x_0)$ be a pointed $m$-connected type, $m \geq 0$, and let $A$ be a family of abelian groups over $X$. Then $H^p(X; A) = 0$ for $1 \leq p \leq m$.
\end{lem}
\begin{proof}
    Let $o$ be the zero section. We show that every section $s$ satisfies $\trunc{-1}{s = o}$.

    Consider the map
    $$H^p(X;A) \equiv \trunc{0}{\depfun{x:X}{K_p(A_x)}} \xrightarrow{\trunc{0}{\ev}} \trunc{0}{K_p(A_{x_0})}$$
    coming from section evaluation at $x_0$. Since the map $x_0 : \sgtn \to X$ is $(m-1)$-connected~\cite[Lemma~7.5.11]{UF} and the $K_p(A_x)$ are $p$-types with $p \le m$, it follows (\cite[Lemma~8.6.1]{UF}) that $\ev$ is $(-1)$-truncated, i.e.\ an embedding. Hence $(s = o) \simeq (s(x_0) = \ast)$, and the latter is merely inhabited because $K_p(A_{x_0})$ is connected, as $p \geq 1$.
\end{proof}

\subsection{Maps of families}\label{ss:maps}

The spectral sequence is natural with respect to maps of type families. We make this precise, as it will be used throughout. The proofs are a matter of technique: see \cref{ss:natproofs}.

\begin{restatable}[Maps of families induce maps of spectral sequences]{lem}{lemMapss}\label{lem:mapss}
    Let $F : X \to \U$ and $F' : X' \to \U$ be type families, $u : X' \to X$ a function, and $\varphi : \depfun{x':X'}{\big(F'_{x'} \to F_{u(x')}\big)}$. Write $E'_r$, $Z'_r$ and $B'_r$ for the spectral sequence of~$F'$. Then there are homomorphisms $E_r(u,\varphi) : E_r^{p,q} \to E'^{p,q}_r$, for all $r \ge 1$, such that:
    \begin{enumerate}
        \item $E_1(u,\varphi)$ is the map $H^p(X;\lambda x.\,H^q(F_x)) \to H^p(X';\lambda x'.\,H^q(F'_{x'}))$ that is induced by $u$ and by the maps $\varphi_{x'}^* : H^q(F_{u(x')}) \to H^q(F'_{x'})$.
        \item $E_1(u,\varphi)$ maps $Z_r^{p,q}$ into~$Z'^{p,q}_r$ and $B_r^{p,q}$ into~$B'^{p,q}_r$, and $E_r(u,\varphi)[z] = [E_1(u,\varphi)(z)]$ for $z \in Z_r^{p,q}$.
        \item $E_r(u,\varphi) \circ d_r = d_r \circ E_r(u,\varphi)$.
    \end{enumerate}
    We call $E_r(u,\varphi)$ the \emph{map of spectral sequences induced by the map of families} $(u,\varphi)$, and write $E_r(u)$ when $\varphi$ is clear from the context.
\end{restatable}

\begin{restatable}[Naturality on the column and the row]{lem}{lemEnds}\label{lem:ends}
    In the situation of Lemma~\ref{lem:mapss}, assume moreover that $(X,x_0)$ and $(X',x'_0)$ are pointed and $1$-connected, and that $u$ is pointed by $\ptd{u} : u(x'_0) = x_0$. Let $\trp{F}{\ptd{u}} : F_{u(x'_0)} \to F_{x_0}$ be transport.
    \begin{enumerate}
        \item For $c = \cls{\hat c} \in H^q(F_{x_0})$, \quad $E_1(u,\varphi)\big(\pcol(c)\big) = \pcol\Big(\cls{\hat c \circ \trp{F}{\ptd{u}} \circ \varphi_{x'_0}}\Big)$.
        \item If all fibers $F_x$ and $F'_{x'}$ are connected, then $E_1(u,\varphi)\big(\prow(z)\big) = \prow\big(u^*z\big)$ for $z \in H^p(X)$.
    \end{enumerate}
\end{restatable}

\subsection{\texorpdfstring{The $E_1$-page over a $1$-connected base, and edge maps}{The E1-page over a 1-connected base, and edge maps}}\label{ss:edge}

The page $E_1^{p,q}$ of a family $F$ over $B$ is the cohomology of $B$ with coefficients in the family of groups $b \mapsto H^q(F_b)$, which in general varies with~$b$. If $B$ is $1$-connected, this family is constant, so $E_1^{p,q}$ is ordinary cohomology of $B$ with coefficients in the single vector space $H^q(F_0)$, that is, $H^p(B) \otimes H^q(F_0)$:

\begin{restatable}[{$E_1$ over a $1$-connected base}]{lem}{lemConstcoeff}\label{lem:constcoeff}
Let $B$ be pointed and $1$-connected, $F : B \to \U$ with connected fibers, $F_0 :\equiv F_{b_0}$, and $q \ge 0$ with $H^q(F_0)$ finite-dimensional. Then
\[
\kappa : H^p(B) \otimes H^q(F_0) \to E_1^{p,q}, \qquad b \otimes a \mapsto \prow(b) \cdot \pcol(a),
\]
is an isomorphism for every $p$.
\end{restatable}

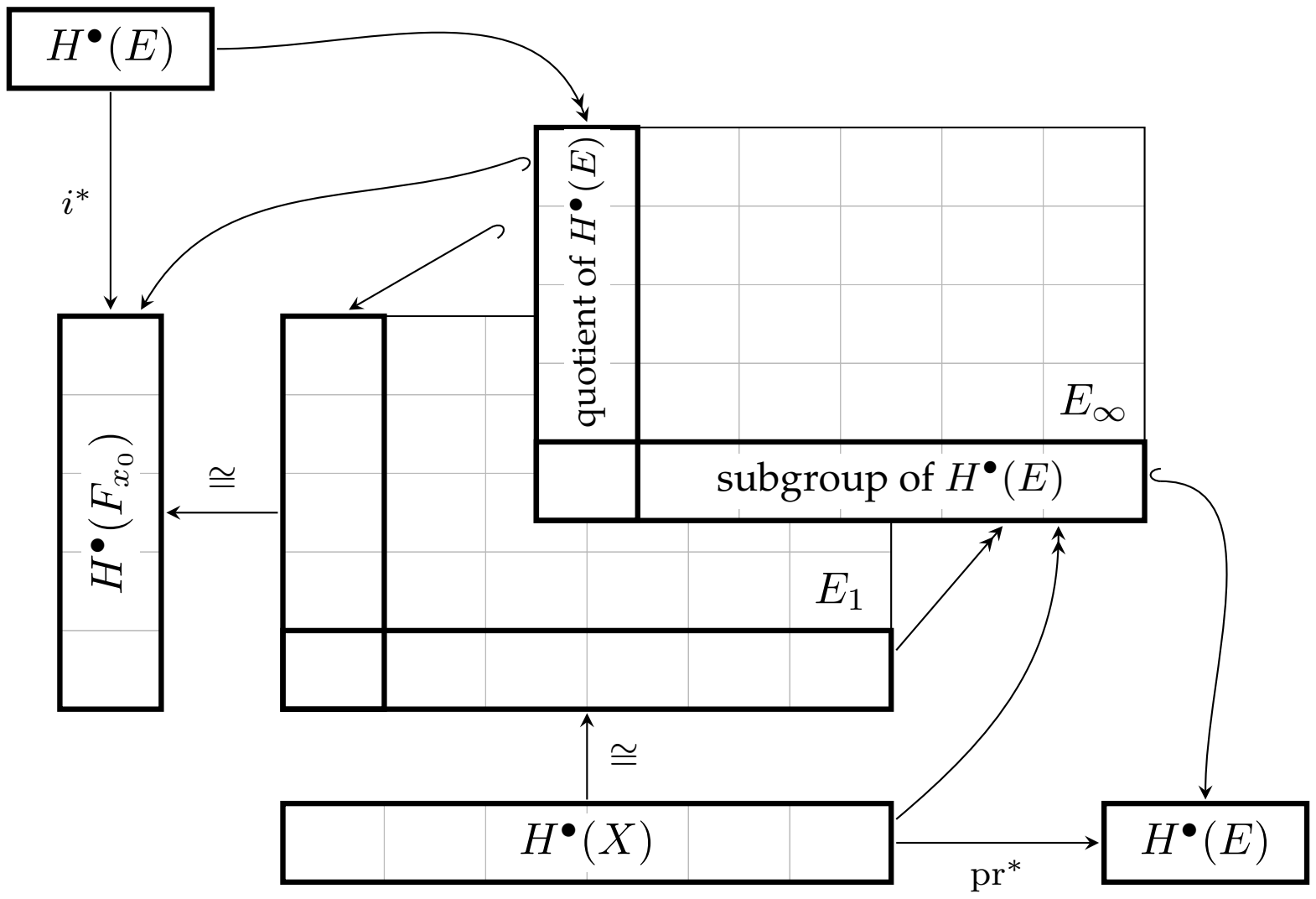
\begin{figure}[ht]
\centering
\begin{tikzpicture}[x=0.8cm, y=0.62cm, >=stealth, every node/.style={font=\small},
    hook/.style={{Hooks[right,length=2.5pt,width=6pt]}->}]
  \foreach \p in {0,...,5} {\foreach \q in {0,...,4} {\draw[gray!55, very thin] (\p,\q) rectangle ++(1,1);}}
  \draw (0,0) rectangle (6,5);
  \draw[very thick] (0,0) rectangle (6,1);
  \draw[very thick] (0,0) rectangle (1,5);
  \node at (5.5,1.5) {$E_1$};
  \begin{scope}[shift={(2.5,2.4)}]
    \fill[white] (0,0) rectangle (6,5);
    \foreach \p in {0,...,5} {\foreach \q in {0,...,4} {\draw[gray!55, very thin] (\p,\q) rectangle ++(1,1);}}
    \draw (0,0) rectangle (6,5);
    \draw[very thick] (0,0) rectangle (6,1);
    \draw[very thick] (0,0) rectangle (1,5);
    \node[fill=white, inner sep=1.5pt] at (3.5,0.5) {\footnotesize subgroup of $H^\bullet(E)$};
    \node[rotate=90, fill=white, inner sep=1pt] at (0.5,3.05) {\scriptsize quotient of $H^\bullet(E)$};
    \node at (5.5,1.5) {$E_\infty$};
  \end{scope}
  \foreach \p in {0,...,5} {\draw[gray!55, very thin] (\p,-2.2) rectangle ++(1,1);}
  \draw[very thick] (0,-2.2) rectangle (6,-1.2);
  \node[fill=white, inner sep=1.5pt] at (3,-1.7) {$H^\bullet(X)$};
  \draw[->] (3,-1.15) -- (3,-0.05);
  \node[anchor=west] at (3.05,-0.6) {\scriptsize $\cong$};
  \foreach \q in {0,...,4} {\draw[gray!55, very thin] (-2.2,\q) rectangle ++(1,1);}
  \draw[very thick] (-2.2,0) rectangle (-1.2,5);
  \node[rotate=90, fill=white, inner sep=1.5pt] at (-1.7,2.5) {$H^\bullet(F_{x_0})$};
  \draw[->] (-0.05,2.5) -- (-1.15,2.5);
  \node[anchor=south] at (-0.6,2.55) {\scriptsize $\cong$};
  \draw[very thick] (-2.7,7.9) rectangle (-0.7,8.9);
  \node at (-1.7,8.4) {$H^\bullet(E)$};
  \draw[very thick] (8.1,-2.2) rectangle (10.1,-1.2);
  \node at (9.1,-1.7) {$H^\bullet(E)$};
  \draw[->>] (6.05,0.75) -- (7.1,2.33);
  \draw[hook] (2.15,6.2) -- (0.65,5.08);
  \draw[->>] (-0.65,8.4) to[out=0, in=110] (3.0,7.47);
  \draw[hook] (2.42,7.05) to[out=200, in=60] (-1.4,5.08);
  \draw[->] (-1.7,7.85) -- node[left] {\scriptsize $i^*$} (-1.7,5.08);
  \draw[->>] (6.05,-1.4) to[out=40, in=-90] (7.65,2.33);
  \draw[hook] (8.55,2.9) to[out=0, in=90] (9.1,-1.15);
  \draw[->] (6.05,-1.7) -- node[below] {\scriptsize $\pr^*$} (8.05,-1.7);
\end{tikzpicture}
\caption{The edges of the spectral sequence of a family $F$ over $X$ with total space $E$ (\cref{lem:edge}): $\pr^* : H^\bullet(X) \to H^\bullet(E)$ factors as $H^\bullet(X) \twoheadrightarrow E_\infty^{\bullet,0} \hookrightarrow H^\bullet(E)$; $i^* : H^\bullet(E) \to H^\bullet(F_{x_0})$ factors as $H^\bullet(E) \twoheadrightarrow E_\infty^{0,\bullet} \hookrightarrow H^\bullet(F_{x_0})$. (For a general base and fibers, the row of $E_1$ is $H^\bullet(X;\lambda x.\,H^0(F_x))$ and its column is $\prod_x H^\bullet(F_x)$.)}
\label{fig:edges}
\end{figure}

\begin{restatable}[Edge maps]{lem}{lemEdge}\label{lem:edge}
Let $F : X \to \U$, $E :\equiv \tot{x:X}{F_x}$, $\pr : E \to X$.
\begin{enumerate}[label=(\alph*)]
\item Every element of the row $E_1^{p,0}$ is a permanent cycle, and the composite
\[
H^p(X) \xrightarrow{\ u\ } E_1^{p,0} \twoheadrightarrow E_\infty^{p,0} \cong F^pH^p(E) \subseteq H^p(E)
\]
is $\pr^*$. Here $u$ is induced by the units $\F \to H^0(F_x)$, under $E_1^{p,0} \cong H^p(X;\lambda x.\,H^0(F_x))$.
\item By dimension reasons, $E_\infty^{0,q} \subseteq E_1^{0,q}$, and for $x_0 : X$ the composite
\[
H^q(E) \twoheadrightarrow H^q(E)/F^1H^q(E) \cong E_\infty^{0,q} \subseteq E_1^{0,q} \cong \depfun{x}{H^q(F_x)} \xrightarrow{\ \ev_{x_0}\ } H^q(F_{x_0})
\]
is the restriction along $F_{x_0} \to E$, $v \mapsto (x_0, v)$.
\end{enumerate}
\end{restatable}
For a proof, see \cref{ss:edgeproofs}.

\part{Steenrod squares and the Steenrod algebra}\label{part:steenrod}

\section{Steenrod squares}\label{s:squares}

We define the Steenrod squares by transgression in the path fibrations of Eilenberg--Mac Lane spaces, and prove that they are stable cohomology operations, characterized by a few properties. The construction mainly follows \cite[28.4 and 29.2]{FF}\footnote{The order is different: textbooks usually start from the description of the transgression through relative cohomology, and we only get to it in \cref{prp:transgression}.}. At the end of the section we deduce the cohomological form of ``fiber sequences are cofiber sequences in the stable range'' (\cref{lem:stable}).

\subsection{Stable cohomology operations}\label{ss:stableops}

\begin{de}\label{de:l}
    For $n \geq 1$ and $i \geq 0$, define maps $l_n^i: \rH^{n+i}(K_n) \to \rH^{n+i-1}(K_{n-1})$ by ``looping'' of the representatives. That is, for a pointed map $g : K_n \pto K_{n+i}$, set
    \[
        l_n^i(\cls{g}) :\equiv \cls{\sigma_{n+i-1}\inv \circ \Omega g \circ \sigma_{n-1}},
        \qquad
        K_{n-1} \xrightarrow{\ \sigma_{n-1}\ } \Omega K_n \xrightarrow{\ \Omega g\ } \Omega K_{n+i} \xrightarrow{\ \sigma_{n+i-1}\inv\ } K_{n+i-1}.
    \]
    This is well defined, since the right-hand side is a function of $g$ with values in a set. When $i$ is clear from the context, we write $l_n$ for $l_n^i$. For example, $l_n(e_n) = e_{n-1}$, because $\Omega(\id) = \id$. In terms of the cohomology suspension $\sigma^*$ of \cref{ss:ss}, $l_n = \sigma_{n-1}^* \circ \sigma^*$, where $\sigma_{n-1}^* : H^q(\Omega K_n) \to H^q(K_{n-1})$, $\cls{c} \mapsto \cls{c \circ \sigma_{n-1}}$, is the isomorphism induced by the equivalence $\sigma_{n-1}$.
\end{de}

\begin{re}[Operations are classes]\label{re:yoneda}
    A cohomology operation $\theta : \rH^n(-) \to \rH^{n+i}(-)$, i.e.\ a natural transformation of functors on pointed types, is the same thing as a class $\theta_n \in \rH^{n+i}(K_n)$. The correspondence is given by $\theta \mapsto \theta_n :\equiv \theta(e_n)$ and $\theta_n \equiv \cls{c} \mapsto \lambda a. \cls{c \circ a}$. These constructions are inverse to each other, because naturality forces $\theta(\cls{a}) = \theta(a^*e_n) = a^*\theta(e_n)$.
\end{re}

\begin{de}\label{de:stableop}
    A family of operations $\theta : \rH^n(-) \to \rH^{n+i}(-)$, $n \ge 0$, is called a \emph{stable} cohomology operation of degree $i$ if its classes $\theta_n \in \rH^{n+i}(K_n)$ (\cref{re:yoneda}) satisfy $l_n(\theta_n) = \theta_{n-1}$ for all $n \ge 1$.
\end{de}
Stable operations are additive. Indeed, $\theta_n$ is represented by $\sigma_{n+i}\inv \circ \Omega\hat\theta \circ \sigma_n$, where $\hat\theta$ represents $\theta_{n+1}$. The map $\Omega\hat\theta$ preserves concatenation of loops, and concatenation corresponds to addition under the maps~$\sigma$.

\begin{re}[Suspension isomorphisms]\label{re:susp}
    For any pointed type $X$, the equivalences $\sigma_n$ and the adjunction $\susp \dashv \Omega$ give equivalences
    $$(X \pto K_n) \simeq (X \pto \Omega K_{n+1}) \simeq (\susp X \pto K_{n+1}),$$
    hence the suspension isomorphisms $s_X : \rH^{n}(X) \xrightarrow{\sim} \rH^{n+1}(\susp X)$. Stability of a cohomology operation $\theta$ of degree $i$ can be reformulated as the requirement that $\theta$ commutes with the $s_X$ for all $X$. Indeed, let $\theta_n : K_n \pto K_{n+i}$ represent $\theta(e_n)$ and let $x : X \pto K_n$. Then $s_X(\cls{x})$ is represented by $\varepsilon \circ \susp(\sigma_n \circ x)$, where $\varepsilon$ is the counit, so $\theta(s_X\cls{x})$ is represented by $\theta_{n+1} \circ \varepsilon \circ \susp(\sigma_n \circ x)$, whose adjoint is $\Omega\theta_{n+1} \circ \sigma_n \circ x$ by naturality of the unit and a triangle identity. On the other hand, $s_X(\theta\cls{x})$ has adjoint $\sigma_{n+i} \circ \theta_n \circ x$. Hence $\theta(s_X\cls{x}) = s_X(\theta\cls{x})$ for all $X$ and $x$ if and only if $l^i_{n+1}(\theta(e_{n+1})) = \theta(e_n)$ (for ``only if'', take $x \equiv \id_{K_n}$).
\end{re}

By \cref{re:yoneda}, to define the operation $\stee{k}$ it suffices to define the classes $\stee{k}e_n \in H^{n+k}(K_n)$ for all~$n$. This is what we proceed to do now.

\subsection{\texorpdfstring{The path fibration of $K_n$ and the definition}{The path fibration of Kn and the definition}}\label{ss:definition}

Let $n \geq 2$. In the spectral sequence $E_r(K_n)$ of the path family of $K_n$, we identify $E_1^{0,q}(K_n)$ with $H^q(K_{n-1})$ via $\pcol \circ (\sigma_{n-1}^*)\inv$, and $E_1^{p,0}(K_n)$ with $H^p(K_n)$ via $\prow$. Let $T^q_n \subseteq H^q(K_{n-1})$ be the subgroup of transgressive classes, i.e.\ the preimage of $Z_q^{0,q}$.

\begin{figure}[ht]
\centering
\begin{tikzpicture}[x=1.3cm, y=0.95cm, >=stealth, every node/.style={font=\small}]
  \foreach \c in {(1,0),(2,0),(0,1),(1,1),(2,1),(3,1),(4,1),(1,2),(2,2),(1,3),(2,3),(1,4)}
    {\fill[pattern=north east lines, pattern color=gray!80] \c rectangle ++(1,1);}
  \foreach \p/\h in {0/5,1/5,2/4,3/3,4/2,5/1} {\foreach \q in {1,...,\h} {\draw[gray!60, very thin] (\p,\q-1) rectangle ++(1,1);}}
  \draw[thick] (0,0) -- (6,0);
  \draw[thick] (0,0) -- (0,5);
  \foreach \p in {0,...,5} {\node[below] at (\p+0.5,0) {\scriptsize \p};}
  \foreach \q in {0,...,4} {\node[left] at (0,\q+0.5) {\scriptsize \q};}
  \node at (6.45,-0.3) {$p$};
  \node at (-0.35,5.3) {$q$};
  \node (u) at (0.5,0.5) {$1$};
  \node (c2) at (0.5,2.5) {$e_2$};
  \node (c3) at (0.5,3.5) {$\Sq{1}e_2$};
  \node (c4) at (0.5,4.5) {$e_2^2$};
  \node (r3) at (3.5,0.5) {$e_3$};
  \node (r4) at (4.5,0.5) {$\Sq{1}e_3$};
  \node (r5) at (5.5,0.5) {$\Sq{2}e_3$};
  \node (m) at (3.5,2.5) {$e_2e_3$};
  \draw[->, thick] (c2) -- node[pos=0.3, fill=white, inner sep=1pt] {\scriptsize $d_2$} (r3);
  \draw[->, thick] (c3) -- node[pos=0.3, fill=white, inner sep=1pt] {\scriptsize $d_3$} (r4);
  \draw[->, thick] (c4.south) -- node[pos=0.45, fill=white, inner sep=1pt] {\scriptsize $d_4$} (r5);
  \draw[->, thick, densely dashed] (c4.east) -- node[pos=0.45, fill=white, inner sep=1pt] {\scriptsize $d_2 = 0$} (m.north west);
  \node[anchor=west] at (6.05,0.5) {$H^\bullet(K_3)$};
  \node[anchor=south] at (0.5,5.05) {$H^\bullet(K_2)$};
\end{tikzpicture}
\caption{The spectral sequence of the path fibration $\Omega K_3 \to \sgtn \to K_3$ in total degrees $\le 5$, i.e.\ \cref{lem:shape} for $n = 3$. The hatched cells are zero because of connectedness. Since $E_\infty = 0$ in positive total degrees, the transgressions $d_2$, $d_3$, $d_4$ are isomorphisms; they are used to define the row elements using the column elements. The dashed $d_2$ into the corner vanishes on $e_2^2$ by the Leibniz rule, which is why $e_2^2$ survives to $E_4$.}
\label{fig:shape}
\end{figure}
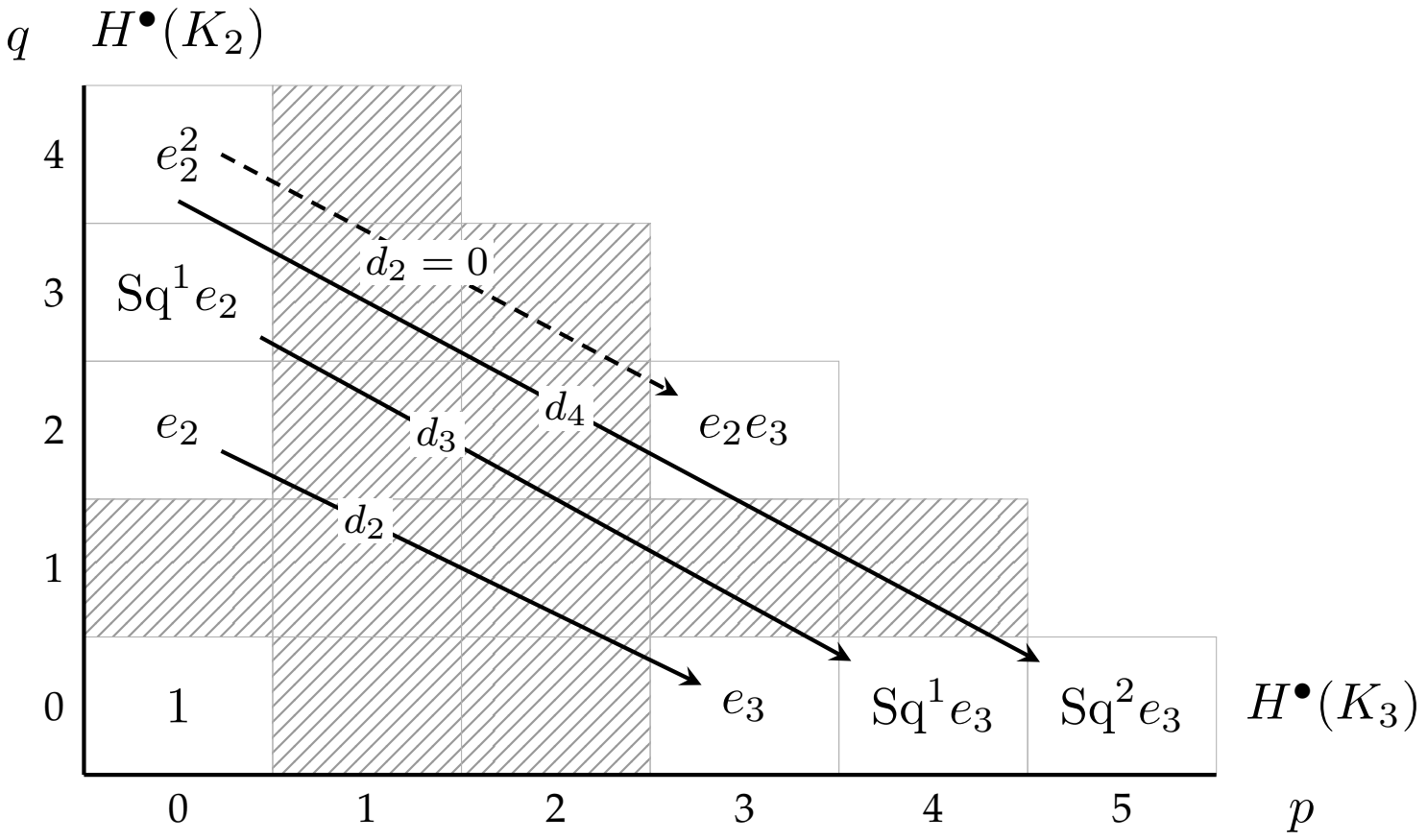

The following lemma is a straightforward instantiation of what we've discussed above.

\begin{lem}[The path fibration of $K_n$]\label{lem:shape}
    Let $n \geq 2$ and $E_r :\equiv E_r(K_n)$; see \cref{fig:shape}.
    \begin{enumerate}
        \item $E_1^{p,s} = 0$ unless $p = 0$ or $p \geq n$, and $s = 0$ or $s \geq n-1$.
        \item Let $1 \leq q \leq 2n-2$. Then $E_q^{q+1,0} = E_1^{q+1,0}$, and every $d_r$ with $r < q$ vanishes on $E_r^{0,q}$, except possibly $d_{n-1} : E_{n-1}^{0,2n-2} \to E_{n-1}^{n,n-1}$ when $q = 2n-2$. In particular $T^q_n = H^q(K_{n-1})$ for $q \leq 2n-3$.
        \item For every $q \geq 1$ the transgression $d_q : Z_q^{0,q} \to E_q^{q+1,0}$ is injective, and for $q \leq 2n-2$ it is a bijection onto $E_1^{q+1,0}$.
        \item The product on the column $p = 0$ is the cup product of $H^\bullet(K_{n-1})$.
    \end{enumerate}
    Consequently, for $1 \leq q \leq 2n-2$ the transgression is a bijective homomorphism
    \[
        \tau_n :\equiv (\prow)\inv \circ d_q \circ \pcol \circ (\sigma_{n-1}^*)\inv : T^q_n \to H^{q+1}(K_n),
    \]
    which we call the \emph{transgression of $K_n$}.
\end{lem}

\begin{de}[Steenrod squares]\label{de:sq}
    We define $\stee{k} e_n \in H^{n+k}(K_n)$ for $n \geq 0$ and $k \in \ZZ$ by induction on $n$.
    \begin{itemize}
        \item For $n = 0$: $\stee{0}e_0 :\equiv e_0$, and $\stee{k}e_0 :\equiv 0$ for $k \neq 0$.
        \item For $n = 1$: $\stee{0}e_1 :\equiv e_1$, $\stee{1}e_1 :\equiv e_1^2$, and $\stee{k}e_1 :\equiv 0$ for $k \notin \{0,1\}$.
        \item For $n \geq 2$: $\stee{k}e_n :\equiv 0$ for $k < 0$ and for $k > n$; $\stee{n}e_n :\equiv e_n^2$; and for $0 \leq k \leq n-1$, with $q :\equiv n-1+k \leq 2n-2$,
        \[
            \stee{k}e_n :\equiv \tau_n\big(\stee{k} e_{n-1}\big).
        \]
    \end{itemize}
\end{de}

For this to make sense, it must hold that $\stee{k}e_{n-1} \in T^q_n$ for $0 \leq k \leq n-1$. This is trivial for dimension reasons for all cases except one. Namely, we need to establish that the differential $d_{n-1} : E_{n-1}^{0,2n-2} \to E_{n-1}^{n,n-1}$ vanishes on $\stee{n-1}e_{n-1} = e_{n-1}^2$ (\cref{lem:shape}(2)). This follows from the Leibniz rule:
\[
    d_{n-1}(e_{n-1}^2) = 2\, e_{n-1}\, d_{n-1}(e_{n-1}) = 0.
\]
See \cref{fig:shape} for $n = 3$.

\begin{re}\label{re:operations}
    As in \cref{re:yoneda}, the classes $\stee{k}e_n$ define natural operations $\stee{k} : H^n(X) \to H^{n+k}(X)$ for every type $X$, by composition of representatives.
\end{re}

\subsection{The transgression lemma}\label{ss:transgression}

Consider the path fibration of a pointed $1$-connected type~$B$. Formally, the differential $d_q$ on the column $p = 0$ must be a map from a subgroup of $H^q(\Omega B)$ into a quotient of $H^{q+1}(B)$. In fact, it turns out to equal the map $\sigma^*(y) \mapsto [y]$, where $\sigma^* : H^{q+1}(B) \to H^q(\Omega B)$ is the cohomology suspension (\cref{ss:ss}). This claim is the content of this section.

Classically, it is a consequence of the description of the transgression via $H^{q+1}(E,F)$. For the spectral sequence of \cite{Mult} we will argue in the opposite order. We will first deduce the claim from the naturality of the spectral sequence and a universal example, in which the claim is forced just because $H^{q+1}(K_{q+1}) \cong \Ztwo$. Then the description via $H^{q+1}(E,F)$ will follow by the same argument, for all families with connected fibers (\cref{prp:transgression}).

\begin{lem}[Transgression]\label{lem:transgression}
    Let $(B,b_0)$ be a pointed $1$-connected type, $q \geq 1$, and $y \in H^{q+1}(B)$. Then $\sigma^*(y) \in H^q(\Omega B)$ is transgressive in $E_r(B)$, i.e.\ $\pcol(\sigma^* y) \in Z_q^{0,q}(B)$, and
    \[
        d_q\big[\pcol(\sigma^* y)\big] = \big[\prow(y)\big] \in E_q^{q+1,0}(B).
    \]
\end{lem}

The proof uses naturality and a universal example (\cref{lem:universal}).

\begin{lem}[The universal example]\label{lem:universal}
    Let $q \geq 1$, let $K :\equiv K_{q+1}$ with basepoint $k_0$, and let $g_q :\equiv \cls{\sigma_q\inv} \in H^q(\Omega K)$, where $\sigma_q\inv : \Omega K_{q+1} \to K_q$. In the spectral sequence $E_r(K)$ of the path family of $K$, we have $E_q^{q+1,0}(K) = E_1^{q+1,0}(K)$, $\pcol(g_q) \in Z_q^{0,q}(K)$, and
    \[
        d_q\big[\pcol(g_q)\big] = \big[\prow(e_{q+1})\big].
    \]
\end{lem}
\begin{proof}
    We apply \cref{lem:shape} with $n :\equiv q+1 \geq 2$ (\cref{fig:shape} shows $q = 2$: the arrow $e_2 \mapsto e_3$). Since $q \leq 2n-3$, all of $E_1^{0,q}$ is transgressive, $E_q^{q+1,0} = E_1^{q+1,0}$, and the transgression $E_1^{0,q} \to E_1^{q+1,0}$ is bijective. Under $\pcol$ and $\prow$ it is a bijection from $H^q(\Omega K)$ to $H^{q+1}(K) = \{0, e_{q+1}\}$ (\cref{lem:W}(3)), so it sends every nonzero class to $e_{q+1}$. Finally, $g_q \neq 0$: otherwise the equivalence $\sigma_q\inv$ would merely be homotopic to a constant map, and $K_q$ would be contractible, contradicting $\pi_q(K_q) \cong \F$.
\end{proof}

\begin{proof}[Proof of Lemma~\ref{lem:transgression}]
    By Remark~\ref{re:reduced}, we can choose a pointed representative $\hat y : B \pto K$ of $y$, where $K :\equiv K_{q+1}$, with pointing $\ptd{\hat y} : \hat y(b_0) = k_0$. Consider a map of path fibrations over $\hat y$:
    \[
    \begin{tikzcd}[row sep=small]
        \Omega B \arrow[r, "\Omega \hat y"] \arrow[d] & \Omega K \arrow[d] \\
        \tot{b:B}{(b_0 = b)} \arrow[r] \arrow[d] & \tot{k:K}{(k_0 = k)} \arrow[d] \\
        B \arrow[r, "\hat y"] & K
    \end{tikzcd}
    \]
    Explicitly, the middle map is $(b, \ell) \mapsto \big(\hat y(b),\ \ptd{\hat y}\inv \cdot \ap_{\hat y}(\ell)\big)$. On the fibers over $b_0$ it is $\Omega\hat y(\ell) = \ptd{\hat y}\inv \cdot \ap_{\hat y}(\ell) \cdot \ptd{\hat y}$, once we transport along $\ptd{\hat y}$ in the path family of $K$, which is concatenation with~$\ptd{\hat y}$. By naturality (\cref{lem:mapss}), this map of fibrations induces a map of spectral sequences
    \[
        E_r(\hat y) : E_r(K) \to E_r(B)
    \]
    that commutes with all differentials. We suppress $\pcol$ and $\prow$ from the notation. On the column $p = 0$, $E_1(\hat y)$ is given by $(\Omega\hat y)^* : H^q(\Omega K) \to H^q(\Omega B)$, which sends $g_q = \cls{\sigma_q\inv}$ to $\cls{\sigma_q\inv \circ \Omega\hat y} = \sigma^*(y)$. On the row $q = 0$, it is given by $\hat y^* : H^{q+1}(K) \to H^{q+1}(B)$, which sends $e_{q+1}$ to $y$ (\cref{lem:ends}). In the universal example (\cref{lem:universal}), $g_q$ is transgressive and $d_q(g_q) = e_{q+1}$. Since $E_r(\hat y)$ maps transgressive elements to transgressive elements and commutes with $d_q$, the class $\sigma^*(y)$ is transgressive and $d_q(\sigma^* y) = y$.
\end{proof}

\begin{re}
    With coefficients in $\ZZ$, the same argument shows $d_q[\pcol(\sigma^* y)] = \epsilon_q [\prow(y)]$ for a sign $\epsilon_q \in \{\pm 1\}$ that depends only on $q$, namely the one by which the transgression $\ZZ \cong E_1^{0,q}(K_{q+1}(\ZZ)) \to E_1^{q+1,0}(K_{q+1}(\ZZ)) \cong \ZZ$ of the universal example acts.
\end{re}

\begin{cor}[Transgression and suspension are inverse]\label{cor:inverse}
    Let $n \geq 2$ and $1 \leq q \leq 2n-2$. Then the looping map $l_n : H^{q+1}(K_n) \to H^q(K_{n-1})$ (\cref{de:l}) takes values in $T^q_n$, and the transgression of $K_n$, $\tau_n : T^q_n \to H^{q+1}(K_n)$ (\cref{lem:shape}), and $l_n : H^{q+1}(K_n) \to T^q_n$ are mutually inverse bijections. If $q \leq 2n-3$, then $T^q_n = H^q(K_{n-1})$.
\end{cor}
\begin{proof}
    Let $y \in H^{q+1}(K_n)$. By Lemma~\ref{lem:transgression} for $B :\equiv K_n$, the class $\sigma^*(y)$ is transgressive, and its transgression is~$y$. (By Lemma~\ref{lem:shape}(2) we have $E_q^{q+1,0} = E_1^{q+1,0}$, so we can omit the brackets.) Since $l_n(y) = \sigma_{n-1}^*(\sigma^*(y))$, this says that $l_n(y) \in T^q_n$ and $\tau_n(l_n(y)) = y$. Now $\tau_n$ is a bijection by Lemma~\ref{lem:shape}(3), and hence $l_n$ is its inverse. The last statement was shown in Lemma~\ref{lem:shape}(2).
\end{proof}

We can now describe the transgression in the classical way, for a general family. Let $F$ be a type family over a pointed type $(B,b_0)$, with total space $E$ and $F_0 :\equiv F_{b_0}$. 
\begin{de}\label{de:relcoh}
    Given a family $F$ as above, the \emph{relative cohomology} $H^n(E,F_0)$ is defined as the reduced cohomology of the cofiber of the inclusion $F_0 \to E$. More generally, for any map $f : A \to X$, the relative cohomology $H^n(X,A)$ is defined as the reduced cohomology of the cofiber of~$f$.
\end{de}

\begin{re}\label{re:pairs}
    Recall from \cite[\S 2.4]{Mult} that relative homotopy groups are defined as (classes of) diagrams of pointed types
    \[
    \begin{tikzcd}[column sep=2.8em, row sep=1.9em, ampersand replacement=\&]
        S^{n-1} \arrow[r] \arrow[d] \& A \arrow[d, "f"] \\
        \sgtn \arrow[r] \& X.
    \end{tikzcd}
    \]
    Dually, the relative cohomology $H^n(X,A)$ is the same as the path components of the type of the diagrams
    \[
    \begin{tikzcd}[column sep=2.8em, row sep=1.9em, ampersand replacement=\&]
        A \arrow[r] \arrow[d, "f"'] \& \sgtn \arrow[d, "\ast"] \\
        X \arrow[r] \& K_n,
    \end{tikzcd}
    \]%
    by the universal property of the cofiber. And like with homotopy groups, the language of pairs allows for a new perspective on the long exact sequence: the map $H^n(X,A) \to H^n(X)$ picks out the lower arrow of a diagram, and the connecting map $\delta : H^{n-1}(A) \to H^n(X,A)$ sends the class of $a : A \to K_{n-1}$ to the outer rectangle of the diagram
    \[
    \begin{tikzcd}[column sep=3.4em, row sep=1.9em, ampersand replacement=\&]
        A \arrow[r, "\sigma_{n-1} \circ a"] \arrow[d, "f"'] \& \Omega K_n \arrow[r] \arrow[d] \arrow[dr, phantom, "\lrcorner", very near start] \& \sgtn \arrow[d, "\ast"] \\
        X \arrow[r] \& \sgtn \arrow[r, "\ast"'] \& K_n
    \end{tikzcd}
    \]%
    (cf.\ \cite[Prop.~2.40]{Mult}).
\end{re}

Let $\delta : H^{n-1}(F_0) \to H^n(E,F_0)$ be the connecting map of the long exact sequence, and let $\pr^* : H^n(B) \to H^n(E,F_0)$, for $n \geq 1$, be the map induced by the projection $\pr : E \to B$, which sends $F_0$ to~$b_0$. Classically, the transgression is described by the diagram
\[
H^q(F_0) \xrightarrow{\ \delta\ } H^{q+1}(E,F_0) \xleftarrow{\ \pr^*\ } H^{q+1}(B).
\]
A class $z \in H^q(F_0)$ is transgressive if $\delta(z) = \pr^*(y)$ for some~$y$, and then $y$ represents its transgression. We show that this is also the case in HoTT:

\begin{prp}[The transgression through relative cohomology]\label{prp:transgression}
    Let $(B,b_0)$ be a pointed $1$-connected type, $F : B \to \U$ a family with connected fibers, $q \geq 1$, $z \in H^q(F_0)$ and $y \in H^{q+1}(B)$. Then the following are equivalent:
    \begin{enumerate}[label=(\roman*)]
        \item $z$ is transgressive in $E_r(B,F)$, and $d_q[\pcol(z)] = [\prow(y)] \in E_q^{q+1,0}$;
        \item $\delta(z) = \pr^*(y)$ in $H^{q+1}(E,F_0)$.
    \end{enumerate}
\end{prp}
\begin{proof}
    Let $K :\equiv K_{q+1}$ with basepoint $k_0$, let $\hat z : F_0 \to K_q$ represent $z$, and let $\hat y : B \pto K$ represent $y$. In the language of \cref{re:pairs}, the classes $\delta(z)$ and $\pr^*(y)$ are represented by the outer rectangles of the diagrams
    \[
    \begin{tikzcd}[column sep=2.8em, row sep=2.3em, ampersand replacement=\&]
        F_0 \arrow[r, "\sigma_q \circ \hat z"] \arrow[d] \& \Omega K \arrow[r] \arrow[d] \arrow[dr, phantom, "\lrcorner", very near start] \& \sgtn \arrow[d, "k_0"] \\
        E \arrow[r] \& \sgtn \arrow[r, "k_0"'] \& K
    \end{tikzcd}
    \qquad\text{and}\qquad
    \begin{tikzcd}[column sep=3.4em, row sep=2.3em, ampersand replacement=\&]
        F_0 \arrow[r] \arrow[d] \& \sgtn \arrow[r, equal] \arrow[d, "b_0"'] \arrow[dr, phantom, "\ptd{\hat y}" description] \& \sgtn \arrow[d, "k_0"] \\
        E \arrow[r, "\pr"'] \& B \arrow[r, "\hat y"'] \& K.
    \end{tikzcd}
    \]

    \emph{(ii) implies (i).} If $\delta(z) = \pr^*(y)$, then there merely is a homotopy between the two maps $E \to K$ that respects the homotopies filling the two rectangles.
    It assigns a path $\varphi_b(v) : k_0 = \hat y(b)$ to every $v : F_b$. In other words, $\varphi$ is a map from the family $F$ to the path family of~$K$, over~$\hat y$:
    \[
    \begin{tikzcd}[row sep=small, ampersand replacement=\&]
        F_0 \arrow[r, "\sigma_q \circ \hat z"] \arrow[d] \& \Omega K \arrow[d] \\
        E \arrow[r, "\varphi"] \arrow[d, "\pr"'] \& \tot{k:K}{(k_0 = k)} \arrow[d] \\
        B \arrow[r, "\hat y"] \& K
    \end{tikzcd}
    \]
    The map of the fibers over~$b_0$ is $\sigma_q \circ \hat z$, because $\varphi$ respects these homotopies. (As in the proof of Lemma~\ref{lem:transgression}, we transport along $\ptd{\hat y}$ in the path family of~$K$.) We now proceed as in the proof of Lemma~\ref{lem:transgression}, with this diagram in place of the map of path fibrations. By Lemma~\ref{lem:ends}, the induced map $E_r(\hat y, \varphi) : E_r(K) \to E_r(B,F)$ sends the class $g_q = \cls{\sigma_q\inv}$ in the column to $\cls{\sigma_q\inv \circ \sigma_q \circ \hat z} = z$, and it sends the class $e_{q+1}$ in the row to~$y$. In the universal example, $g_q$ is transgressive and $d_q(g_q) = e_{q+1}$ (Lemma~\ref{lem:universal}). Thus, $z$ is transgressive and $d_q(z) = y$.

    \emph{(i) implies (ii).} Consider the commutative diagram
    \[
    \begin{tikzcd}[column sep=2.4em, row sep=2em, ampersand replacement=\&]
        H^q(E) \arrow[r] \& H^q(F_0) \arrow[r, "\delta"] \& H^{q+1}(E,F_0) \arrow[r] \& H^{q+1}(E) \\
        \& \& H^{q+1}(B) \arrow[u, "\pr^*"] \arrow[ur, "\pr^*"'] \&
    \end{tikzcd}
    \]
    with exact row. By~(i), the class of $\prow(y)$ in $E_\infty^{q+1,0}$ is zero, and hence $\pr^*(y)$ is zero in $H^{q+1}(E)$ by Lemma~\ref{lem:edge}(a). By exactness, it follows that $\pr^*(y) = \delta(z')$ in $H^{q+1}(E,F_0)$ for some $z' \in H^q(F_0)$. We have already shown that $z'$ is then transgressive, with $d_q(z') = y$. Thus, $d_q$ vanishes on $z - z'$, so that $z - z'$ survives to $E_\infty^{0,q}$ and is the restriction of a class of $H^q(E)$ (Lemma~\ref{lem:edge}(b)). By exactness again, $\delta(z) = \delta(z') = \pr^*(y)$.
\end{proof}

For the path family of~$B$, the total space is contractible, so that $\delta$ is an isomorphism. In this case we recover Lemma~\ref{lem:transgression}, with $\sigma^* = \delta\inv \circ \pr^*$.

\subsection{Stability and uniqueness}\label{ss:stability}

\begin{lem}[Cup products suspend to zero]\label{lem:cupsusp}
    Let $(B, b_0)$ be a pointed type, $m, m' \geq 1$, and let $a : B \pto K_m$ and $a' : B \pto K_{m'}$ be pointed maps. Let $c :\equiv \lambda b.\, \mu(a(b), a'(b)) : B \to K_{m+m'}$, which represents $\cls{a} \smile \cls{a'}$ (\cref{ss:recollections}). Then for every pointing of $c$, the map $\Omega c : \Omega B \to \Omega K_{m+m'}$ is homotopic to the constant map. Consequently $\sigma^*(\cls{a} \smile \cls{a'}) = 0$ in $H^{m+m'-1}(\Omega B)$.
\end{lem}
This is the loop-space form of the classical fact that cup products vanish on a suspension \cite[\S 3.2, Ex.~2]{Hatcher}. The version for suspensions is also known in HoTT, see \cite[proof of Prop.~28]{LjuWar}.
\begin{proof}
    Let $\ell : b_0 = b_0$ be a loop. By path algebra, $\ap$ of the function $c$ of two variables splits as
    \[
        \ap_c(\ell) = \ap_{\mu(-,\, a'(b_0))}\big(\ap_a(\ell)\big) \cdot \ap_{\mu(a(b_0),\, -)}\big(\ap_{a'}(\ell)\big),
    \]
    where $\ap_a(\ell)$ is a loop at $a(b_0)$ and $\ap_{a'}(\ell)$ is a loop at $a'(b_0)$. Now $a'(b_0) = \ast$ and $\mu(w, \ast) = \ast$ for all $w$, so the function $\mu(-, a'(b_0)) : K_m \to K_{m+m'}$ is homotopic to the constant function at~$\ast$. Thus, the first factor is $\refl$. Likewise $a(b_0) = \ast$ and $\mu(\ast, z) = \ast$ for all $z$, so $\mu(a(b_0), -)$ is homotopic to a constant function and the second factor is $\refl$. This gives a homotopy $\depfun{\ell}{\ap_c(\ell) = \refl}$, hence $\Omega c(\ell) \equiv \ptd{c}\inv \cdot \ap_c(\ell) \cdot \ptd{c} = \refl$ for all $\ell$. This shows that $\Omega c$ is homotopic to the constant map, and $\sigma^*\cls{c} = \cls{\sigma\inv \circ \Omega c} = 0$.
\end{proof}

\begin{prp}[Stability]\label{prp:stable}
    The operations $\stee{k}$ are stable cohomology operations.
\end{prp}
\begin{proof}
    We show that $l_n(\stee{k}e_n) = \stee{k}e_{n-1}$ for all $n \geq 1$ and $k \geq 0$. We distinguish three cases.
    \begin{itemize}
        \item $k > n$: both sides vanish. Indeed $\stee{k}e_n = 0$, and $l_n(0) = 0$ because $\Omega$ of a constant map is constant; and $\stee{k}e_{n-1} = 0$ since $k > n-1$.
        \item $k = n$: by definition $\stee{n}e_n = e_n^2 = \cls{\id} \smile \cls{\id}$, so $l_n(\stee{n}e_n) = \sigma_{n-1}^*\big(\sigma^*(e_n \smile e_n)\big) = 0$ by Lemma~\ref{lem:cupsusp}. On the other hand $\stee{n}e_{n-1} = 0$, since $n > n-1$.
        \item $0 \leq k \leq n-1$: for $n = 1$ this is the equation $l_1(e_1) = e_0$, which holds by the definition of~$l_1$. Let $n \geq 2$, and put $q :\equiv n-1+k \leq 2n-2$. By Definition~\ref{de:sq}, $\stee{k}e_n = \tau_n(\stee{k}e_{n-1})$ with $\stee{k}e_{n-1} \in T^q_n$. By Corollary~\ref{cor:inverse}, $l_n(\stee{k}e_n) = l_n\big(\tau_n(\stee{k}e_{n-1})\big) = \stee{k}e_{n-1}$.
    \end{itemize}
    The operations are natural by construction, and the classes $\theta_n :\equiv \stee{k}e_n$ satisfy $l_n(\theta_n) = \theta_{n-1}$, which is stability.
\end{proof}

\begin{cor}\label{cor:sq0}
    $\stee{0}e_n = e_n$ for all $n \geq 1$.
\end{cor}
\begin{proof}
    For $n = 1$ this holds by definition. For $n \geq 2$, we get $\stee{0}e_n = \tau_n(\stee{0}e_{n-1}) = \tau_n(e_{n-1})$ by induction. This class is nonzero, because $\tau_n$ is injective, and $e_n$ is the only nonzero element of $H^n(K_n)$ (Lemma~\ref{lem:W}(3)).
\end{proof}

\begin{cor}[Uniqueness]\label{cor:unique}
    Let $k \geq 1$, and suppose given classes $\theta_n \in H^{n+k}(K_n)$, $n \geq 1$, such that $\theta_k = e_k^2$ and $l_n(\theta_n) = \theta_{n-1}$ for all $n \geq 2$. Then $\theta_n = \stee{k}e_n$ for all $n \geq 1$.
\end{cor}
\begin{proof}
    The classes $\stee{k}e_n$ have the same two properties, by Definition~\ref{de:sq} (note $\stee{k}e_k = e_k^2$ also for $k = 1$) and Proposition~\ref{prp:stable}. Applying $l_k, l_{k-1}, \ldots$ to $\theta_k = \stee{k}e_k$, we get $\theta_n = \stee{k}e_n$ for $n \leq k$. For $n > k$ we argue by induction: $l_n(\theta_n) = \theta_{n-1} = \stee{k}e_{n-1} = l_n(\stee{k}e_n)$, and $l_n$ is injective on $H^{n+k}(K_n)$ by Corollary~\ref{cor:inverse}, since $q :\equiv n+k-1 \leq 2n-2$ precisely when $k \leq n-1$.
\end{proof}

\begin{re}[Comparison with \cite{BruSq, LjuWar}]\label{re:comparison}
    The squares $\stee{k} : K_n \to K_{n+k}$ of Brunerie \cite{BruSq}, as studied in \cite{LjuWar}, vanish for $k > n$ by definition, satisfy $\stee{n}x = x^2$ \cite[Prop.~22]{LjuWar} and $\stee{0} = \id$ \cite[Prop.~29]{LjuWar}, and are stable \cite[Thm.~1 and Prop.~28]{LjuWar}\footnote{Numbering as in arXiv v1.}. The stability condition they use is equivalent to ours, so by \cref{cor:unique} their squares agree with ours. Thus, the Cartan formula \cite[Prop.~21]{LjuWar} and the Adem relations \cite[Prop.~30]{LjuWar} transfer to the squares of Definition~\ref{de:sq}.
\end{re}

\begin{lem}[Stable operations commute with the suspension]\label{lem:suspstable}
    Let $\theta$ be a stable cohomology operation of degree~$i$. Then $\sigma^*(\theta y) = \theta(\sigma^* y)$ for every pointed type $B$ and every $y \in H^m(B)$ with $m \geq 2$. In particular, $l_n$ commutes with~$\theta$.
\end{lem}
\begin{proof}
    Let $\hat y : B \pto K_m$ represent $y$, and let $\hat\theta_m : K_m \pto K_{m+i}$ represent $\theta_m = \theta(e_m)$. Then $\sigma^*(\theta y)$ is represented by
    \[
        \sigma_{m+i-1}\inv \circ \Omega(\hat\theta_m \circ \hat y) = \big(\sigma_{m+i-1}\inv \circ \Omega\hat\theta_m \circ \sigma_{m-1}\big) \circ \big(\sigma_{m-1}\inv \circ \Omega\hat y\big).
    \]
    The first factor represents $l_m(\theta_m) = \theta_{m-1}$, and the second one represents $\sigma^*(y)$. The last claim follows, because $l_n = \sigma_{n-1}^* \circ \sigma^*$ and $\theta$ is natural.
\end{proof}

\begin{cor}[Transgression of iterated squares]\label{cor:kudo}
    Let $n \geq 2$ and $J = (j_1, \ldots, j_s)$ with all $j_i \geq 0$, and put $\stee{J} :\equiv \stee{j_1} \cdots \stee{j_s}$ and $q :\equiv n-1+j_1+\dots+j_s$. Then $\stee{J}e_{n-1} = l_n(\stee{J}e_n)$. Consequently $\stee{J}e_{n-1}$ is transgressive in $E_r(K_n)$, with $d_q[\stee{J}e_{n-1}] = [\stee{J}e_n] \in E_q^{q+1,0}(K_n)$.
\end{cor}
\begin{proof}

    The first claim holds, because $l_n$ commutes with all $\stee{j}$ (Lemma~\ref{lem:suspstable}) and $l_n(e_n) = e_{n-1}$ (\cref{de:l}). Indeed, we can move $l_n$ past the squares one by one:
    \[
        l_n(\stee{j_1}\stee{j_2} \cdots \stee{j_s}e_n) = \stee{j_1}\,l_n(\stee{j_2} \cdots \stee{j_s}e_n) = \cdots = \stee{j_1}\stee{j_2} \cdots \stee{j_s}\,l_n(e_n) = \stee{J}e_{n-1}.
    \]%
    The second claim follows from Lemma~\ref{lem:transgression} for $B \equiv K_n$ and $y \equiv \stee{J}e_n$, because $\sigma^*(y)$ corresponds to $l_n(y) = \stee{J}e_{n-1}$ under $\Omega K_n \simeq K_{n-1}$.
\end{proof}

More generally, the Steenrod squares commute with the transgression of every family as in \cref{prp:transgression}: if $z$ is transgressive with transgression~$y$, then $\stee{j}z$ is transgressive with transgression~$\stee{j}y$, because $\delta$ and $\pr^*$ commute with~$\stee{j}$. For $j = |z|$ we have $\stee{j}z = z^2$, and this is the mod~$2$ version of \emph{Kudo's transgression theorem}. We will come back to it in \cref{s:future}, for odd primes.

\subsection{Fiber sequences in the stable range}\label{ss:fibseq}

\begin{lem}[Stable range]\label{lem:stable}
Let $N \ge 2$.
\begin{enumerate}[label=(\alph*)]
\item If $X$ is pointed and $(N-1)$-connected, then $\sigma^* : \rH^{k+1}(X) \to \rH^k(\Omega X)$ is an isomorphism for $k \le 2N-3$.
\item Let $f : A \pto Y$ with $A$ and $Y$ pointed and $(N-1)$-connected, and let $\Omega Y \xrightarrow{i} F \xrightarrow{j} A \xrightarrow{f} Y$ be the corresponding exact sequence of types, where $F :\equiv \fib(f)$. Then $F$ is $(N-2)$-connected and for $1 \le k \le 2N-3$ there is an exact sequence
\[
\rH^k(Y) \xrightarrow{\ f^*\ } \rH^k(A) \xrightarrow{\ j^*\ } \rH^k(F) \xrightarrow{\ \tau\ } \rH^{k+1}(Y) \xrightarrow{\ f^*\ } \rH^{k+1}(A),
\]
where $\tau$ is the unique map with $\sigma^* \circ \tau = i^*$.
\item In (b), $f^*$, $j^*$ and $\tau$ commute with all $\Sq{i}$.
\item In (b), let $C$ be the cofiber of~$j$, and let $\delta : \rH^k(F) \to \rH^{k+1}(C)$ be the connecting map of the cofiber sequence $F \to A \to C$. Let $q : C \to Y$ be the obvious map. Then $q^* : \rH^k(Y) \to \rH^k(C)$ is an isomorphism for $k \le 2N-2$, and $q^* \circ \tau = \delta$.
\end{enumerate}
\end{lem}
\begin{proof}

We start with~(b) and~(d). The long exact sequence of homotopy groups shows that $F$ is $(N-2)$-connected. The following diagram shows how $q : C \to Y$ is defined:
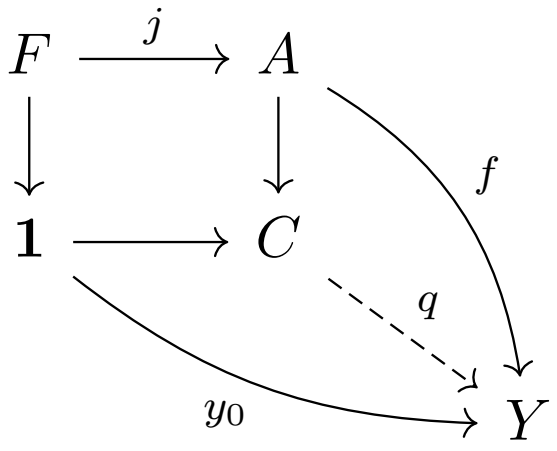
\[
\begin{tikzcd}[column sep=2.6em, row sep=1.7em, ampersand replacement=\&]
F \arrow[r, "j"] \arrow[d] \& A \arrow[d] \arrow[ddr, bend left=25, "f"] \& \\
\sgtn \arrow[r] \arrow[drr, bend right=18, "y_0"'] \& C \arrow[dr, dashed, "q"] \& \\
\& \& Y
\end{tikzcd}
\]
Since $F$ is the pullback of $f$ and $y_0 : \sgtn \to Y$, the map $q$ is the \emph{join} of these two maps in the sense of \cite[Def.~2.1]{RijkeJoin}. Both of them are $(N-2)$-connected, because $A$ and $Y$ are $(N-1)$-connected, and hence $q$ is $(2N-2)$-connected \cite[Thm.~6.9]{RijkeJoin}. It follows that $q^* : \rH^k(Y) \to \rH^k(C)$ is an isomorphism for $k \le 2N-2$ \cite[Lemma~7.5.7]{UF}. Thus, we can replace $C$ by $Y$ in the long exact sequence of the cofiber sequence $F \to A \to C$, up to this degree. This gives the sequence in~(b), with $\tau :\equiv (q^*)\inv \circ \delta$, and~(d).

To prove~(a), we take $A = \sgtn$ and $Y = X$. Then $F = \Omega X$, and $\tau : \rH^k(\Omega X) \to \rH^{k+1}(X)$ is an isomorphism for $k \le 2N-3$ by exactness. We show that it is inverse to~$\sigma^*$. In this case $C = \susp\Omega X$, the map $\delta$ is the suspension isomorphism, and $q$ is the counit of the adjunction $\susp \dashv \Omega$, up to a sign that does not matter mod~$2$. For a pointed map $g : X \pto K_{k+1}$, the composite $g \circ q$ is adjoint to $\Omega g$. Thus, $q^*\cls{g} = \delta(\sigma^*\cls{g})$, i.e.\ $\tau(\sigma^*\cls{g}) = \cls{g}$.

Now we can show that $\sigma^* \circ \tau = i^*$ in~(b). Since $\sigma^*$ is injective by~(a), this determines~$\tau$. The maps $i : \Omega Y \to F$, $\sgtn \to A$ and $\id_Y$ form a map from the fiber sequence $\Omega Y \to \sgtn \to Y$ to the fiber sequence $F \to A \to Y$. By naturality, $\tau$ is the composite of $i^*$ with the corresponding map of the first sequence, and we have just seen that the latter is $(\sigma^*)\inv$.

(c) For $f^*$ and $j^*$ this holds by naturality. The connecting map $\delta$ is the composite of the suspension isomorphism of $F$ and the pullback along the map $C \to \susp F$ that collapses~$A$. Thus, it commutes with all $\Sq{i}$ (\cref{prp:stable,re:susp}), and so does $\tau = (q^*)\inv \circ \delta$.
\end{proof}

\Cref{lem:stable}(b) is the cohomological form of ``fiber sequences are cofiber sequences in the stable range''. One can also easily prove it algebraically, using the Serre spectral sequence of the fibration $F \to A \to Y$. In total degrees $\le 2N-2$, its first page is zero outside of the column $p = 0$ and the row $q = 0$. Thus, the only differentials in this range are the transgressions $H^k(F) \to H^{k+1}(Y)$. Together with the edge maps (\cref{lem:edge}) they form the sequence in~(b), which is known as the \emph{Serre exact sequence}.

\section{Borel's theorem}\label{s:borel}

We prove the key fact needed to calculate the cohomology ring of $K_n$. The proof is rather technical and is recommended for a skip on the first reading. Note that \cite[30.2]{FF}, on which we base most of Part~\ref{part:steenrod}, offer a proof that is not constructive in one place and mistaken in another. Our proof is closer to that of Zeeman \cite{Zeeman58}, which rests on his comparison theorem for spectral sequences \cite{Zeeman}.

Throughout this section, $B$ is a pointed $1$-connected type, $F : B \to \U$ is a family with connected fibers, $E :\equiv \tot{b}{F_b}$ and $F_0 :\equiv F_{b_0}$. We assume:
\begin{enumerate}[label=(B\arabic*)]
\item\label{B1} $H^n(E) = 0$ for $n \ge 1$.
\item\label{B2} We are given a type family $I : \mathbb{N}_{\ge 1} \to \U$ of finite sets $I(m)$, and a class $a_i \in H^m(F_0)$ for all $m \ge 1$ and $i : I(m)$, such that the monomials $a_S :\equiv \prod_{i \in S} a_i$, for finite $S \subseteq \tot{m}{I(m)}$, form a basis of $H^\bullet(F_0)$; such classes are said to form a \emph{simple system of generators}.
\item\label{B3} We are given a class $b_i \in H^{m+1}(B)$ for all $m \ge 1$ and $i : I(m)$, such that each $a_i$ is transgressive with transgression image $b_i$: $\pcol(a_i) \in Z_m^{0,m}$ and $d_m[\pcol a_i] = [\prow b_i]$ in $E_m^{m+1,0}$.
\end{enumerate}
By \ref{B2}, each $H^q(F_0)$ is basised.

An example of a simple system of generators is given by the powers $x_j^{2^k}$, $k \ge 0$, of the generators of a polynomial ring $H^\bullet(F_0) = \F[x_1, x_2, \ldots]$ with finitely many generators in each degree. Indeed every monomial is a product of distinct powers of this form in exactly one way, e.g.\ $x_1^5x_2^2 = x_1 \cdot x_1^4 \cdot x_2^2$.

\begin{thm}[Borel]\label{thm:borel}
Assume \ref{B1}--\ref{B3}, and let $R$ be the polynomial ring over $\F$ with a generator $y_i$ of degree $m+1$ for all $m \ge 1$ and $i : I(m)$. Then the ring map $\varphi : R \to H^\bullet(B)$, $y_i \mapsto b_i$, is an isomorphism.
\end{thm}

The hypotheses are data. In our application, the elements $b_i$ are indeed ``given'' as they are canonical (\cref{s:serre}).

\subsection{The model}
We compare the pages $E_r$ with an algebraic model, in which $y_i$ plays the role of $b_i$, and a symbol $x_S$ plays the role of~$a_S$.
\begin{de}\label{de:model}
Let $M$ be the free $R$-module on the symbols $x_S$, one for each finite $S \subseteq \tot{m}{I(m)}$. We regard $M$ as bigraded: if $g \in R$ has degree $p$ and $a_S$ has degree $q$, then the multiple $g\,x_S$ of $x_S$ has bidegree $(p,q)$. For $r \ge 1$ let $R_r \subseteq R$ be the polynomial ring on the $y_i$ with $i : I(m)$ and $m \ge r$, and let $M_r \subseteq M$ be the free $R_r$-module on the $x_S$ with $S \subseteq \tot{m \ge r}{I(m)}$. Finally, let $\delta_r$ be the $R_r$-linear map
\[
\delta_r : M_r \to M_r, \qquad \delta_r(x_S) :\equiv \sum_{i \in S \cap I(r)} y_i\,x_{S \setminus \{i\}},
\]
where we regard $I(r)$ as a subset of $\tot{m}{I(m)}$.
\end{de}
Each $M_r^{p,q}$ is basised by its elements $y\,x_S$ for which $y$ is a monomial, since there are finitely many generators in each degree and all have positive degree. $\delta_r$ has bidegree $(r+1,-r)$, like the differential $d_r$ of the Serre spectral sequence.

\begin{lem}\label{lem:model}
$\delta_r \circ \delta_r = 0$, $M_{r+1} \subseteq \ker \delta_r$, and $\ker \delta_r = M_{r+1} \oplus \im \delta_r$. In particular $M_{r+1} \to H(M_r,\delta_r)$ is an isomorphism. Moreover $M_r^{p,q} = 0$ for $1 \le q < r$, and $M_r^{p,0} = 0$ for $0 < p \le r$.
\end{lem}
\begin{proof}
In $\delta_r(\delta_r(x_S))$ every term $y_iy_j\,x_{S \setminus \{i,j\}}$ occurs twice, so $\delta_r \circ \delta_r = 0$. If $S \subseteq \tot{m > r}{I(m)}$, then $\delta_r(x_S)$ is an empty sum, so $M_{r+1} \subseteq \ker\delta_r$.

To compute $\ker\delta_r$, we construct a chain homotopy. Choose a linear order on the finite set~$I(r)$. Let $w = y\,x_S$ be a basis element of $M_r$, i.e.\ let $y$ be a monomial. We say that $i : I(r)$ \emph{occurs} in $w$ if $y$ is divisible by $y_i$ or $i \in S$. Then $M_{r+1}$ is spanned by those $w$ in which no $i : I(r)$ occurs. Let $h : M_r \to M_r$ be the linear map with $h(w) :\equiv 0$ for these~$w$, and
\[
h(y\,x_S) :\equiv
\begin{cases}
0 & \text{if } i \in S,\\
(y/y_i)\,x_{S \cup \{i\}} & \text{if } i \notin S,
\end{cases}
\qquad \text{where $i$ is the first element of $I(r)$ that occurs in } y\,x_S,
\]
for all the others. We claim that $h(\delta_r(w)) + \delta_r(h(w)) = w$ for these other~$w$. Here $\delta_r$ moves an index from $S$ to the monomial, and $h$ moves one back, so in all the terms below the same elements of $I(r)$ occur as in~$w$, and the first one is~$i$. If $i \in S$, then $h(w) = 0$, and
\[
h(\delta_r(w)) = h\bigl(y\,y_i\,x_{S \setminus \{i\}}\bigr) + \sum_{j \in S \cap I(r),\ j \neq i} h\bigl(y\,y_j\,x_{S \setminus \{j\}}\bigr) = y\,x_S + 0 = w.
\]
If $i \notin S$, then
\[
\delta_r(h(w)) = \delta_r\bigl((y/y_i)\,x_{S \cup \{i\}}\bigr) = y\,x_S + \sum_{j \in S \cap I(r)} (y/y_i)\,y_j\,x_{(S \cup \{i\}) \setminus \{j\}} = w + h(\delta_r(w)).
\]

Now let $u \in \ker\delta_r$, and write $u = u' + u''$, where $u' \in M_{r+1}$ and $u''$ is a sum of basis elements in which some $i : I(r)$ occurs. By the claim, $h(\delta_r(u'')) + \delta_r(h(u'')) = u''$. Moreover $\delta_r(u'') = \delta_r(u) - \delta_r(u') = 0$, so $u'' = \delta_r(h(u''))$. Hence $\ker\delta_r = M_{r+1} + \im\delta_r$. This sum is direct, because the elements of $M_{r+1}$ are sums of basis elements in which no $i : I(r)$ occurs, and the elements of $\im\delta_r$ are sums of basis elements in which one does.

The last two statements hold because the $x_S$ in $M_r$ with $S \neq \varnothing$ have degree $\ge r$ and the $y_i$ in $R_r$ have degree $\ge r+1$.
\end{proof}

\begin{lem}\label{lem:comparison}
Let $r \ge 1$, $g \in R_r$ and $S \subseteq \tot{m \ge r}{I(m)}$ finite. Then $\prow(\varphi(g))\,\pcol(a_S) \in Z_r$. Let $f_r : M_r \to E_r$ be the linear map with $f_r(g\,x_S) :\equiv [\prow(\varphi(g))\,\pcol(a_S)] \in E_r \equiv Z_r/B_r$. Then:
\begin{enumerate}[label=(\roman*)]
\item $f_1^{p,q} = \kappa \circ (\varphi_p \otimes \theta_q)$, where $\varphi_p : R^p \to H^p(B)$ is the component of~$\varphi$, $\kappa$ is the isomorphism of \cref{lem:constcoeff}, and $\theta_q : x_S \mapsto a_S$ is an isomorphism from the span of the $x_S$ of degree $q$ to $H^q(F_0)$ by \ref{B2}. In particular $f_1^{p,q}$ is an isomorphism whenever $\varphi_p$ is, and $f_1^{p,0} = \prow \circ \varphi_p$.
\item $f_r \circ \delta_r = d_r \circ f_r$.
\item For $u \in M_{r+1}$, $f_r(u) \in \ker d_r$ and its class in $E_{r+1} \cong H(E_r, d_r)$ is $f_{r+1}(u)$. That is, $f_{r+1} = H(f_r)$ under \cref{lem:model}.
\end{enumerate}
\end{lem}
\begin{proof}
Elements of the bottom row lie in $Z_\infty$, and $\pcol(a_i) \in Z_m \subseteq Z_r$ for $i : I(m)$ with $m \ge r$. Both $\prow$ and $\pcol$ are multiplicative (by (E4); for $\pcol$ see \cref{ss:ss}), and $Z_r$ is closed under products; this proves the first claim. (i) holds by the definition of $\kappa$.

(ii) We suppress $\prow$ and $\pcol$ from the notation. By the Leibniz rule, and since the bottom row consists of $d_r$-cycles,
\[
d_r f_r(g\,x_S) = [\varphi(g)]\cdot d_r[a_S] = \sum_{i \in S} [\varphi(g)]\, d_r[a_i]\, [a_{S\setminus\{i\}}].
\]
Let $i : I(m)$. If $m > r$, then $a_i \in Z_{r+1}$, so $d_r[a_i] = 0$; if $m = r$, then $d_r[a_i] = [b_i] = [\varphi(y_i)]$ by \ref{B3}. With $[x][y] = [xy]$ this is $\sum_{i \in S \cap I(r)} [\varphi(g\,y_i)\, a_{S \setminus\{i\}}] = f_r(\delta_r(g\,x_S))$.

(iii) For $g\,x_S \in M_{r+1}$ the element $\varphi(g)\,a_S$ lies in $Z_{r+1}$ by the first claim. Hence its class in $E_r$ lies in $Z_{r+1}/B_r = \ker d_r$, and its image in $E_{r+1} = Z_{r+1}/B_{r+1}$ is $f_{r+1}(g\,x_S)$.
\end{proof}

\begin{lem}\label{lem:chase}
Let $(p,q)$ be a bidegree and $r \ge 1$.
\begin{enumerate}[label=(\alph*)]
\item If $f_r$ is injective at $(p,q)$ and surjective at $(p-r-1,q+r)$, then $f_{r+1}$ is injective at $(p,q)$.
\item If $f_r$ is surjective at $(p,q)$ and injective at $(p+r+1,q-r)$, then $f_{r+1}$ is surjective at $(p,q)$.
\end{enumerate}
At bidegrees outside the first quadrant both sides vanish, and the conditions hold trivially.
\end{lem}
\begin{proof}
(a) Let $m \in \ker\delta_r$ at $(p,q)$ with $f_{r+1}[m] = 0$, i.e.\ $f_r(m) = d_r(e)$. Write $e = f_r(m')$; then $f_r(m - \delta_r m') = 0$, so $m = \delta_r m'$. (b) Let $e \in \ker d_r$ at $(p,q)$, $e = f_r(m)$. Then $f_r(\delta_r m) = d_r e = 0$, so $\delta_r m = 0$ and $[e] = f_{r+1}[m]$.
\end{proof}

\subsection{Proof of Borel's theorem}
\begin{proof}[Proof of \cref{thm:borel}]
We show by induction on $d$ that $\varphi_d$ is bijective. For $d = 0$ both sides are $\F$, as $B$ is connected. For $d = 1$ both sides vanish: the generators $y_i$ have degree $\ge 2$, and $H^1(B) = 0$ as $B$ is $1$-connected (\cref{lem:vanishing}). Let $d \ge 2$ and assume that $\varphi_{d'}$ is bijective for $d' < d$. ``Total degree'' means $p+q$; $d_r$ raises it by one.

\emph{Step 1.} $f_1$ is bijective at every $(p,q)$ with $p < d$, by \cref{lem:comparison}(i).

\emph{Step 2.} For all $r \ge 1$:
\begin{enumerate}[label=(\roman*)]
\item $f_r$ is injective at every $(p,q)$ with $p+q \le d$ and $p < d$;
\item $f_r$ is surjective at every $(p,q)$ with $p+q \le d-2$, and at every $(p,q)$ with $p+q = d-1$ and $q \ge r$.
\end{enumerate}
We use induction on~$r$. For $r = 1$, this follows from Step~1. Assume (i) and~(ii) for~$r$. For~(i) at $r+1$, we apply \cref{lem:chase}(a). The bidegree $(p-r-1, q+r)$ has total degree $\le d-1$ and fiber degree $\ge r$, so $f_r$ is surjective there by~(ii). For~(ii) at $r+1$, we apply \cref{lem:chase}(b). The bidegree $(p+r+1, q-r)$ has total degree $\le d$, and total degree exactly $d$ only if $q \ge r+1$, i.e.\ if its fiber degree is positive. Thus, its column is $< d$ (or it lies outside the first quadrant), so $f_r$ is injective there by~(i).

\emph{Step 3.} For $1 \le r \le d-1$, $f_{r+1}$ is surjective at $\beta :\equiv (d-r-1,r)$. Let $r' \ge r+1$. The differential $d_{r'}$ lowers the fiber degree by~$r'$. In particular, it vanishes on $E_{r'}^\beta$, because it lands in fiber degree $r - r' < 0$. The differential $d_{r'}$ that lands in $E_{r'}^\beta$ starts at $\beta' :\equiv (d-r-r'-2,\ r+r')$, which has total degree $d-2$. We get $E_{r'+1}^\beta = E_{r'}^\beta / d_{r'}(E_{r'}^{\beta'})$, and likewise for $M$ and~$\delta_{r'}$. For $r' > \max(d-r-1,r)$ we have $E_{r'}^\beta = E_\infty^\beta = 0$ by \ref{B1}, since the total degree $d-1$ is positive. We descend: if $f_{r'+1}$ is surjective at $\beta$ for some $r' \ge r+1$, take $e \in E_{r'}^\beta$; its image in $E_{r'+1}^\beta$ is $[f_{r'}(m)]$ for some $m$, so $e - f_{r'}(m) \in d_{r'}(E_{r'}^{\beta'}) = d_{r'} f_{r'}(M_{r'}^{\beta'}) = f_{r'}\delta_{r'}(M_{r'}^{\beta'})$, using surjectivity at $\beta'$ (Step~2). It follows that $f_{r'}$ is surjective at~$\beta$.

\emph{Step 4.} For $1 \le r \le d-1$, $f_r$ restricts to an isomorphism $\delta_r(M_r^\beta) \cong d_r(E_r^\beta)$, $\beta = (d-r-1,r)$. By Step~2, $f_r$ is bijective at $\beta$. We claim $f_r(\ker \delta_r^\beta) = \ker d_r^\beta$. Let $e \in \ker d_r^\beta$. By Step~3, $[e] = f_{r+1}[m] = [f_r(m)]$ with $m \in \ker \delta_r^\beta$, so $e - f_r(m)$ lies in the image of the differential into $\beta$, which is $f_r(\im \delta_r) \subseteq f_r(\ker\delta_r)$ by surjectivity in total degree $d-2$. As $f_r$ is bijective at $\beta$ and matches the kernels, it induces an isomorphism $M_r^\beta/\ker\delta_r \cong E_r^\beta/\ker d_r$, which is the claim.

\emph{Step 5.} $f_r^{d,0}$ is bijective for $r = d, d-1, \ldots, 1$. For $r = d$: $E_d^{d,0} = E_\infty^{d,0} = 0$ by \ref{B1} (differentials into $(d,0)$ start in column $d-r-1 < 0$ from page $d$ on), and $M_d^{d,0} = 0$ by \cref{lem:model}. For $1 \le r \le d-1$, since no differential leaves the bottom row, we have short exact sequences
\[
0 \to \delta_r(M_r^\beta) \to M_r^{d,0} \to M_{r+1}^{d,0} \to 0, \qquad 0 \to d_r(E_r^\beta) \to E_r^{d,0} \to E_{r+1}^{d,0} \to 0,
\]
and $f_r$ maps the first to the second, inducing $f_{r+1}^{d,0}$ on the quotients (\cref{lem:comparison}(iii)). By Step~4 and the five lemma, $f_r^{d,0}$ is bijective if $f_{r+1}^{d,0}$ is.

For $r = 1$, Step~5 says that $f_1^{d,0} = \prow \circ \varphi_d$ is bijective. This completes the induction. Since $\varphi$ is a ring map, it is a ring isomorphism.
\end{proof}

\section{Serre's theorem}\label{s:serre}

A sequence $I = (i_1, \ldots, i_k)$ of positive integers is said to be \emph{admissible} if $i_l \ge 2i_{l+1}$ for $l < k$; the empty sequence is admissible. Put $|I| :\equiv \sum_l i_l$, $\exc(I) :\equiv i_1 - i_2 - \cdots - i_k$ (and $\exc(\varnothing) :\equiv 0$), and $\Sq{I} :\equiv \Sq{i_1}\cdots\Sq{i_k}$.

\begin{thm}[Serre]\label{thm:serre}
For $n \ge 1$ the ring map
$$\F[z_I : I \text{ admissible},\ \exc(I) < n] \to H^\bullet(K_n),$$
$z_I \mapsto \Sq{I}e_n$, is an isomorphism. In particular every $H^d(K_n)$ is basised, by monomials, and has decidable equality.
\end{thm}

\begin{lem}[{\cite[30.3, Lemma]{FF}}]\label{lem:excess}
Let $n \ge 2$. For $I$ admissible with $\exc(I) < n-1$ and $k \ge 0$, put $d :\equiv n-1+|I|$ and $J(I,k) :\equiv (2^{k-1}d, \ldots, 2d, d, I)$ (with $J(I,0) :\equiv I$). Then $(I,k) \mapsto J(I,k)$ is a bijection onto the set of admissible $J$ with $\exc(J) < n$, and $\Sq{J(I,k)}e_{n-1} = (\Sq{I}e_{n-1})^{2^k}$.
\end{lem}
\begin{proof}
For every class $x$ we have $x^2 = \Sq{|x|}x$, so the last claim follows by induction on $k$. $J(I,k)$ is admissible since $\exc(I) = 2i_1 - |I| < n-1$ gives $d > 2i_1$. For $k \ge 1$, $\exc(J(I,k)) = d - |I| = n-1$. Conversely, let $J = (j_1, \ldots, j_m)$ be admissible with $\exc(J) < n$. If $\exc(J) < n-1$, then $J = J(J,0)$. If $\exc(J) = n-1 > 0$, let $s$ be the least index with $j_s - 2j_{s+1} > 0$ (where $j_{m+1} :\equiv 0$), and $I :\equiv (j_{s+1}, \ldots, j_m)$. Then $j_l = 2j_{l+1}$ for $l < s$, $j_s = \exc(J) + |I| = n-1+|I|$, and $\exc(I) = n-1-(j_s - 2j_{s+1}) < n-1$, so $J = J(I,s)$. The two constructions are mutually inverse.
\end{proof}

\begin{proof}[Proof of \cref{thm:serre}]
For $n = 1$, only $I = \varnothing$ has excess $< 1$, and $H^\bullet(K_1) = \F[e_1]$ by \cref{cor:RPinfty}. Let $n \ge 2$ and apply \cref{thm:borel} to the path family of $K_n$. The base $K_n$ is $1$-connected, the fibers are $(n-2)$-connected, hence connected, and the total space is contractible, so \ref{B1} holds. Identify $F_0 = \Omega K_n$ with $K_{n-1}$ via $\sigma_{n-1}$. By induction $H^\bullet(K_{n-1})$ is polynomial on the $z_I$ with $\exc(I) < n-1$, so the powers $z_I^{2^k}$ form a simple system of generators (see the example in \cref{s:borel}). By \cref{lem:excess} they are the classes $a_J :\equiv \Sq{J}e_{n-1}$, $J$ admissible with $\exc(J) < n$; there are finitely many in each degree, which gives \ref{B2}. By Kudo's theorem (\cref{cor:kudo}), each $a_J$ is transgressive with transgression $b_J :\equiv \Sq{J}e_n$, which gives \ref{B3}. \Cref{thm:borel} gives the claim.
\end{proof}

\begin{cor}[Stable range]\label{cor:stablerange}
For $0 \le k < n$, the classes $\Sq{I}e_n$ with $I$ admissible and $|I| = k$ form a basis of $H^{n+k}(K_n)$, and $l_n(\Sq{I}e_n) = \Sq{I}e_{n-1}$.
\end{cor}
\begin{proof}
By \cref{thm:serre}, the products of the classes $\Sq{I}e_n$ with $I$ admissible and $\exc(I) < n$ form a basis of $H^\bullet(K_n)$. Each of these classes has degree $\ge n$, so a product of degree $n+k < 2n$ consists of a single class $\Sq{I}e_n$, with $|I| = k$. The condition $\exc(I) < n$ holds automatically, because $\exc(I) \le |I| = k < n$. The last claim holds because $l_n$ commutes with all $\Sq{j}$ (\cref{lem:suspstable}) and $l_n(e_n) = e_{n-1}$.
\end{proof}

\begin{de}[The Steenrod algebra]\label{de:A}
For $k \ge 0$ let $\A^k :\equiv H^{n+k}(K_n)$ for any $n \ge k+2$. The maps $l_n$ identify these for different $n$ (\cref{cor:inverse}, \cref{cor:stablerange}), and $\A^k$ is the group of stable operations of degree $k$ in the sense of \cref{de:stableop}: a compatible family is determined by any one member in the stable range. Composition of representatives makes $\A :\equiv \bigoplus_k \A^k$ a graded algebra, which acts naturally on $H^\bullet(X)$ and $\rH^\bullet(X)$ for all $X$, compatibly with $\sigma^*$ and with suspension isomorphisms. By \cref{cor:stablerange}, \emph{the admissible monomials $\Sq{I}$ with $|I| = k$ form a basis of $\A^k$} (cf.\ \cite[30.4]{FF}).
\end{de}

\begin{cor}[Products of Eilenberg--Mac Lane spaces]\label{cor:GEM}
Let $G = \prod_{j=1}^r K_{m_j}$ with $m :\equiv \min_j m_j \ge 2$, and $\iota_j :\equiv \pr_j^* e_{m_j}$. In degrees $< 2m$, $\rH^\bullet(G)$ is the free $\A$-module on $\iota_1, \ldots, \iota_r$: the classes $\Sq{I}\iota_j$ with $I$ admissible and $m_j + |I| < 2m$ form a basis. Pointed maps $G' \pto G$ between such products correspond, up to (mere) homotopy, to tuples of classes in $\rH^{m_j}(G')$.
\end{cor}
\begin{proof}
By \cref{thm:kunneth}, which applies because each $K_{m_j}$ has finite type by \cref{thm:serre}, $H^\bullet(G) \cong \bigotimes_j H^\bullet(K_{m_j})$. A product of two classes of positive degree has degree $\ge 2m$, so in degrees $< 2m$ we get $\bigoplus_j \rH^\bullet(K_{m_j})$, and \cref{cor:stablerange} applies. The last statement holds because $G$ is a product and pointed maps into $K_{m_j}$ up to homotopy are $\rH^{m_j}$.
\end{proof}

\section{\texorpdfstring{The Cartan formula, the Adem relations and the structure of $\A$}{The Cartan formula, the Adem relations and the structure of A}}\label{s:adem}

\begin{restatable}[Cartan formula]{thm}{thmCartan}\label{thm:cartan}
For every type $X$, $x \in H^m(X)$, $y \in H^n(X)$ and $k \ge 0$: $\Sq{k}(xy) = \sum_{i+j=k} \Sq{i}x \cdot \Sq{j}y$.
\end{restatable}

\begin{restatable}[Adem relations]{thm}{thmAdem}\label{thm:adem}
For $0 < a < 2b$: $\displaystyle \Sq{a}\Sq{b} = \sum_{c=0}^{\lfloor a/2 \rfloor} \binom{b-c-1}{a-2c} \Sq{a+b-c}\Sq{c}$ (coefficients mod~$2$).
\end{restatable}

As we have seen in \cref{re:comparison}, both theorems follow from \cite[Props.~21 and~30]{LjuWar}. \Cref{s:cartanproofs} contains proofs that do not use the comparison with \cite{LjuWar}. They follow \cite[29.3 and 30.5]{FF} and deduce both theorems from Serre's theorem.

\begin{cor}[Structure of $\A$]\label{cor:Astructure}
\begin{enumerate}[label=(\alph*)]
\item By the Adem relations, any monomial $\Sq{i_1}\cdots\Sq{i_k}$ can be rewritten as a sum of admissible ones. The rewriting terminates, because each step moves to lexicographically larger sequences among the finitely many sequences with the same sum (in \cref{thm:adem}, $a+b-c > a$). In particular, the multiplication of $\A$ is computable.
\item $\A$ is generated as an algebra by the $\Sq{2^j}$, and none of them is decomposable, i.e.\ a sum of products of operations of positive degree.
\item $\A$ is a cocommutative Hopf algebra in the sense of \cite[\S 2]{Milnor58} (no antipode is required), with $\psi(\Sq{k}) = \sum_{i+j=k} \Sq{i} \otimes \Sq{j}$. Here $\psi(\theta)$ is defined by $\theta(e_m \wedge e_n) = \sum \theta'(e_m) \wedge \theta''(e_n)$ in $\rH^\bullet(K_m \wedge K_n) \cong \rH^\bullet(K_m) \otimes \rH^\bullet(K_n)$ for $m, n > |\theta|+1$. By naturality, $\theta(x \wedge y) = \sum \theta'(x) \wedge \theta''(y)$ for all $x, y$ of degree $> |\theta|+1$. For classes of lower degree this follows by stability, if we suspend $x$ and $y$ often enough (\cref{lem:suspcross}). Hence $\psi$ is an algebra map, and it is coassociative and cocommutative; \cref{thm:cartan} computes $\psi(\Sq{k})$.
\end{enumerate}
\end{cor}
\begin{proof}
(a) follows from \cref{thm:adem}. (b) By induction on $k$, it suffices to prove that if $k$ is not a power of $2$, then $\Sq{k}$ is decomposable. Write $k = a + 2^j$ with $0 < a < 2^j$. In \cref{thm:adem} for $\Sq{a}\Sq{2^j}$ the coefficient of $\Sq{k}\Sq{0}$ is $\binom{2^j-1}{a} \equiv 1$, so $\Sq{k} = \Sq{a}\Sq{2^j} + \sum_{c \ge 1} (\ldots)\,\Sq{k-c}\Sq{c}$. Now let $x :\equiv e_1$. By the Cartan formula, $\Sq{i}(x^{2^j}) = 0$ for $0 < i < 2^j$, while $\Sq{2^j}(x^{2^j}) = x^{2^{j+1}} \neq 0$. A decomposable operation of degree~$2^j$ is a sum of monomials whose last factor is some $\Sq{i}$ with $0 < i < 2^j$, so it sends $x^{2^j}$ to~$0$. Thus, $\Sq{2^j}$ is not decomposable. (c) was explained in the statement.
\end{proof}

\begin{cor}[Maps between Eilenberg--Mac Lane spaces]\label{cor:complete}
Let $n \ge 1$ and $m \ge 0$.
\begin{enumerate}[label=(\alph*)]
\item Every map $K_n \to K_m$ is merely homotopic to a polynomial in iterated Steenrod squares, i.e.\ every class in $H^m(K_n)$ is a polynomial in the classes $\Sq{I}e_n$.
\item All relations between such polynomials follow from additivity, the Cartan formula, the Adem relations, $\Sq{0} = \id$, $\Sq{|x|}x = x^2$, and $\Sq{i}x = 0$ for $i > |x|$.
\end{enumerate}
\end{cor}
\begin{proof}
(a) follows from \cref{thm:serre}. (b) By additivity and the Cartan formula, every expression built from $e_n$ with sums, products and squares equals a polynomial in the classes $\Sq{I}e_n$. By the Adem relations and $\Sq{0} = \id$, we may assume that every $I$ in it is admissible. Write $I = (i_1, I')$, so that $i_1 = \exc(I) + |I'|$, while $\Sq{I'}e_n$ has degree $n + |I'|$. If $\exc(I) > n$, then $\Sq{I}e_n = 0$. If $\exc(I) = n$, then $\Sq{I}e_n = (\Sq{I'}e_n)^2$, where $I'$ is admissible, shorter than $I$, and $\exc(I') \le \exc(I)$; so this step can be repeated. We are left with a polynomial in the $\Sq{I}e_n$ with $I$ admissible and $\exc(I) < n$. By \cref{thm:serre}, it represents $0$ only if it is the zero polynomial.
\end{proof}

\part{The Adams spectral sequence}\label{part:adams}

\section{The Adams tower}\label{s:tower}

Recall from \cref{ss:towerss} that a tower $\cdots \to W_{q+1} \to W_q \to \cdots$ gives rise to a spectral sequence
\[
E_1 = \pi_n(F_q) \Longrightarrow \pi_{n+1}(W),
\]
where $F_q$ is the fiber of $W_{q+1} \to W_q$ and $W$ is the colimit of the tower. This spectral sequence computes $\pi_{n+1}(W)$ from $\pi_n(F_q)$ (up to the elements that lift to all stages $\pi_{n+1}(W_q)$, which are zero if, for instance, these groups vanish for large~$q$). For this to specialize to something useful, we want the fibers to lend themselves to an analysis by homotopy groups. A natural choice would be a Whitehead tower, where the fibers have the simplest homotopy groups possible: the fiber of the map of connected covers $B^{q+1} \to B^q$ (\cref{de:cover}) is $K_{q-1}(\pi_q(B))$. The resulting spectral sequence is ``silly'': its signature is ${\pi_q(B) \Longrightarrow \pi_q(B)}$, and all its differentials are~$0$.

The \emph{Federer spectral sequence} \cite[Ex.~3.22]{Mult} is obtained after one step aimed at making this interesting; namely, we parametrize types $B$, getting a family $B(a), a:A$, and apply the dependent section functor $\depfun{a:A}{(-)}$ to the Whitehead towers of the types $B(a)$. This functor commutes with limits but not truncations, so the fibers of the new tower are the interesting yet tractable types $\depfun{a:A}{K_{q-1}(\pi_q(B(a)))}$, whose homotopy groups are cohomology groups of~$A$. The spectral sequence has signature
\[
H^p\bigl(A;\lambda a.\,\pi_q(B(a))\bigr) \Longrightarrow \pi_{q-p}\bigl(\depfun{a:A}{B(a)}\bigr).
\]
(Here we assume that the types $B(a)$ are $m$-truncated for some~$m$. Then the stages with $q > m$ are contractible, so only $0$ lifts to all stages.) The Serre spectral sequence is obtained from this one by putting $B(a) :\equiv (F(a) \to K_m)$, where $F$ is a type family over~$A$ and $m$ is large (see the diagram in \cref{ss:ss}).

The Adams spectral sequence takes a different step from the silly spectral sequence: instead of killing homotopical information, it kills \emph{cohomology} in a certain range. The fibers are then the products $\Omega Y_s$ of Eilenberg--Mac Lane spaces, so we can hope to understand the starting page of the spectral sequence algebraically.

The Adams tower starts with $X(0) = S^N$, which is also its colimit, because we continue the tower by identity maps for $s < 0$. The stage $X(s+1)$ is the fiber of a map $g_s : X(s) \to Y_s$, which is chosen so that all cohomology classes of $X(s)$ in the range are pulled back from~$Y_s$. As for the limit of the tower, this time the stages do not become contractible, and we have to ask which elements lift to all of them. Let $k$ be in the range. An element of $\pi_k(X(s))$, given by a map $\alpha : S^k \to X(s)$, lifts to $X(s+1)$ if and only if $g_s \circ \alpha$ is null. This is the case if and only if $\alpha^* = 0$ in cohomology, by the choice of~$g_s$. This means that at each stage we remove the elements of the homotopy groups that make an appearance in cohomology, i.e.\ those with $\alpha^* \neq 0$. Multiples of $2$ are not among these: as our coefficients are $\F$, we have $(2\alpha)^* = 2\alpha^* = 0$. It follows that all multiples of $2^s$ in $\pi_k(S^N)$ lift to~$X(s)$. In particular, the elements of odd order lift to all stages. We will see in \cref{s:convergence} that they are the only ones, so that the Adams spectral sequence computes $\pi_k(S^N)$ up to elements of odd order.

Interestingly, the same tower gives rise to a different spectral sequence if we apply cohomology instead of homotopy groups, as a consequence of the ``stability'' in the sense of \cref{lem:stable}. The resulting two spectral sequences are, on the first page, dual to each other, the way homotopy groups are dual to cohomology. The duality allows us to bridge them. This is what gives the algebraic description $E_2 = \Ext_\A(\F,\F)$ of the starting page of the Adams spectral sequence (\cref{thm:E2}).

Classically, the Adams spectral sequence is built from spectra. We use spaces instead: pointed $(N-1)$-connected types for a large~$N$, of which we only use the cohomology in degrees $\le 2N-3$; we will call these degrees the \emph{stable range}. In this stable range, a fiber sequence gives the same long exact sequence in cohomology as a cofiber sequence would (\cref{lem:stable}) -- this is all the stable homotopy theory we will need. A crucial fact we will use is that the groups $\pi_k(S^m)$ are finitely presented for $k \ge 2$ \cite{BC,BLMM}; \cref{s:fp} collects the facts about finitely presented abelian groups that we need.

By the Freudenthal suspension theorem \cite[Thm.~8.6.4]{UF}, the group $\pi_{N+n}(S^N)$ does not depend on $N$ for $N \ge n+2$; it is called the \emph{stable stem} $\pist{n}$.

In \cref{ss:modules} we fix the language of modules over the Steenrod algebra. Then we define Adams towers (\cref{ss:adamstowers}) and their spectral sequence (\cref{ss:adamsss}). In \cref{s:E2} we compute the cohomology of the stages. This will allow us to construct the tower and to identify the second page with $\Ext$. Finally, we prove in \cref{s:convergence} that the spectral sequence converges to the $2$-primary part of the stable stems.

\subsection{\texorpdfstring{Graded modules over $\A$}{Graded modules over A}}\label{ss:modules}

The cohomology of a pointed type is a module over the Steenrod algebra, and the maps $g_s$ that determine the Adams tower are chosen through generators of such modules. So, we first fix the language.

\begin{de}[Graded vector spaces]\label{de:gradedvs}
A family $V = (V^n)_{n \in \ZZ}$ of vector spaces over $\F$ is called a \emph{graded vector space}. An element of $V^n$ is called an \emph{element of $V$ of degree~$n$}, and by an element of $V$ we always mean an element of some degree. (Classically, $V$ is the direct sum $\bigoplus_n V^n$, and these are called its \emph{homogeneous} elements.) $V$ is said to be \emph{of finite type} if each $V^n$ is finite-dimensional, and \emph{bounded below} if $V^n = 0$ for all $n$ below some given $n_0$. For $k \in \ZZ$, the graded vector space $\Sigma^k V$ with $(\Sigma^k V)^n :\equiv V^{n-k}$ is called the \emph{shift} of $V$ by~$k$; it moves every element up by $k$ degrees\footnote{The notation comes from the suspension isomorphism $\rH^\bullet(\susp X) \cong \Sigma\rH^\bullet(X)$ (\cref{re:susp}).}.
\end{de}

\begin{de}[Graded $\A$-modules]\label{de:Amodule}
A graded vector space $V$ with linear maps $\A^i \otimes V^n \to V^{n+i}$, $a \otimes v \mapsto av$, which are associative and unital, is called a \emph{graded $\A$-module}. Linear maps between graded $\A$-modules that preserve degrees and commute with the action are called maps of $\A$-modules.
\end{de}
\begin{exa}
Here are some examples of $\A$-modules:
\begin{itemize}
\item The field $\F$ in degree $0$, with $0$ in all other degrees and with $\Sq{i}$ acting by zero for $i > 0$, is called the \emph{trivial module} and denoted~$\F$. For a graded $\A$-module $V$ and $t \in \ZZ$, we denote by $\Hom_\A(V,\F)^t$ the vector space of maps of $\A$-modules $V \to \Sigma^t\F$.
\item The module $\bigoplus_j \Sigma^{n_j}\A$ is called the \emph{free module} on generators $b_1, \ldots, b_r$ of degrees $n_1, \ldots, n_r$.
\item Let $\Abar :\equiv \bigoplus_{k>0}\A^k$. The quotient $QV :\equiv V/\Abar V$ of a graded $\A$-module~$V$ is called the space of \emph{indecomposables} of~$V$. Accordingly, the elements of $\ker(V \to QV)$ are called \emph{decomposables}.
\end{itemize}
\end{exa}

\begin{exa}\label{exa:modules}
For a pointed type $X$, $\rH^\bullet(X)$ is a graded $\A$-module, with $\Sq{i}$ acting by the Steenrod squares. For instance, $\rH^\bullet(S^N) \cong \Sigma^N\F$. For a finite product $Y = \prod_j K_{m_j}$ with all $m_j \ge N$, the module $\rH^\bullet(Y)$ is free on the fundamental classes in degrees $< 2N$ (\cref{cor:GEM}).
\end{exa}

\begin{re}\label{lem:nakayama}
Note that if $V$ is bounded below, then $\{v_j\}$ generate $V$ in degrees $\le c$ if and only if the classes of the $v_j$ span $QV$ in degrees $\le c$. In particular, $V$ needs at least $\dim(QV^n)$ generators of degree~$n$, and elements whose classes form a basis of $QV$ generate~$V$. In the degrees that we will use, all modules in this part have explicit finite bases, starting from the basis of $\A$ in \cref{de:A}. This allows us to compute kernels, images and indecomposables degree by degree by Gaussian elimination.
\end{re}

\subsection{Adams towers}\label{ss:adamstowers}

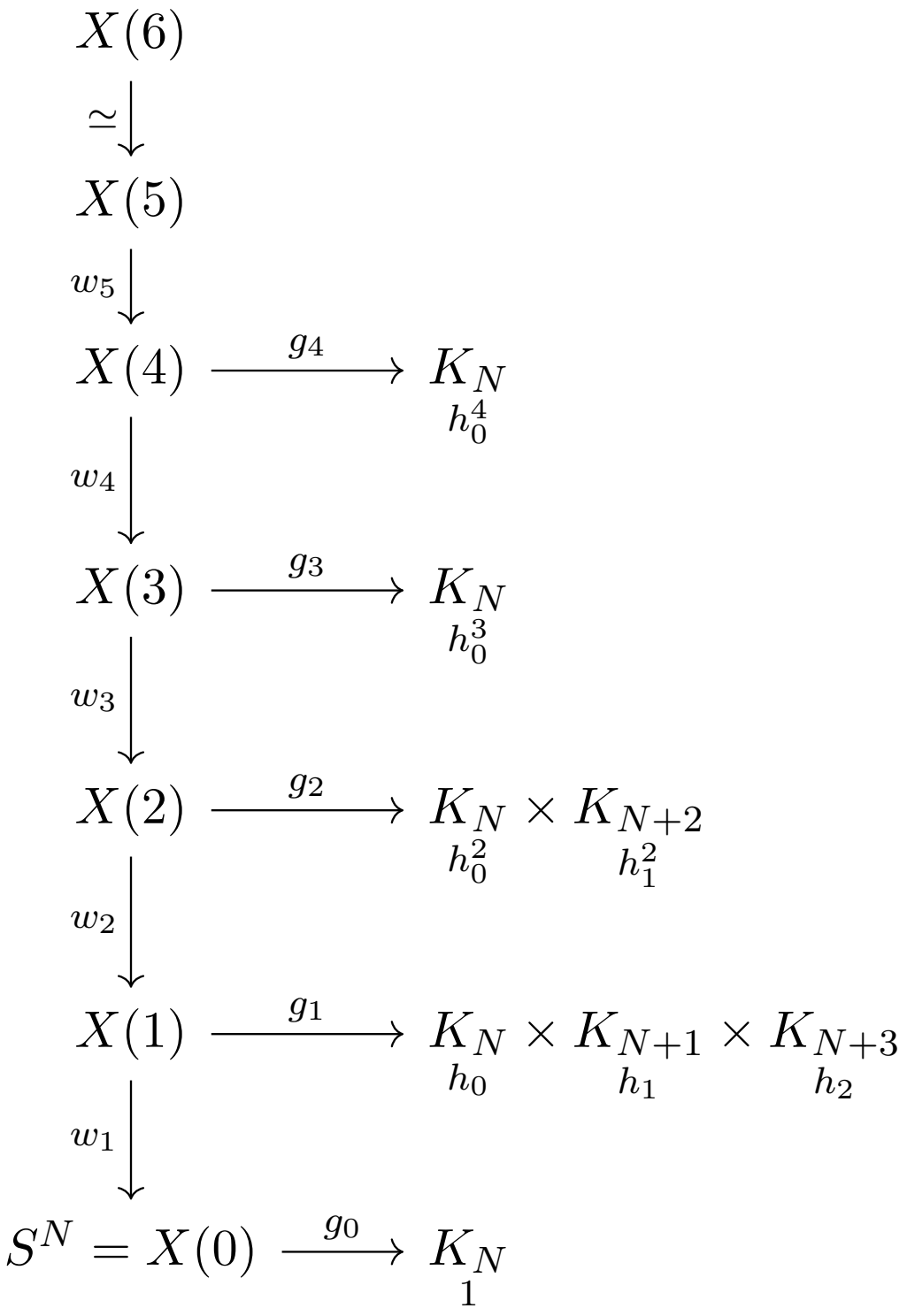
\begin{figure}[!tb]
\centering
\begin{tikzcd}[row sep=1.5em, column sep=2.4em]
X(6) \arrow[d, "\simeq"'] & \\
X(5) \arrow[d, "w_5"'] & \\
X(4) \arrow[r, "g_4"] \arrow[d, "w_4"'] & \makebox[4.3cm][l]{$\underset{h_0^4}{K_N}$} \\
X(3) \arrow[r, "g_3"] \arrow[d, "w_3"'] & \makebox[4.3cm][l]{$\underset{h_0^3}{K_N}$} \\
X(2) \arrow[r, "g_2"] \arrow[d, "w_2"'] & \makebox[4.3cm][l]{$\underset{h_0^2}{K_N} \times \underset{h_1^2}{K_{N+2}}$} \\
X(1) \arrow[r, "g_1"] \arrow[d, "w_1"'] & \makebox[4.3cm][l]{$\underset{h_0}{K_N} \times \underset{h_1}{K_{N+1}} \times \underset{h_2}{K_{N+3}}$} \\
S^N = X(0) \arrow[r, "g_0"] & \makebox[4.3cm][l]{$\underset{1}{K_N}$}
\end{tikzcd}
\caption{An Adams tower of height $K = 4$ for the sphere. Each $X(s+1)$ is the fiber of $g_s : X(s) \to Y_s$, and $Y_s$ is a product of Eilenberg--Mac Lane spaces, with one factor for each generator of $\rH^\bullet(X(s))$ in degrees $\le c_s$. Under each factor $K_m$ of $Y_s$ we write the name of the corresponding class of $\Ext_\A^{s,t}$, $t = m - N + s$. These names will be explained in \cref{ss:E2}. After stage $K+1$ the tower is constant: $X(6) \simeq X(5)$.}
\label{fig:tower}
\end{figure}

We now define our tower. Starting from $X(0) = S^N$, one maps $X(s)$ to a finite product $Y_s$ of Eilenberg--Mac Lane spaces, chosen so that the fundamental classes pull back to a minimal set of generators of $\rH^\bullet(X(s))$, and lets $X(s+1)$ be the fiber. The space $X(s)$ is called the \emph{stage}~$s$ of the tower. See \cref{fig:tower}.

\begin{de}[Adams tower, {\cite[34.1]{FF}}]\label{de:tower}
Fix the dimension parameter $N$. By an \emph{Adams tower of height $K$ and length $S$} we understand the following data: pointed types $X(0) :\equiv S^N, X(1), \ldots, X(S)$ together with, for $0 \le s < S$,
\begin{itemize}
\item a finite product of Eilenberg--Mac Lane spaces $Y_s = \prod_j K_{m_{s,j}}$ with $N \le m_{s,j} \le c_s = N+K-s$, with fundamental classes $\iota_{s,j}$;
\item a pointed map $g_s : X(s) \pto Y_s$ such that $X(s+1) \equiv \fib(g_s)$, with $w_{s+1} : X(s+1) \to X(s)$ the projection (pointed by $\refl$);
\end{itemize}
such that the \emph{minimality} condition holds: the classes of the $g_s^*(\iota_{s,j})$ in $Q\rH^\bullet(X(s))$ form a basis of $Q\rH^\bullet(X(s))$ in degrees $\le c_s$. We put $X(s) :\equiv X(0)$ and $w_s :\equiv \id$ for $s \le 0$.
\end{de}

\paragraph{Ranges.} A tower depends on three numbers. The number $N$ is called the \emph{dimension}; it is the dimension of the sphere we start from. The number $K$ is called the \emph{height}; it says how far up we compute: stage $s$ is only used through its cohomology in degrees $\le c_s = N+K-s$, and $c_s$ is called the \emph{cutoff} of stage~$s$. The length $S$ is the number of the maps~$g_s$. The cutoff decreases by one at each stage (\cref{re:cutoff}). We assume $N \ge K+5$, so that all degrees used are $\le N+K \le 2N-5$, inside the stable range of \cref{lem:stable}. All results will be stated for fixed $N$ and $K$, and we will see in \cref{re:Nindep} that in the relevant ranges they do not depend on them.

To construct an Adams tower, we need a basis of $Q\rH^d(X(s))$ for every stage $X(s)$ and every $d \le c_s$. We will find these bases in \cref{ss:stages}, by induction on~$s$, and deduce that Adams towers exist (\cref{prp:towerexists}). For $s > K$ we have $c_s < N$, so $Y_s$ is the empty product and $X(s+1) \simeq X(s)$. Thus, a tower of height $K$ has at most $K+1$ nontrivial stages.

\begin{prp}[Homotopy of the stages]\label{prp:stageshtpy}
In an Adams tower of height $K$ and length $S$, every stage $X(s)$, $0 \le s \le S$, is $(N-1)$-connected, and its homotopy groups are merely finitely presented.
\end{prp}
\begin{proof}
Induction on $s$. For $X(0) = S^N$ this was proved in \cite{BC,BLMM}. Consider the long exact sequence of homotopy groups of $X(s+1) \to X(s) \to Y_s$. Here, $X(s)$ and $Y_s$ are $(N-1)$-connected, so $X(s+1)$ is $(N-2)$-connected and $\pi_{N-1}(X(s+1)) = \coker ((g_s)_* : \pi_N X(s) \to \pi_N Y_s)$.

We show that this cokernel vanishes. If $s > K$, then $Y_s$ is the empty product, and there is nothing to show. Now let $s \le K$, and put $G :\equiv \pi_N X(s)$. By \cref{lem:W}, the components of $(g_s)_* : G \to \pi_N Y_s$ are the homomorphisms $G \to \F$ that correspond to the classes $g_s^*(\iota_{s,j}) \in \rH^N(X(s))$ of the factors $K_N$ of~$Y_s$. By minimality, these classes form a basis of $\rH^N(X(s)) \cong \Hom(G,\F)$, because in the bottom degree $Q\rH^N = \rH^N$. Now $\Hom(G,\F)$ is the dual of $G/2G$, which is finite-dimensional, since $G$ is finitely presented. It follows that $(g_s)_*$ is the projection $G \to G/2G$, up to an isomorphism, and in particular it is surjective.

The homotopy groups of $X(s+1)$ are finitely presented by the long exact sequence and the closure properties of \cref{lem:fp}(b).
\end{proof}

\begin{re}[{Other spaces}]\label{re:otherX}
\Cref{s:tower,s:E2,s:convergence} work for any pointed $(N-1)$-connected type $X(0)$ in place of $S^N$, provided its homotopy groups are finitely presented and its cohomology groups are finite-dimensional in the degrees used, for instance a suspended Moore space. Then the module $\F$ in \cref{s:E2} is replaced by $\Sigma^{-N}\rH^\bullet(X(0))$. We will use this for $X(0) = \Omega S^{N+1}$ in \cref{lem:looptower}.
\end{re}

\subsection{The Adams spectral sequence}\label{ss:adamsss}

Put $X(s) :\equiv X(S)$ and $w_s :\equiv \id$ for $s > S$. Then an Adams tower is a tower in the sense of \cref{ss:towerss}, and its spectral sequence is called the \emph{Adams spectral sequence} of the tower. Here, we instantiate the construction from that section with our tower and fix the notation.

The fiber of $w_{s+1} : X(s+1) \to X(s)$ is $\Omega Y_s$, because $X(s+1)$ is the fiber of $g_s : X(s) \to Y_s$ \cite[Lemma~8.4.4]{UF}. So $\pi_{m-1}(F_s) = \pi_m(Y_s)$ in the notation of \cref{ss:towerss}, and the long exact sequences from there look as follows:
\begin{equation}\tag{$\ddagger_s$}\label{eq:stagehtpy}
\cdots \to \pi_m(X(s+1)) \xrightarrow{\ i \,=\, (w_{s+1})_*\ } \pi_m(X(s)) \xrightarrow{\ j \,=\, (g_s)_*\ } \pi_m(Y_s) \xrightarrow{\ k \,=\, \partial\ } \pi_{m-1}(X(s+1)) \to \cdots.
\end{equation}
The first page consists of the groups $\pi_m(Y_s)$ with $0 \le s < S$, which are finite products of copies of~$\F$, one for each factor $K_m$ of~$Y_s$. It is indexed by $s$, which is called the \emph{filtration}, and by the \emph{internal degree}~$t$ with $m = N+t-s$:
\[
E_1^{s,t} :\equiv \pi_{N+t-s}(Y_s), \qquad d_r : E_r^{s,t} \to E_r^{s+r,t+r-1}.
\]
The difference $n :\equiv t-s = m-N$ is called the \emph{stem}, because $E_1^{s,t}$ is used to compute $\pi_{N+n}(S^N) = \pist{n}$. Thus, $d_r$ lowers the stem by one. As $N \le m \le c_s = N+K-s$ for all factors $K_m$ of $Y_s$, the first page is concentrated in $s \le t \le K$. This is the classical indexing, in which $E_2 = \Ext$ (\cref{thm:E2}). (For the Serre spectral sequence in \cref{ss:ss}, our $E_r$ is the classical $E_{r+1}$.)

\section{\texorpdfstring{Cohomology of the tower and $E_2 = \Ext$}{Cohomology of the tower and E2 = Ext}}\label{s:E2}

The tower is built from the cohomology of its stages, which we have not computed yet. We will do this in \cref{ss:stages}, stage by stage, from the fiber sequences $X(s+1) \to X(s) \to Y_s$, and it will follow that towers exist.

Then we will use this to express the first page in algebraic terms. The differential $d_1$ is defined with homotopy groups, but it turns out to admit a cohomological description. Here is why. The duality between homotopy groups and cohomology gives rise to an obvious pairing: a class $\cls{\hat c} \in \rH^m(Y_s)$ and an element $x \in \pi_m(Y_s)$ give $\hat c_*(x) \in \pi_m(K_m) = \F$. The values on $x$ of all classes form an $\A$-linear map $\rH^\bullet(Y_s) \to \Sigma^m\F$, and every such map comes from exactly one~$x$ (\cref{ss:pairing}). In this sense, $E_1$ is dual to the cohomology of the~$Y_s$, more precisely to the span of the fundamental classes of their factors. Under this duality, $d_1$ is dual to maps
\[
\partial_{s+1} : \rH^d(Y_{s+1}) \xrightarrow{\ g_{s+1}^*\ } \rH^d(X(s+1)) \xrightarrow{\ \tau_s\ } \rH^{d+1}(Y_s)
\]
(where $\tau_s$ is the connecting map $\tau$ of \cref{lem:stable}(b), for the map $g_s : X(s) \to Y_s$) whose definition is essentially the same as for $d_1$, but with homotopy groups replaced with cohomology (and hence with the arrows reversed). The reason is simple: since the definitions of $d_1$ and $\partial$ are ``the same'', they act ``the same way'' on the generators of $\pi_\bullet(Y_\bullet)$ and $\rH^{\bullet}(Y_\bullet)$. The former are concentrated in one degree for each factor $K_{m_i}$, while the latter also carry the whole module $\Abar$ into the cohomology of higher dimensions. However, dualizing kills this $\Abar$-part: an $\A$-linear map $\varphi: \A [e] \to \F$ is determined by the value $\varphi(e) \in \F$, since $\Abar$ acts by zero on~$\F$. Thus, for our spaces $Y_\bullet$, dualization makes cohomology look formally the same as homotopy groups, which we are ultimately interested in.

With the maps $\partial_s$, the cohomology of the $Y_s$ turns out to be a \emph{minimal free resolution} of~$\F$, the algebraic shadow of our tower (\cref{ss:resolutions}). It follows that $E_2$ is the cohomology of the dual of a free resolution of~$\F$ -- and this is exactly the definition of the well-known algebraic $\Ext_\A(\F,\F)$.

In the last subsection, we will show that nothing depends on the choices made (\cref{ss:choices}).

\subsection{The cohomology of the stages}\label{ss:stages}

\paragraph{The exact sequence of a stage.} Let us apply \cref{lem:stable}(b) and~(c) to the map $g_s : X(s) \to Y_s$ in the role of~$f$ ($s < S$). We get an exact sequence of types
$$\Omega Y_s \xrightarrow{i_s} X(s+1) \xrightarrow{w_{s+1}} X(s) \to Y_s.$$
The Lemma says: for $1 \le d \le 2N-3$ the resulting sequence
\begin{equation}\tag{$\dagger_s$}\label{eq:stage}
\rH^d(Y_s) \xrightarrow{\ g_s^*\ } \rH^d(X(s)) \xrightarrow{\ w_{s+1}^*\ } \rH^d(X(s+1)) \xrightarrow{\ \tau_s\ } \rH^{d+1}(Y_s) \xrightarrow{\ g_s^*\ } \rH^{d+1}(X(s))
\end{equation}
is exact, its maps commute with the Steenrod squares, and $\tau_s$ is the unique map with $\sigma^* \circ \tau_s = i_s^*$.

\begin{prp}\label{prp:tower}
In an Adams tower of height $K$ and length $S$, for $0 \le s < S$:
\begin{enumerate}[label=(\alph*)]
\item $g_s^* : \rH^d(Y_s) \to \rH^d(X(s))$ is surjective for $d \le c_s$, and $w_{s+1}^* : \rH^d(X(s)) \to \rH^d(X(s+1))$ is zero for $d \le c_s$.
\item The map $\tau_s$ in \eqref{eq:stage} is an $\A$-linear isomorphism $\rH^d(X(s+1)) \cong \ker\bigl(g_s^* : \rH^{d+1}(Y_s) \to \rH^{d+1}(X(s))\bigr)$ for $d \le c_s$. In particular, $\rH^d(X(s+1))$ is finite-dimensional for $d \le c_s - 1 = c_{s+1}$.
\end{enumerate}
\end{prp}
\begin{proof}
By \cref{prp:stageshtpy}, the exact sequence \eqref{eq:stage} is available for every $s < S$. We now read (a) and~(b) off it.

(a) By minimality, the classes of the $g_s^*(\iota_{s,j})$ span $Q\rH^\bullet(X(s))$ in degrees $\le c_s$, and $\rH^\bullet(X(s))$ vanishes in degrees $< N$ by \cref{prp:stageshtpy}. By \cref{lem:nakayama}, it follows that they generate $\rH^\bullet(X(s))$ as an $\A$-module in degrees $\le c_s$. Since $g_s^*$ is $\A$-linear, it is surjective in degrees $\le c_s$. In \eqref{eq:stage} the kernel of $w_{s+1}^*$ is the image of the first map $g_s^*$, which is everything, so $w_{s+1}^* = 0$ in degrees $\le c_s$.

(b) In \eqref{eq:stage}, $w_{s+1}^* = 0$ in degree $d$ by (a), so $\tau_s$ is injective on $\rH^d(X(s+1))$, and its image is the kernel of the last map $g_s^* : \rH^{d+1}(Y_s) \to \rH^{d+1}(X(s))$. It is $\A$-linear because it commutes with the Steenrod squares.

For the last claim, we show by induction on $s$ that $\rH^d(X(s))$ is finite-dimensional for $d \le c_s$. For $s = 0$ this holds because $X(0) = S^N$. Suppose that it holds for~$s$, and let $d \le c_{s+1} = c_s - 1$. We have just shown that $\rH^d(X(s+1))$ is isomorphic to the kernel of $g_s^* : \rH^{d+1}(Y_s) \to \rH^{d+1}(X(s))$. Here $\rH^{d+1}(Y_s)$ is finite-dimensional by \cref{cor:GEM}, and $\rH^{d+1}(X(s))$ is finite-dimensional by the induction hypothesis, because $d + 1 \le c_s$. Thus, the kernel is finite-dimensional as well (\cref{lem:linalg}(a)).
\end{proof}

\begin{prp}[Existence]\label{prp:towerexists}
For every $S$, the type $\mathcal{T}_S$ of Adams towers of height $K$ and length $S$ is merely inhabited.
\end{prp}
\begin{proof}
By induction on $S$: given a tower of length $S$, \cref{prp:tower}(b) describes $\rH^\bullet(X(S))$ in degrees $\le c_S$ as an explicit sub-$\A$-module of a free module, so a basis of its indecomposables can be computed. It is finite, since each of the finitely many degrees has an explicit basis. Choosing representatives of these classes involves finitely many mere choices, and gives $Y_S$, $g_S$ and $X(S+1)$. This gives a map $\mathcal{T}_S \to \trunc{-1}{\mathcal{T}_{S+1}}$, and hence $\trunc{-1}{\mathcal{T}_S} \to \trunc{-1}{\mathcal{T}_{S+1}}$.
\end{proof}

A single tower for all internal degrees at once, i.e.\ of infinite height, would have infinitely many nontrivial stages. As each $g_s$ is chosen depending on the previous choices, one would need the axiom of dependent choice to find such a tower. (One would also need spectra instead of spaces, because $N \ge K+5$.) This is why everything below is formulated for towers of finite height and length. Statements about all filtrations at once, such as \cref{thm:convergence}, use finite towers of growing height, which are compared in \cref{re:Nindep}.

\begin{re}[Why the cutoff decreases with $s$]\label{re:cutoff}
A factor $K_m$ of $Y_s$ has internal degree $t = m-N+s$ (\cref{ss:adamsss}). Thus, the condition $m \le c_s$ says that $t \le K$, for every~$s$: in terms of the internal degree, the cutoff is the same at all stages.
\end{re}

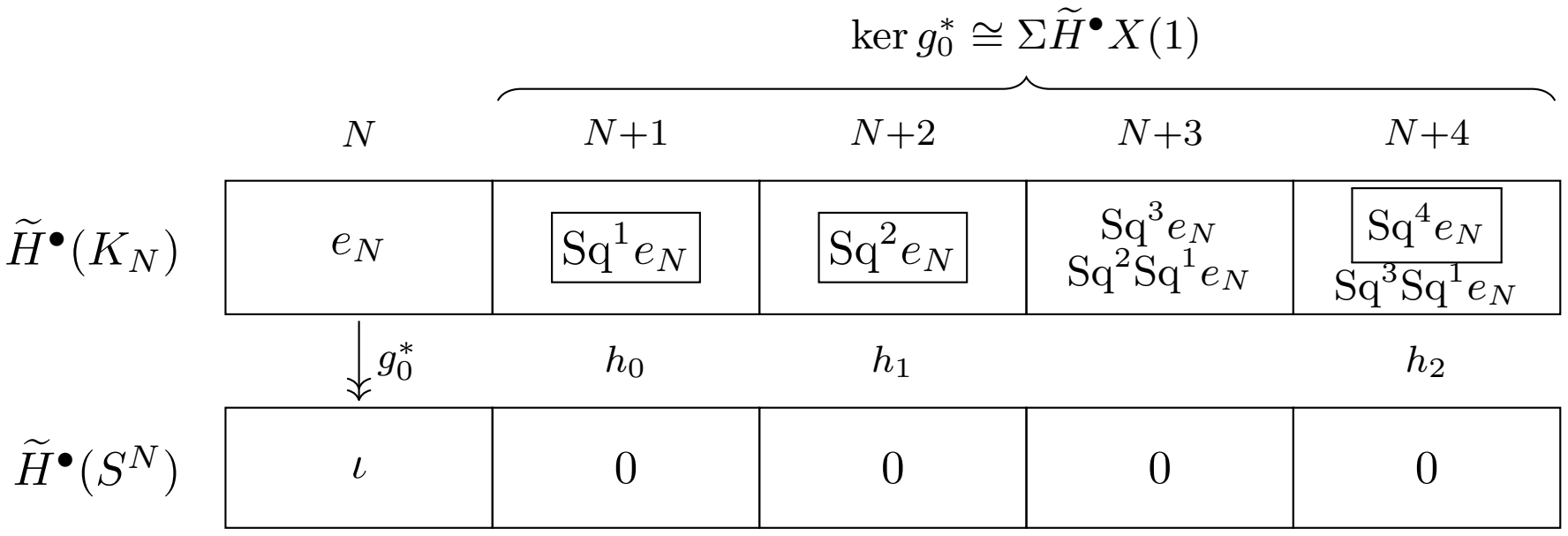
\begin{figure}[!tbp]
\centering
\begin{tikzpicture}[x=2.0cm, y=1.0cm, every node/.style={font=\small}]
  \foreach \d/\lab in {0/N,1/N{+}1,2/N{+}2,3/N{+}3,4/N{+}4} {\node[font=\scriptsize] at (\d+0.5,2.35) {$\lab$};}
  \foreach \d in {0,...,4} {\draw (\d,1) rectangle ++(1,1); \draw (\d,-0.6) rectangle ++(1,0.9);}
  \node[anchor=east] at (-0.1,1.5) {$\rH^\bullet(K_N)$};
  \node[anchor=east] at (-0.1,-0.15) {$\rH^\bullet(S^N)$};
  \node at (0.5,1.5) {$e_N$};
  \node[draw, inner sep=2pt] at (1.5,1.5) {$\Sq{1}e_N$};
  \node[draw, inner sep=2pt] at (2.5,1.5) {$\Sq{2}e_N$};
  \node[align=center, font=\footnotesize] at (3.5,1.5) {$\Sq{3}e_N$\\[-1pt]$\Sq{2}\Sq{1}e_N$};
  \node[align=center, font=\footnotesize] at (4.5,1.5) {\fbox{$\Sq{4}e_N$}\\[-1pt]$\Sq{3}\Sq{1}e_N$};
  \node at (0.5,-0.15) {$\iota$};
  \foreach \d in {1,...,4} {\node at (\d+0.5,-0.15) {$0$};}
  \draw[->>] (0.5,0.95) -- node[right] {\scriptsize $g_0^*$} (0.5,0.35);
  \node[font=\scriptsize] at (1.5,0.65) {$h_0$};
  \node[font=\scriptsize] at (2.5,0.65) {$h_1$};
  \node[font=\scriptsize] at (4.5,0.65) {$h_2$};
  \draw[decorate, decoration={brace, amplitude=5pt}] (1.02,2.6) -- node[above=5pt] {\footnotesize $\ker g_0^* \cong \Sigma\rH^\bullet X(1)$} (4.98,2.6);
\end{tikzpicture}
\caption{The first step of the tower of \cref{fig:tower} in cohomology, in degrees $N$ to $N+4$. The map $g_0^*$ sends the fundamental class $e_N$ to the generator $\iota$ of $\rH^N(S^N)$ and everything else to $0$, so its kernel is $\Abar e_N$, and $\ker g_0^* \cong \Sigma\rH^\bullet X(1)$ (\cref{prp:tower}(b)). As an $\A$-module the kernel is generated by the boxed classes $\Sq{1}e_N$, $\Sq{2}e_N$ and $\Sq{4}e_N$; the others are products, $\Sq{3} = \Sq{1}\Sq{2}$, $\Sq{2}\Sq{1}$ and $\Sq{3}\Sq{1} = \Sq{1}\Sq{2}\Sq{1}$, applied to $e_N$. The three generators give the factors of $Y_1$, one degree lower, labeled $h_0$, $h_1$, $h_2$.}
\label{fig:firststep}
\end{figure}

\begin{exa}[The first stages]\label{exa:firststages}
The fundamental class gives $g_0 : S^N \to K_N$, and $g_0^*$ sends $e_N$ to the generator $\iota$ of $\rH^N(S^N)$. As $\rH^\bullet(S^N)$ is zero above degree~$N$, it sends all the classes from $\Abar e_N$ to~$0$. The kernel $\Abar e_N$ of $g_0^*$ is generated as a module by $\Sq{1}e_N$, $\Sq{2}e_N$, $\Sq{4}e_N, \ldots$, and none of them can be omitted (\cref{cor:Astructure}(b)). The elements of this kernel, then, reappear, one degree lower, as the cohomology of $X(1)$ (\cref{fig:firststep}). Accordingly, $Y_1$ has one factor $K_N$, $K_{N+1}$, $K_{N+3}, \ldots$ for each of these generators, and $g_1^*$ is surjective in the range. The kernel of $g_1^*$ consists of the $\A$-linear relations among the generators, such as $\Sq{1}(\Sq{1}e_N) = 0$ and $\Sq{2}(\Sq{2}e_N) = \Sq{3}(\Sq{1}e_N)$, which come from the relation $\Sq{1}\Sq{1} = 0$ and the Adem relation $\Sq{2}\Sq{2} = \Sq{3}\Sq{1}$. In degrees $\le N+3$, these two relations generate the kernel of $g_1^*$, which is the cohomology of $X(2)$ moved up by one degree (\cref{prp:tower}(b)). The two relations give the factors $K_N$ and $K_{N+2}$ of $Y_2$.
\end{exa}

\subsection{Pairing cohomology with homotopy}\label{ss:pairing}

\begin{lem}[Pairing cohomology with homotopy]\label{lem:kronecker}
Let $Y$ be a pointed type and $m \ge 1$. For $c = \cls{\hat c} \in \rH^m(Y)$, with $\hat c : Y \pto K_m$, and $x \in \pi_n(Y)$, put
\[
\langle c, x\rangle :\equiv \hat c_*(x) \in \pi_n(K_m),
\]
which is $\F$ for $n = m$ and $0$ otherwise. This is well defined and bilinear, and:
\begin{enumerate}[label=(\alph*)]
\item $\langle f^*c, x\rangle = \langle c, f_*x\rangle$ for every pointed map $f : Y' \pto Y$ and $x \in \pi_n(Y')$;
\item $\langle \theta c, x\rangle = 0$ for every $\theta \in \Abar$; so for $x \in \pi_n(Y)$, the map $\langle -, x\rangle$ is an $\A$-linear map $\rH^\bullet(Y) \to \Sigma^n\F$;
\item if $m \ge 2$, then $\langle \sigma^*c, x'\rangle = \langle c, x\rangle$, where $\sigma^* : \rH^m(Y) \to \rH^{m-1}(\Omega Y)$ is the cohomology suspension (\cref{ss:ss}), and $x' \in \pi_{m-1}(\Omega Y)$ corresponds to $x \in \pi_m(Y)$;
\item if $Y = \prod_j K_{m_j}$ is a finite product with $m_j \ge 2$ and $n < 2m_j$ for all~$j$, then $x \mapsto \langle -, x\rangle$ is an isomorphism
$$\pi_n(Y) \xrightarrow{\sim} \Hom_\A(\rH^\bullet(Y),\F)^n.$$
\end{enumerate}
In the bottom degree of an $(n-1)$-connected type, $c \mapsto \langle c, -\rangle$ is the isomorphism of \cref{lem:W}.
\end{lem}
\begin{proof}
The element $\hat c_*(x)$ depends only on the pointed homotopy class of $\hat c$ and lies in a set, so it is defined on $\rH^m(Y)$. It is additive in $x$ because $\hat c_*$ is a homomorphism, and additive in $c$ because the sum of two classes is represented by the pointwise sum of maps into $K_m$, which induces the sum on homotopy groups.

(a) holds because $(\hat c \circ f)_* = \hat c_* \circ f_*$.

(b) Let $\theta \in \A^i$ with $i > 0$ be represented by $\hat\theta : K_m \pto K_{m+i}$, so that $\theta c = \cls{\hat\theta \circ \hat c}$ (\cref{re:operations}). For $x \in \pi_{m+i}(Y)$ we get $\langle\theta c, x\rangle = \hat\theta_*(\hat c_*x)$, and $\hat c_*x \in \pi_{m+i}(K_m) = 0$.

(c) The class $\sigma^*c$ is represented by $\sigma_{m-1}\inv \circ \Omega\hat c$ (\cref{ss:ss}). Under $\pi_{m-1}(\Omega Z) = \pi_m(Z)$, the map $(\Omega\hat c)_*$ is $\hat c_*$; and $(\sigma_{m-1}\inv)_*$ is an isomorphism between two groups that are identified with $\F$, hence the identity of $\F$.

(d) The group $\pi_n(Y)$ is $\F^d$, with one copy for each factor with $m_j = n$, and $\langle \pr_j^*e_n, x\rangle = (\pr_j)_*(x)$ is the $j$th coordinate of $x \in \pi_n(Y)$, by (a). On the other side, in degrees $\le n$ the module $\rH^\bullet(Y)$ is free on the classes $\pr_j^*e_{m_j}$ (\cref{cor:GEM}), so an $\A$-linear map to $\Sigma^n\F$ is the same as a choice of values in $\F$ on the generators of degree~$n$.

The last claim follows directly from definitions.
\end{proof}

\subsection{Minimal resolutions}\label{ss:resolutions}

In \cref{exa:firststages}, the factors of $Y_1$ come from generators of $\rH^\bullet(X(1))$, the first factors of $Y_2$ from relations among these generators, and in general the factors of $Y_{s+1}$ come from relations among the relations at stage~$s$. In algebra, such a sequence of generators and relations is called a \emph{free resolution}.

\begin{de}\label{de:resolution}
A sequence of $\A$-modules and maps
\[
\cdots \xrightarrow{\ \partial_3\ } B_2 \xrightarrow{\ \partial_2\ } B_1 \xrightarrow{\ \partial_1\ } B_0 \xrightarrow{\ \varepsilon\ } \F \to 0
\]
is called a \emph{free resolution} of $\F$ if it is exact at every place and every $B_s$ is free. We also write $\partial_0 :\equiv \varepsilon$. The index $s$ of $B_s$ is called the \emph{homological degree}, and the degree of an element of $B_s$ is called its \emph{internal degree}. The resolution is said to be \emph{minimal} if $\ker\varepsilon = \Abar B_0$ and $\partial_{s+1}(B_{s+1}) \subseteq \Abar B_s$ for all $s$. A sequence as above that is exact only in internal degrees $\le K$, and in which every $B_s$ is free, is called a \emph{resolution in internal degrees $\le K$}.
\end{de}

\begin{re}[Minimality]\label{re:minimalres}
Minimality says that no generator is superfluous. For example, $\ker\varepsilon = \Abar$ is generated by $\Sq{1}, \Sq{2}, \Sq{4}, \ldots$ (\cref{cor:Astructure}(b)), so $B_1$ has generators $b$ and $b'$ with $\partial_1(b) = \Sq{1}$ and $\partial_1(b') = \Sq{2}$. If $B_1$ had another generator $b''$ with $\partial_1(b'') = \Sq{3}$, then it would be superfluous, due to the equality $\Sq{3} = \Sq{1}\Sq{2}$. Accordingly, this relation would give the element $b'' + \Sq{1}b'$ of $\ker\partial_1$, which does not lie in $\Abar B_1$, violating the minimality condition. Going further, the relations $\Sq{1}\Sq{1} = 0$ and $\Sq{2}\Sq{2} = \Sq{3}\Sq{1}$ give the elements $\Sq{1}b$ and $\Sq{2}b' + \Sq{3}b$ of $\ker\partial_1$, which lie in $\Abar B_1$. Accordingly, we can take two generators of $B_2$ to correspond to them, which then give the classes $h_0^2$ and $h_1^2$ of \cref{fig:tower}.
\end{re}

\begin{prp}[The cohomology of the $Y_s$]\label{prp:resolution}
Let $T$ be an Adams tower of height $K$ and length $S$. Put $B_s :\equiv \Sigma^{s-N}\rH^\bullet(Y_s)$ for $s < S$ and $B_s :\equiv 0$ for $s \ge S$, so that $\iota_{s,j}$ sits in internal degree $t_{s,j} :\equiv m_{s,j} - N + s \le K$, and $\partial_{s+1} :\equiv \tau_s \circ g_{s+1}^* : B_{s+1} \to B_s$, $\varepsilon :\equiv g_0^*$. Then
$$\cdots \to B_1 \to B_0 \to \F \to 0$$ is a minimal free resolution in internal degrees $t \le K$, provided that $S > K$. If $S \le K$, then $B_{S-1} \to \cdots \to B_0 \to \F \to 0$ is the beginning of one.
\end{prp}
\begin{proof}
By \cref{cor:GEM}, $B_s$ is the free $\A$-module on the $\iota_{s,j}$ in the degrees concerned. Fix an internal degree $t \le K$, and let $m :\equiv N+t-s$, so that $B_s$ in internal degree $t$ is $\rH^m(Y_s)$.

\emph{Image of $\partial_{s+1}$.} In internal degree $t$, the map $\partial_{s+1} = \tau_s \circ g_{s+1}^*$ is the composite $\rH^{m-1}(Y_{s+1}) \to \rH^{m-1}(X(s+1)) \to \rH^m(Y_s)$. Its first map is surjective by \cref{prp:tower}(a) for $s+1$ (for $s+1 = S$, the group $\rH^{m-1}(X(S))$ is~$0$, because $m-1 \le c_S < N$), and the second maps onto $\ker\bigl(g_s^* : \rH^m(Y_s) \to \rH^m(X(s))\bigr)$ by \cref{prp:tower}(b). It follows that $\im\partial_{s+1} = \ker g_s^*$.

\emph{Kernel of $\partial_s$.} For $s \ge 1$, $\partial_s = \tau_{s-1} \circ g_s^*$, and $\tau_{s-1}$ is injective on $\rH^m(X(s))$ by \cref{prp:tower}(b) for $s-1$; so $\ker\partial_s = \ker g_s^*$. For $s = 0$, $\ker\varepsilon = \ker g_0^*$ by definition. We see that the sequence is exact at $B_s$ in internal degree~$t$.

\emph{Minimality.} By minimality of the tower (\cref{de:tower}), the classes of the $g_{s+1}^*(\iota_{s+1,k})$ form a basis of $Q\rH^\bullet(X(s+1))$ in degrees $\le c_{s+1}$; in particular they are linearly independent. By \cref{prp:tower}(b) and the previous step, $\tau_s$ is an $\A$-linear isomorphism from $\rH^\bullet(X(s+1))$ onto $\ker\partial_s$ in these degrees, so it induces an isomorphism $Q\rH^\bullet(X(s+1)) \cong Q(\ker\partial_s)$. Hence the elements $\partial_{s+1}(\iota_{s+1,k}) = \tau_s g_{s+1}^*(\iota_{s+1,k})$ have linearly independent classes in $Q(\ker\partial_s)$, in internal degrees $\le K$, and thus $\ker\partial_{s+1} \subseteq \Abar B_{s+1}$: if $\sum_{k \in J} \iota_{s+1,k} + \sum_k a_k\iota_{s+1,k}$, with $a_k \in \Abar$, lies in $\ker\partial_{s+1}$, then the classes of the $\partial_{s+1}(\iota_{s+1,k})$ with $k \in J$ add up to~$0$, so $J = \varnothing$. This proves the condition of \cref{de:resolution} for $\partial_{s+2}$. Likewise, by minimality of the tower for $s = 0$, the image of the generator of $B_0$ under $\varepsilon = g_0^*$ is a basis of $Q\F = \F$, which is the condition $\ker\varepsilon = \Abar B_0$.

\emph{The ranges.} Since $t \le K$, the degree $m = N+t-s$ is at most $c_s = N+K-s$, which is $< 2N$, so \cref{cor:GEM} applies. Then $m-1 \le c_{s+1}$, $m-1 \le c_s$ and $m \le c_{s-1}$: these are the degrees in which \cref{prp:tower}(a) for $s+1$ and \cref{prp:tower}(b) for $s$ and for $s-1$ were used.
\end{proof}

\begin{re}[The dual spectral sequence of an Adams tower]\label{re:cohss}
An Adams tower is built with fibers, so $Y_s$ is not the cofiber of $X(s+1) \to X(s)$. However, as far as cohomology groups are concerned, it \textit{does} behave like the cofiber, at least in the stable range (see \eqref{eq:stage}). Thus, the ``dual'' spectral sequence construction of \cref{re:dualss} works for such a tower.

What is the resulting spectral sequence? Its first page consists of the modules~$B_s$, with $d^1 = \tau_{s-1} \circ g_s^* = \partial_s$, and its target is the cohomology of the colimit $X(0) = S^N$, i.e.\ $\F$ up to a shift of degrees. Thus, the resulting spectral sequence has signature
\[
E^1_{s,t} = (B_s)^t = \rH^{N+t-s}(Y_s) \Longrightarrow \rH^{N+t-s}(S^N), \qquad d^r : E^r_{s,t} \to E^r_{s-r,t-r+1}.
\]
Since all the maps $w_{s+1}^*$ are zero (\cref{prp:tower}(a)), there are no further differentials, and \cref{prp:resolution} says that the spectral sequence converges to its target.
On the first page, the homotopy spectral sequence is the $\A$-linear dual of this cohomology one: $(E_1,d_1) \cong \Hom_\A\bigl((E^1,d^1),\F\bigr)$, by \cref{thm:E2}(a) and~(b). (On the second page this is no longer so, because $\Hom_\A(-,\F)$ is not exact.)
\end{re}

The construction of \cref{prp:towerexists} computes a minimal resolution along the way, and the same computation can be done in algebra alone:

\begin{lem}\label{lem:minres}
Let $K \ge 0$. A minimal free resolution of $\F$ in internal degrees $\le K$ can be computed, with each $B_s$ free on finitely many generators of internal degrees $\le K$. The generators of $B_s$ have internal degrees $t \ge s$; in particular $B_s = 0$ in internal degrees $\le K$ for $s > K$.
\end{lem}
\begin{proof}
Let $B_0 :\equiv \A$, free on one generator in degree $0$, and let $\varepsilon$ be the projection onto $\A^0 = \F$, whose kernel is $\Abar$. Given $B_0, \ldots, B_s$, compute $\ker\partial_s$ in degrees $\le K$, choose elements of it whose classes form a basis of $Q(\ker\partial_s)$ in these degrees, and let $B_{s+1}$ be free on generators of the same degrees, sent to the chosen elements. By \cref{lem:nakayama}, the chosen elements generate $\ker\partial_s$ in degrees $\le K$, i.e.\ $\im\partial_{s+1} = \ker\partial_s$ there: the sequence is exact at~$B_s$. Each step is finite linear algebra. For the degrees: $\ker\varepsilon = \Abar$ lives in degrees $\ge 1$. If $B_s$ is generated in degrees $\ge s$, then $\ker\partial_s \subseteq \Abar B_s$, because the images of the generators of $B_s$ have linearly independent classes in $Q(\ker\partial_{s-1})$ (as in the proof of \cref{prp:resolution}); so $\ker\partial_s$ lives in degrees $\ge s+1$, and so do the generators of $B_{s+1}$.
\end{proof}

\subsection{Ext and the second page}\label{ss:E2}

Applying $\Hom_\A(-,\F)$ to a free resolution of $\F$ gives a cochain complex, and its cohomology does not depend on the resolution.

\begin{de}\label{de:Ext}
Let $B_\bullet$ be a free resolution of $\F$ in internal degrees $\le K$, and let $t \le K$. Precomposition with the maps $\partial_{s+1}$ makes
\[
\Hom_\A(B_0,\F)^t \longrightarrow \Hom_\A(B_1,\F)^t \longrightarrow \Hom_\A(B_2,\F)^t \longrightarrow \cdots, \qquad \varphi \longmapsto \varphi \circ \partial_{s+1},
\]
a cochain complex. Its cohomology in degree~$s$ is called the \emph{$s$th Ext group} and denoted $\Ext_\A^{s,t} :\equiv \Ext_\A^{s,t}(\F,\F)$. The difference $t - s$ is called the \emph{stem}.
\end{de}
An element of $\Hom_\A(B,\F)^t$ is the same as a linear map $B^t \to \F$ that vanishes on $(\Abar B)^t$, because $\Abar$ acts by zero on $\F$.

\begin{lem}\label{lem:Extmin}
\begin{enumerate}[label=(\alph*)]
\item $\Ext_\A^{s,t}$ does not depend on the free resolution: between two free resolutions there are chain maps over $\id_{\F}$, unique up to chain homotopy, and they induce mutually inverse isomorphisms on $\Ext$.
\item If $B_\bullet$ is minimal, then all differentials of the complex $\Hom_\A(B_\bullet,\F)^t$ vanish, so $\Ext_\A^{s,t} = \Hom_\A(B_s,\F)^t$, the dual of the span of the generators of $B_s$ of internal degree~$t$.
\item $\Ext_\A^{s,t} = 0$ for $t < s$, i.e.\ in negative stems.
\end{enumerate}
\end{lem}
\begin{proof}
(a) is the comparison theorem of homological algebra, with its textbook proof. The chain maps are built by lifting the images of generators along surjections; these are finitely many mere choices in each degree, and the induced map on $\Ext$ does not depend on them. (b) The map $\partial_{s+1}$ lands in $\Abar B_s$, on which every element of $\Hom_\A(B_s,\F)^t$ vanishes. A linear map $B_s^t \to \F$ that vanishes on $(\Abar B_s)^t$ is a linear map on $(QB_s)^t$, which is spanned by the generators of internal degree~$t$. (c) follows from (b) and \cref{lem:minres}.
\end{proof}

For example, the classes of the $\Sq{2^j}$ form a basis of $Q(\Abar)$ (\cref{cor:Astructure}(b)), so in a minimal resolution $B_1$ has one generator in each internal degree $2^j$, and $\Ext_\A^{1,2^j}$ is spanned by a class $h_j$ (see also \cref{fig:tower}).

\begin{thm}[$E_1$ and $E_2$, {\cite[34.4]{FF}}]\label{thm:E2}
For an Adams tower of height $K$ and length $S$, in internal degrees $t \le K$ and filtrations $s < S$:
\begin{enumerate}[label=(\alph*)]
\item the map $x \mapsto \langle -, x\rangle$ is an isomorphism $E_1^{s,t} = \pi_{N+t-s}(Y_s) \cong \Hom_\A(B_s,\F)^t$, the dual of the span of the generators of $B_s$ of internal degree~$t$;
\item under (a), $d_1$ is the differential of the complex $\Hom_\A(B_\bullet,\F)^t$: $\langle b, d_1x\rangle = \langle \partial_{s+1}b, x\rangle$ for $b \in B_{s+1}$ of internal degree~$t$;
\item hence $E_2^{s,t} \cong \Ext_\A^{s,t}(\F,\F)$. Since the resolution is minimal, moreover $d_1 = 0$ and $E_2^{s,t} = E_1^{s,t}$.
\end{enumerate}
For $t > K$, $E_1^{s,t} = 0$.
\end{thm}
\begin{proof}
(a) In internal degree $t$, the module $B_s$ is $\rH^m(Y_s)$ with $m :\equiv N+t-s$. Now (a) follows from \cref{lem:kronecker}(d), and the description by generators follows from \cref{lem:Extmin}(b). Here \cref{lem:kronecker}(d) applies because $m \le N+K < 2N$. For $t > K$ we have $m > c_s$, and $\pi_m(Y_s) = 0$ because every factor $K_{m_{s,j}}$ of $Y_s$ has $m_{s,j} \le c_s$.

(b) By definition $d_1 = j \circ k = (g_{s+1})_* \circ \partial$, where $\partial : \pi_m(Y_s) \to \pi_{m-1}(X(s+1))$ is the boundary map in \eqref{eq:stagehtpy}. Under $\pi_m(Y_s) \cong \pi_{m-1}(\Omega Y_s)$, the boundary map is induced by the inclusion $i_s : \Omega Y_s \to X(s+1)$ of the fiber of $w_{s+1}$ \cite[\S 8.4]{UF}, up to a sign, which does not matter in $\F$-vector spaces. Now let $b \in \rH^{m-1}(Y_{s+1})$ and $x \in \pi_m(Y_s)$, and let $x' \in \pi_{m-1}(\Omega Y_s)$ correspond to $x$. We get
\[
\langle b, d_1x\rangle = \langle b, (g_{s+1} \circ i_s)_*x'\rangle = \langle i_s^*g_{s+1}^*b, x'\rangle = \langle \sigma^*\tau_s g_{s+1}^*b, x'\rangle = \langle \tau_s g_{s+1}^*b, x\rangle = \langle \partial_{s+1}b, x\rangle.
\]
Here we have used \cref{lem:kronecker}(a), the relation $\sigma^* \circ \tau_s = i_s^*$ of \eqref{eq:stage}, \cref{lem:kronecker}(c), and the definition $\partial_{s+1} = \tau_s \circ g_{s+1}^*$ (\cref{prp:resolution}).

(c) By (a) and (b), the complex $(E_1^{\bullet,t}, d_1)$ is isomorphic to $\Hom_\A(B_\bullet,\F)^t$, whose cohomology is $\Ext_\A^{\bullet,t}$ (\cref{de:Ext}). Since $E_2 = H(E_1,d_1)$ (\cref{ss:towerss}), we get $E_2^{s,t} \cong \Ext_\A^{s,t}$. The resolution is minimal, so the differentials of $\Hom_\A(B_\bullet,\F)^t$ vanish (\cref{lem:Extmin}(b)), i.e.\ $d_1 = 0$.
\end{proof}

\begin{re}[Where we use minimality]\label{re:whyminimal}
To construct a tower, we only need that the classes $g_s^*(\iota_{s,j})$ generate the cohomology of $X(s)$ in degrees $\le c_s$. Minimality, i.e.\ the condition that no generator is superfluous, has two consequences.

First, $d_1 = 0$. A superfluous factor $K_m$ of $Y_s$ would lead to a factor $K_{m-1}$ of $Y_{s+1}$, as in \cref{re:minimalres}, and $d_1$ would map the generator of $\pi_m(K_m)$ to that of $\pi_{m-1}(K_{m-1})$. Neither of them would contribute to the second page, so we would get the same $E_2$ from a larger $E_1$.

Second, all stages are $(N-1)$-connected (\cref{prp:stageshtpy}). A superfluous factor $K_N$ of $Y_s$ would make $\pi_{N-1}(X(s+1))$ nonzero, and the range in which \cref{lem:stable} can be applied to the next stage would become smaller. Without minimality, one would have to start from a larger~$N$ to make up for this.
\end{re}

\subsection{Independence of the choices}\label{ss:choices}

\begin{de}[Maps of Adams towers]\label{de:towermap}
Let $T$ and $T'$ be Adams towers of length $S$, with stages $X(s)$ and $X'(s)$, products of Eilenberg--Mac Lane spaces $Y_s$ and $Y'_s$, and maps $g_s$ and $g'_s$. A \emph{map of Adams towers} $\varphi : T \to T'$ consists of a pointed map $\varphi_0 : X(0) \pto X'(0)$ and, for $0 \le s < S$, pointed maps $\psi_s : Y_s \pto Y'_s$ and pointed homotopies $H_s : \psi_s \circ g_s = g'_s \circ \varphi_s$. Here $\varphi_{s+1} : X(s+1) \pto X'(s+1)$ is the map of fibers induced by $\varphi_s$, $\psi_s$ and~$H_s$, defined by
\[
\varphi_{s+1}(x,p) :\equiv \bigl(\varphi_s(x),\ H_s(x)\inv \cdot \ap_{\psi_s}(p) \cdot \ptd{\psi_s}\bigr) \qquad \text{for } x : X(s) \text{ and } p : g_s(x) = \ast,
\]
where $\ptd{\psi_s} : \psi_s(\ast) = \ast$ is the pointing of $\psi_s$; it is pointed because $H_s$ is. We say that $\varphi$ is a map \emph{over} $\varphi_0$.
\end{de}

By this formula, $w'_{s+1} \circ \varphi_{s+1} = \varphi_s \circ w_{s+1}$ holds by definition, so the $\varphi_s$ form a map of the underlying towers, and $\varphi$ induces a morphism of spectral sequences $E_r(\varphi) : E_r(T) \to E_r(T')$, i.e.\ maps of all pages commuting with the differentials \cite[Prop.~3.35]{Mult}. On the fibers $\Omega Y_s$ and $\Omega Y'_s$ of the structure maps, $\varphi_{s+1}$ restricts to $\Omega\psi_s$: one has $\varphi_{s+1} \circ i_s = i'_s \circ \Omega\psi_s$, where $i_s : \Omega Y_s \to X(s+1)$ is the inclusion of the fiber \eqref{eq:stage}, because $H_s$ is a pointed homotopy. Thus, on $E_1^{s,t} = \pi_{N+t-s}(Y_s)$ (\cref{ss:adamsss}), the map $E_1(\varphi)$ is given by $(\psi_s)_*$.

\begin{prp}[Comparison and choices, {\cite[34.7]{FF}}]\label{prp:comparison}
Let $T$ and $T'$ be Adams towers of length $S$ in dimension $N$.
\begin{enumerate}[label=(\alph*)]
\item If the height $K$ of $T$ is at least the height $K'$ of $T'$, then for every pointed map $\varphi_0 : X(0) \pto X'(0)$ there merely is a map of Adams towers $T \to T'$ over~$\varphi_0$.
\item Let $T$ and $T'$ have the same height $K$, and let $\varphi, \varphi' : T \to T'$ be maps of Adams towers over $\id_{S^N}$. Then for every $r \ge 2$ the maps $E_r(\varphi)$ and $E_r(\varphi')$ from $E_r^{s,t}(T)$ to $E_r^{s,t}(T')$ are equal, and they are isomorphisms. On $E_2$ they are the canonical isomorphism of $\Ext$ (\cref{lem:Extmin}(a)) for $t \le K$; for $t > K$ both sides vanish.
\end{enumerate}
\end{prp}
\begin{proof}
(a) We construct $\psi_s$, $H_s$ and $\varphi_{s+1}$ by induction on $s$, starting from the given $\varphi_0$. Let $0 \le s < S$, and suppose that $\varphi_s$ has been constructed. A pointed map into the product $Y'_s = \prod_k K_{m'_{s,k}}$ is determined, up to mere pointed homotopy, by the classes to which it pulls back the fundamental classes $\iota'_{s,k}$. So, to define a map $Y_s \pto Y'_s$, we look for classes $v_k \in \rH^{m'_{s,k}}(Y_s)$ with
\[
g_s^*(v_k) = \varphi_s^*\,g_s'^*(\iota'_{s,k}) \qquad \text{for all } k.
\]
Such classes exist because $g_s^*$ is surjective in the degrees of the $\iota'_{s,k}$ (\cref{prp:tower}(a)). Given them, a pointed map $\psi_s : Y_s \pto Y'_s$ with $\psi_s^*(\iota'_{s,k}) = v_k$ for all $k$ merely exists, and then $\psi_s \circ g_s$ and $g'_s \circ \varphi_s$ pull back each $\iota'_{s,k}$ to the same class, so they are merely equal as pointed maps. We choose the $v_k$, such a $\psi_s$ and such an equality $H_s$, and let $\varphi_{s+1}$ be the induced map of fibers (\cref{de:towermap}). These are finitely many mere choices at each of the finitely many stages, so a map of Adams towers over $\varphi_0$ merely exists.

\emph{The ranges.} The class $\iota'_{s,k}$ has degree $m'_{s,k} \le c'_s = N+K'-s$, and $g_s^*$ is surjective in degrees $\le c_s = N+K-s$, which contains $m'_{s,k}$ because $K \ge K'$.

(b) We first describe $E_1(\varphi)$ algebraically. It is $(\psi_s)_*$ on $E_1^{s,t} = \pi_{N+t-s}(Y_s)$ (\cref{de:towermap}). Under the isomorphisms $E_1^{s,t} \cong \Hom_\A(B_s,\F)^t$, $x \mapsto \langle -, x\rangle$, of \cref{thm:E2}(a), it becomes precomposition with the $\A$-linear maps $\psi_s^* : B'_s \to B_s$, because $\langle b, (\psi_s)_*x\rangle = \langle \psi_s^*b, x\rangle$ (\cref{lem:kronecker}(a)).

We show that the maps $\psi_s^*$ form a chain map $B'_\bullet \to B_\bullet$ over $\id_{\F}$, i.e.\ that $\psi_s^* \circ \partial'_{s+1} = \partial_{s+1} \circ \psi_{s+1}^*$ for all $s$ and $\varepsilon \circ \psi_0^* = \varepsilon'$. Note that the first equation follows from the definition $\partial_{s+1} \equiv \tau_s \circ g_{s+1}^*$ (\cref{prp:resolution}) and two relations
\begin{equation*}
\text{(1)}\quad g_{s+1}^* \circ \psi_{s+1}^* = \varphi_{s+1}^* \circ g_{s+1}'^*, \qquad\qquad \text{(2)}\quad \tau_s \circ \varphi_{s+1}^* = \psi_s^* \circ \tau'_s.
\end{equation*}
Indeed, we have
\[
\partial_{s+1}\,\psi_{s+1}^* = \tau_s\, g_{s+1}^*\,\psi_{s+1}^* \overset{(1)}{=} \tau_s\,\varphi_{s+1}^*\, g_{s+1}'^* \overset{(2)}{=} \psi_s^*\,\tau'_s\, g_{s+1}'^* = \psi_s^*\,\partial'_{s+1}.
\]
Relations (1) and (2) hold for the following reason. (1) holds because $H_{s+1}$ is a homotopy $\psi_{s+1} \circ g_{s+1} = g'_{s+1} \circ \varphi_{s+1}$. For (2), recall from \eqref{eq:stage} that $\tau_s$ is the unique map with $\sigma^* \circ \tau_s = i_s^*$, where the cohomology suspension $\sigma^* : \rH^{d+1}(Y_s) \to \rH^d(\Omega Y_s)$ is injective. By $\varphi_{s+1} \circ i_s = i'_s \circ \Omega\psi_s$ (\cref{de:towermap}) and the naturality of the cohomology suspension, $\sigma^* \circ \psi_s^* = (\Omega\psi_s)^* \circ \sigma^*$, we get
\[
\sigma^*\,\tau_s\,\varphi_{s+1}^* = i_s^*\,\varphi_{s+1}^* = (\Omega\psi_s)^*\, i_s'^* = (\Omega\psi_s)^*\,\sigma^*\,\tau'_s = \sigma^*\,\psi_s^*\,\tau'_s,
\]
and (2) follows because $\sigma^*$ is injective. Finally, $\varepsilon \circ \psi_0^* = g_0^*\,\psi_0^* = \varphi_0^*\,g_0'^* = \varepsilon'$, by $H_0$ and $\varphi_0 = \id$.

By the comparison theorem (\cref{lem:Extmin}(a)), every chain map over $\id_{\F}$ induces the canonical isomorphism on $\Ext$. In particular, $E_2(\varphi)$ is the canonical isomorphism, for every $\varphi$. For $r > 2$, the map $E_r(\varphi)$ is the one that $E_{r-1}(\varphi)$ induces on homology, as $E_r = H(E_{r-1}, d_{r-1})$; by induction on $r$, it is an isomorphism and does not depend on~$\varphi$. For $t > K$ both sides vanish (\cref{thm:E2}). (In fact every $\varphi_s$ is an equivalence, by the argument in the proof of \cref{re:Nindep}(a).)

\emph{The ranges.} In internal degree $t \le K$, all cohomological degrees involved are $\le c_s \le N+K \le 2N-5$. There the sequences \eqref{eq:stage} are exact, \cref{thm:E2} applies, and $\sigma^*$ is injective by \cref{lem:stable}(a).
\end{proof}

Towers merely exist, so we cannot pick one of them to define \emph{the} page $E_r^{s,t}$. But for $r \ge 2$ all pages are subquotients of $\Ext$, and this allows us to compare them directly. Let $t + r - 1 \le K$, and let $T$ be a tower of height $K$ and length $s+r+1$, so that $E_r^{s,t}(T)$ and the differential on it are defined. The groups $B_r$ and $Z_r$ of its spectral sequence are subgroups of $E_1^{s,t}(T) = E_2^{s,t}(T)$, which is canonically isomorphic to $\Ext_\A^{s,t}$ (\cref{thm:E2}). In this way, we regard them as subgroups of $\Ext_\A^{s,t}$. We claim that they do not depend on~$T$. Indeed, if $T'$ is another such tower, then by \cref{prp:comparison}(a) there merely are maps of Adams towers $T \to T'$ and $T' \to T$ over~$\id_{S^N}$. By \cref{prp:comparison}(b), they both induce the identity on $\Ext_\A^{s,t}$. Since maps of towers respect $B_r$ and $Z_r$, the subgroups for $T$ and for $T'$ are contained in each other. Thus,
\[
B_r^{s,t} \subseteq Z_r^{s,t} \subseteq \Ext_\A^{s,t} \qquad \text{and} \qquad E_r^{s,t} :\equiv Z_r^{s,t}/B_r^{s,t}
\]
are defined without any choice. The same holds for the differentials $d_r$, because maps of towers commute with them.

The pages do not depend on $N$ and $K$ either. For a tower $T$ and a stem $n$ we write $F^s(T) :\equiv \im\bigl(\pi_{N+n}(X(s)) \to \pi_{N+n}(S^N)\bigr)$. As for every tower, there is a map $F^s(T) \to E_\infty^{s,n+s}(T)$, which sends the image of $\beta \in \pi_{N+n}(X(s))$ to the class of~$(g_s)_*(\beta)$.

\begin{restatable}[Independence of $N$ and $K$]{prp}{prpNindep}\label{re:Nindep}
\begin{enumerate}[label=(\alph*)]
\item Let $T$ and $T'$ be Adams towers of height $K$ and length $S$, in dimensions $N$ and $N+1$, and let $T''$ be the looped tower of~$T'$ (\cref{lem:looptower}), i.e.\ the Adams tower on the base $\Omega S^{N+1}$ whose stages are the loop spaces of the stages of~$T'$. There merely is a map of Adams towers $\varphi : T \to T''$ over the Freudenthal map $\eta : S^N \to \Omega S^{N+1}$. For any such $\varphi$, every $\varphi_s$ is $(2N-2)$-connected. Hence $\varphi$, followed by the isomorphisms of \cref{lem:looptower}(b), gives isomorphisms $E_r^{s,t}(T) \cong E_r^{s,t}(T')$ for all $r \ge 1$, commuting with the differentials and equal to the identity of $\Ext$ on $E_2$; and for $n \le N-2$ the suspension isomorphism $\pi_{N+n}(S^N) \cong \pi_{N+n+1}(S^{N+1})$ maps $F^s(T)$ onto $F^s(T')$, compatibly with the maps $F^s \to E_\infty$.
\item Let $T$ and $T'$ be Adams towers in dimension $N$ of heights $K \le K'$, and $\varphi : T' \to T$ a map of Adams towers over $\id$ (\cref{prp:comparison}(a)). Then every $\varphi_s$ is $c_s$-connected, where $c_s = N+K-s$. Hence $F^s(T') = F^s(T)$ in stems $n \le K-s$, and $\varphi$ induces isomorphisms $E_r^{s,t}(T') \cong E_r^{s,t}(T)$ for $t + r \le K+1$.
\end{enumerate}
\end{restatable}
The proof is in \cref{s:Nproofs}.

By (a) and (b), we have a well defined notion of the \emph{Adams spectral sequence of $S^0$}: its page $E_r^{s,t}$ is computed in any tower of height $K \ge t+r-1$, in any dimension $N \ge K+5$, and the filtration $F^s$ of $\pist{n}$ in any tower of height $K \ge n+s$ (\cref{thm:convergence}).

\section{Convergence}\label{s:convergence}

\begin{de}
A pointed map $h : A \pto A'$ is called \emph{$\F$-null in degrees $\le e$} if $h^* : \rH^d(A') \to \rH^d(A)$ is zero for all $d \le e$. By \cref{prp:tower}(a), the map $w_{s+1}$ of an Adams tower of height $K$ is $\F$-null in degrees $\le c_s = N+K-s$.
\end{de}

\begin{lem}[Composites of $\F$-null maps into $K_i(G)$]\label{lem:A}
Let $i \ge 1$ and let $G$ be an abelian group with subgroups $G = G_0 \supseteq G_1 \supseteq \cdots \supseteq G_e = 0$ such that each $G_l/G_{l+1}$ is a finite-dimensional $\F$-vector space. Let $A_e \xrightarrow{h_e} \cdots \xrightarrow{h_1} A_0$ be pointed maps, each $\F$-null in degree~$i$. Then for every pointed $c : A_0 \pto K_i(G)$ the composite $c \circ h_1 \circ \cdots \circ h_e$ is merely null.
\end{lem}
\begin{proof}
By induction on $e$; for $e = 0$, $K_i(0)$ is contractible. The short exact sequence $0 \to G_1 \to G \to G/G_1 \to 0$ gives a fiber sequence $K_i(G_1) \to K_i(G) \to K_i(G/G_1)$. Since $K_i(G/G_1) \simeq K_i^{\dim{G/G_1}}$, each component of the composite $A_1 \to A_0 \to K_i(G) \to K_i(G/G_1)$ is a class of $\rH^i(A_0)$ pulled back along $h_1$, hence zero. It follows that $c \circ h_1$ merely lifts to $c' : A_1 \pto K_i(G_1)$, and $c' \circ h_2 \circ \cdots \circ h_e$ is merely null by induction, as $G_1$ has a filtration of length $e-1$.
\end{proof}

\begin{lem}[{Composites of $\F$-null maps into $\trunc{j}{B}$}]\label{lem:B}
Let $B$ be pointed and $(N'-1)$-connected, $j \ge N'$, and suppose that for $N' \le k \le j$ the group $\pi_k(B)$ is merely finite with $2^{e_k}\pi_k(B) = 0$. Let $r :\equiv \sum_{k=N'}^j e_k$ and let $A_r \xrightarrow{h_r} \cdots \xrightarrow{h_1} A_0$ be pointed maps between pointed types, each $\F$-null in degrees $N', \ldots, j$. Then for every pointed $c : A_0 \pto B$, the composite $A_r \to A_0 \to B \to \trunc{j}{B}$ is merely null.
\end{lem}
\begin{proof}
By induction on $j$. For $j = N'-1$, $\trunc{j}{B}$ is contractible. Let $r' :\equiv \sum_{k<j} e_k$. By induction, the image of $c \circ h_1 \circ \cdots \circ h_{r'}$ in $\trunc{j-1}{B}$ is merely null, so its image in $\trunc{j}{B}$ merely lifts to the fiber $K_j(\pi_jB)$ of $\trunc{j}{B} \to \trunc{j-1}{B}$. The filtration of $\pi_j B$ by the subgroups $2^l\pi_jB$, $l = 0, \ldots, e_j$, has finite-dimensional quotients, so \cref{lem:A} applies to $h_{r'+1}, \ldots, h_{r'+e_j}$.
\end{proof}
Consequently, $c \circ h_1 \circ \cdots \circ h_r$ induces zero on $\pi_k$ for $k \le j$.

\begin{lem}\label{lem:powermap}
For a pointed type $A$ and $k \ge 0$ let $[2^k] : \Omega A \to \Omega A$, $\omega \mapsto \omega^{2^k}$ and consider the fiber sequence $\Omega^2 A \xrightarrow{\partial} P_k \to \Omega A \xrightarrow{[2^k]} \Omega A$. Then for $m \ge 1$:
\begin{enumerate}[label=(\alph*)]
\item $\ker\bigl(\partial_*:\pi_m(\Omega^2 A) \to \pi_m(P_k)\bigr) = 2^k\pi_{m+2}(A)$;
\item $\pi_m(P_k)$ is an extension of $\pi_{m+1}(A)[2^k]$ by $\pi_{m+2}(A)/2^k$; if $\pi_{m+1}(A)$ and $\pi_{m+2}(A)$ are finitely presented, then $\pi_m(P_k)$ is finite and $2^{2k}\pi_m(P_k) = 0$.
\end{enumerate}
\end{lem}
\begin{proof}
Immediate from exactness, together with \cref{lem:fp}(a) for the last claim.
\end{proof}

\begin{thm}[Filtration bound]\label{thm:bound}
Let $N \ge 3$ and $N \le n \le 2N-5$. Let $A_0 \xleftarrow{w_1} A_1 \xleftarrow{w_2} \cdots \xleftarrow{w_S} A_S$ be pointed $(N-1)$-connected types, where each map $w_s$ is $\F$-null in degrees $\le n$. Assume $\pi_m(A_0)$ is finitely presented for $N-1 \le m \le n$, and let $F^s :\equiv \im\bigl(\pi_n(A_s) \to \pi_n(A_0)\bigr)$. Then
\[
F^s \subseteq 2^k\pi_n(A_0) \qquad \text{for } 2k(n-N+1) \le s \le S.
\]
\end{thm}
\begin{proof}
By \cref{lem:powermap}(a) for $A :\equiv A_0$, an element $\alpha$ of $\pi_n(A_0) = \pi_{n-2}(\Omega^2 A_0)$ lies in $2^k\pi_n(A_0)$ if and only if $\partial_*(\alpha) = 0$. Let $\alpha = (w_1 \cdots w_s)_*(\beta) \in F^s$, with $s \ge 2k(n-N+1)$, and let us show that $\partial_*(\alpha) = 0$. Under $\pi_n = \pi_{n-2}\Omega^2$,
\[
\partial_*(\alpha) = \bigl(\partial \circ \Omega^2 w_1 \circ \cdots \circ \Omega^2 w_s\bigr)_*(\beta),
\]
and this is zero by \cref{lem:B}, applied to $B :\equiv P_k$, $c :\equiv \partial$, $N' :\equiv N-2$, $j :\equiv n-2$ and the first $2k(n-N+1)$ of the maps $\Omega^2 w_i$; here all the exponents $e_i$ of \cref{lem:B} can be taken to be $2k$.

\emph{The ranges.} We check the hypotheses of \cref{lem:B,lem:powermap}.
\begin{itemize}
\item The maps $\Omega^2 w_i$ are $\F$-null in degrees $\le n-2$: \cref{lem:stable}(a), applied to the $(N-1)$-connected $A_i$ and to the $(N-2)$-connected $\Omega A_i$, gives $\rH^d(\Omega^2 A_i) \cong \rH^{d+2}(A_i)$, naturally, for $d \le 2N-5$. This needs $N \ge 3$, and $n-2 \le 2N-5$.
\item $P_k$ is $(N-3)$-connected, by the long exact sequence, since $\Omega^2 A_0$ is $(N-3)$-connected and $\Omega A_0$ is $(N-2)$-connected.
\item For $N-2 \le i \le n-2$, the group $\pi_i(P_k)$ is finite with $2^{2k}\pi_i(P_k) = 0$, by \cref{lem:powermap}(b): the groups $\pi_{i+1}(A_0)$ and $\pi_{i+2}(A_0)$ are finitely presented, since $N-1 \le i+1$ and $i+2 \le n$.
\item \cref{lem:powermap}(a) is used in degree $m = n-2$, which is $\ge 1$. \qedhere
\end{itemize}
\end{proof}

The convergence for the Federer (and hence Serre) spectral sequence in HoTT, as constructed in \cite[\S 5.4]{vD} (see also \cite[Ex.~3.22]{Mult}), comes from exact sequences of five terms whose first and last terms vanish for a bounded tower \cite[\S 3.2.3]{Mult}. In our case, the tower is not bounded, but ``a half'' of such a plan survives:

\begin{lem}[The filtration of a tower]\label{lem:towerfil}
Let $W_\bullet$ be a tower as in \cref{ss:towerss}, with $W_q = W_0$ and $t_q = \id$ for $q < 0$. Fix $m \ge 2$ and $q \ge 0$. Let $F^q \subseteq \pi_m(W_0)$ be the image of $\pi_m(W_q)$ under the structure maps, and let
\[
D_\infty :\equiv \bigcap_{r \ge 1} \im\bigl(\pi_{m-1}(W_{q+r}) \to \pi_{m-1}(W_{q+1})\bigr).
\]
In the spectral sequence of the tower, let $Z_r$ and $B_r$ be the subgroups of $\pi_{m-1}(\fib t_q)$ of \cref{ss:towerss}, and put $Z_\infty :\equiv \bigcap_r Z_r$, $B_\infty :\equiv \bigcup_r B_r$ and $E_\infty :\equiv Z_\infty/B_\infty$. Then $B_\infty = B_{q+1}$, and the sequence
\[
0 \to F^{q+1} \longrightarrow F^q \xrightarrow{\ \varphi\ } E_\infty \xrightarrow{\ k\ } D_\infty
\]
is exact. Here the first map is the inclusion, $\varphi$ sends the image of $\beta \in \pi_m(W_q)$ to the class of $j(\beta)$, and $k$ is the map of the long exact sequence of \cref{ss:towerss}.
\end{lem}
\begin{proof}
For $r \ge q+1$, the structure maps from $W_q$ to $W_{q-r+1}$ reach $W_0$ and continue by identities, so $B_r = B_{q+1}$. As $B_r$ increases with~$r$, this gives $B_\infty = B_{q+1}$.

\emph{$\varphi$ is well defined.} For $\beta \in \pi_m(W_q)$ we have $k(j(\beta)) = 0$ by exactness, so $j(\beta)$ lies in every $Z_r$. If $\beta$ and $\beta'$ have the same image in $\pi_m(W_0)$, then $\beta - \beta'$ maps to $0$ in $\pi_m(W_0)$, so $j(\beta - \beta') \in B_{q+1} = B_\infty$.

\emph{Exactness at $F^q$.} If $j(\beta) \in B_\infty = B_{q+1}$, then $j(\beta) = j(\beta')$ for some $\beta'$ that maps to $0$ in $\pi_m(W_0)$. Then $\beta - \beta'$ lies in the kernel of~$j$, which is the image of $\pi_m(W_{q+1})$ by exactness. Hence the image of $\beta$ in $\pi_m(W_0)$, which is that of $\beta - \beta'$, lies in $F^{q+1}$. Conversely, $\varphi$ vanishes on $F^{q+1}$, since $j$ vanishes on the image of $\pi_m(W_{q+1})$.

\emph{Exactness at $E_\infty$.} For $z \in Z_\infty$, the element $k(z)$ is the image of an element of $\pi_{m-1}(W_{q+r})$ for every~$r$, i.e.\ $k(z) \in D_\infty$; and $k$ vanishes on $B_\infty$, which lies in the image of~$j$. Thus, $k$ is well defined on $E_\infty$, and $k \circ \varphi = 0$ as $k \circ j = 0$. Conversely, if $k(z) = 0$, then $z = j(\beta)$ for some $\beta \in \pi_m(W_q)$ by exactness, and the class of $z$ is the image under $\varphi$ of the image of~$\beta$.
\end{proof}

This is the argument of \cite[\S 3.2.3]{Mult}, in which $D_\infty$ is one of the two vanishing ``bounding terms''. The other one vanishes because the tower is constant below stage~$0$, and this is what gives $B_\infty = B_{q+1}$.

Now we show that even though for Adams towers $D_\infty$ need not be zero, $k$ vanishes on $E_\infty$.

\begin{thm}[Convergence]\label{thm:convergence}
Let $n \ge 0$. For $s \ge 0$ let $F^s \subseteq \pist{n}$ be the image of $\pi_{N+n}(X(s)) \to \pi_{N+n}(S^N)$, computed in any Adams tower of height $K \ge n+s$ and length $\ge s$, in any dimension $N \ge K+5$; by \cref{prp:comparison,re:Nindep} it does not depend on these choices. Let $T_{\mathrm{odd}} \subseteq \pist{n}$ be the subgroup of elements of finite odd order.
\begin{enumerate}[label=(\alph*)]
\item $F^{2k(n+1)} \subseteq 2^k\pist{n}$ for all $k \ge 1$.
\item $T_{\mathrm{odd}} \subseteq F^s$ for all $s$, and $\bigcap_s F^s = T_{\mathrm{odd}}$.
\item For every $s$ there is an isomorphism $F^s/F^{s+1} \cong E_\infty^{s,n+s} :\equiv Z_\infty/B_\infty$, where $Z_\infty :\equiv \bigcap_r Z_r$ and $B_\infty :\equiv \bigcup_r B_r = B_{s+1}$, given by $[w_*(\beta)] \mapsto [(g_s)_*\beta]$ for $\beta \in \pi_{N+n}(X(s))$. Here $Z_r$ and $B_r$ are subgroups of $E_1^{s,n+s} = E_2^{s,n+s} = \Ext^{s,n+s}$, computed in a tower of height $\ge n+s+r$; by \cref{re:Nindep}(b) they do not depend on it.
\end{enumerate}
\end{thm}
\begin{proof}
(a) Apply \cref{thm:bound} for the stages $A_s :\equiv X(s)$ of an Adams tower, in homotopy degree $N+n$: it gives $F^s \subseteq 2^k\pi_{N+n}(S^N) = 2^k\pist{n}$ for $s \ge 2k\bigl((N+n)-N+1\bigr) = 2k(n+1)$.

\emph{The ranges.} Take a tower of height $K :\equiv n+2k(n+1)$ and length $2k(n+1)$, in a dimension $N \ge K+5$; it computes $F^{2k(n+1)}$. The homotopy degree satisfies $N \le N+n \le 2N-5$, since $n \le K \le N-5$. The stages are $(N-1)$-connected (\cref{prp:stageshtpy}), the groups $\pi_m(S^N)$ are finitely presented \cite{BC,BLMM}, and for $s \le 2k(n+1) = K-n$, the map $w_s$ is $\F$-null in degrees $\le c_{s-1} = N+K-s+1$ (\cref{prp:tower}(a)), which is $\ge N+n$.

(b) Since $\pist{n}$ is finitely presented, (a) and \cref{lem:fp}(c) give $\bigcap_s F^s \subseteq \bigcap_k 2^k\pist{n} = T_{\mathrm{odd}}$. Conversely, let $\alpha \in T_{\mathrm{odd}}$ have odd order $m$. We show $\alpha \in F^s$ by induction on $s$. Write $\alpha = w_*(\beta)$ with $\beta \in \pi_{N+n}(X(s))$. Since $\pi_{N+n}(Y_s)$ is an $\F$-vector space and $m+1$ is even, $(g_s)_*((m+1)\beta) = 0$. By exactness, $(m+1)\beta$ lifts to $\pi_{N+n}(X(s+1))$, and $w_*((m+1)\beta) = (m+1)\alpha = \alpha$. Thus $\alpha \in F^{s+1}$. (The induction step takes place in a tower of height $\ge n+s+1$, which computes $F^s$ and $F^{s+1}$.)

(c) In the notation of \cref{ss:towerss}, the maps $j$ and $k$ of the Adams tower are $(g_s)_*$ and $\partial$ (\cref{ss:adamsss}). We apply \cref{lem:towerfil} in homotopy degree $m :\equiv N+n$. It says that $[w_*(\beta)] \mapsto [(g_s)_*\beta]$ is a well defined injective map $F^s/F^{s+1} \to E_\infty^{s,n+s}$, whose image consists of the classes $[z]$ with $\partial z = 0$. Here $\partial z$ lies in
\[
D_\infty = \bigcap_r \im\bigl(\pi_{N+n-1}(X(s+r)) \to \pi_{N+n-1}(X(s+1))\bigr).
\]
It remains to show that $\partial z = 0$ for every $z \in Z_\infty$. Note that $\partial z$ has order at most~$2$, since $2z = 0$ in the $\F$-vector space $E_1$. Thus, it suffices to show that every element of $D_\infty$ is divisible by every power of~$2$ in the finitely presented group $\pi_{N+n-1}(X(s+1))$: then $\partial z$ has odd order by \cref{lem:fp}(c), and hence $\partial z = 0$. Let $\ell \ge 1$ and $r :\equiv 2\ell n+1$. An element of $D_\infty$ is the image of an element of $\pi_{N+n-1}(X(s+r))$ under the $r-1$ maps $X(s+r) \to \cdots \to X(s+1)$, so it lies in $2^\ell\pi_{N+n-1}(X(s+1))$ by \cref{thm:bound}, applied to these $r-1 = 2\ell n$ maps in homotopy degree $N+n-1$.

\emph{The ranges.} The isomorphism is formed in a tower of height $K \ge n+2s+1$, which computes $F^s$, $F^{s+1}$ and $B_\infty = B_{s+1}$. The groups $Z_\infty$ and $D_\infty$ need taller towers. For each~$\ell$, take a tower of height $K' \ge K+r$, with stages $X'(\cdot)$; there merely is a map from it to ours over $\id$ (\cref{prp:comparison}(a)), and by \cref{re:Nindep}(b) it identifies $\pi_{N+n}(X'(s))$ with $\pi_{N+n}(X(s))$, $\pi_{N+n}(Y'_s)$ with $\pi_{N+n}(Y_s)$ and $\pi_{N+n-1}(X'(s+1))$ with $\pi_{N+n-1}(X(s+1))$, compatibly with $(g_s)_*$ and~$\partial$. Thus, we can apply \cref{lem:towerfil} in the taller tower, and there \cref{thm:bound} applies to the tail $X'(s+1) \leftarrow \cdots \leftarrow X'(s+r)$: its stages are $(N-1)$-connected with finitely presented homotopy groups (\cref{prp:stageshtpy}), as \cref{lem:fp}(c) also needs, and its maps are $\F$-null in degrees $\le N+K'-s-r+1$, which is $\ge N+n-1$. \Cref{thm:bound} needs the homotopy degree $N+n-1$ to be at least~$N$, i.e.\ $n \ge 1$; for $n = 0$, $D_\infty \subseteq \pi_{N-1}(X(s+1)) = 0$.
\end{proof}

The subgroups $F^s$ form a decreasing filtration of $\pist{n}$, which is called the \emph{Adams filtration}. We say that $\alpha \in F^s$ is \emph{detected} by the class of $E_\infty^{s,n+s}$ that corresponds to it under~(c). In computations one uses (c) in the form: if all differentials into and out of $(s,t)$ vanish from page $r_0$ on, then $E_\infty^{s,t} = E_{r_0}^{s,t}$.

\begin{exa}[Stem $0$]\label{exa:stem0}
In stem $0$ we have $F^s = 2^s\ZZ \subseteq \ZZ = \pist{0}$, because an element of $G :\equiv \pi_N(X(s))$ lifts to $X(s+1)$ if and only if it is divisible by~$2$. Indeed, by \eqref{eq:stagehtpy} it lifts if and only if $(g_s)_* : G \to \pi_N(Y_s)$ sends it to~$0$. As we have seen in the proof of \cref{prp:stageshtpy}, $(g_s)_*$ is the projection $G \to G/2G$, up to an isomorphism. In particular, the map $S^N \to S^N$ of degree~$2$ lifts to $X(1)$ but not to $X(2)$, and $2^s$ is detected by the class $h_0^s$ of \cref{fig:tower}.
\end{exa}

\section{Multiplicative structure}\label{s:mult}

\subsection{Pairings of towers}\label{ss:pairings}

In \cite{Mult}, the products on the pages of the Serre spectral sequence come from a pairing of towers. Such a pairing consists of pointed maps $W_p \wedge X_q \to Y_{p+q}$, for all integers $p$ and~$q$, that are compatible with the structure maps of the three towers $W_\bullet$, $X_\bullet$ and~$Y_\bullet$. The compatibility is given by homotopies, and these homotopies have to be compatible with each other as well. If they are, then the pairing is called \emph{coherent}. A coherent pairing induces products on all pages, which satisfy the Leibniz rule \cite[Thm.~3.26]{Mult}. We recall the precise definition in \cref{ss:coherence}.

For the Serre spectral sequence, \cite[Lemma~3.38]{Mult} gets the coherence of the pairing $W^p \wedge X^q \to Y^{p+q}$ on Whitehead towers from connectivity: $W^p \wedge X^q$ is $(p+q-1)$-connected, so the map to $Y$ lifts \emph{uniquely} to the $(p+q-1)$-connected cover (\cref{de:cover}), and the squares and cubes of \cite[Def.~3.25]{Mult} commute by uniqueness. This does not work for Adams towers. A map into $X(s-1)$ lifts to $X(s)$ if its composite with $g_{s-1}$ is null, but the lift is usually not unique: two lifts differ by a map into $\Omega Y_{s-1}$, i.e.\ by a tuple of cohomology classes. In \cref{ss:fullpairing} we construct the pairing in such a way that coherence holds by definition. First, we record the part of the multiplicative structure that needs no coherence at all, and which suffices for all computations in \cref{s:stems}.

\subsection{Composition with a stable map}\label{ss:cheap}

Of course, we at least need a tractable algebraic product on the first page. In the case of $\Ext$ groups, this is the \emph{Yoneda product}, which we recall first.
Let $B_\bullet$ and $B'_\bullet$ be free resolutions of $\F$ in internal degrees $\le K$ (for instance, the same one). Let $a \in \Ext_\A^{f,u}$ be represented by a cocycle $\hat a : B_f \to \Sigma^u\F$, and let $x \in \Ext_\A^{s,t}$ be represented by a cocycle $\hat x : B'_s \to \Sigma^t\F$, with $u+t \le K$. As in the comparison theorem (\cref{lem:Extmin}(a)), $\hat a$ lifts to a chain map $\tilde a_\bullet$, which is unique up to chain homotopy:
\[
\begin{tikzcd}[column sep=2.4em, row sep=1.9em, ampersand replacement=\&]
\cdots \arrow[r] \& B_{f+2} \arrow[r, "\partial"] \arrow[d, "\tilde a_2"] \& B_{f+1} \arrow[r, "\partial"] \arrow[d, "\tilde a_1"] \& B_f \arrow[d, "\tilde a_0"] \arrow[dr, "\hat a"] \& \& \\
\cdots \arrow[r] \& \Sigma^uB'_2 \arrow[r, "\partial"] \& \Sigma^uB'_1 \arrow[r, "\partial"] \& \Sigma^uB'_0 \arrow[r, "\varepsilon"] \& \Sigma^u\F \arrow[r] \& 0
\end{tikzcd}
\]
The composite $\hat x \circ \tilde a_s : B_{f+s} \to \Sigma^uB'_s \to \Sigma^{u+t}\F$ is a cocycle, whose homology class depends only on $a$ and~$x$. It is called the \emph{Yoneda product} of $a$ and $x$ and denoted $a \cdot x \in \Ext_\A^{f+s,u+t}$. This product makes $\Ext_\A(\F,\F)$ an associative algebra, which is commutative because the Hopf algebra $\A$ is cocommutative (\cref{cor:Astructure}(c)). This is textbook algebra, see e.g.\ \cite[Ch.~9]{McC}.

\begin{prp}[Multiplication by a fixed class]\label{prp:cheap}
Let $T$ be an Adams tower for $S^N$ of height $\ge k+f$. Let $\alpha \in F^f \subseteq \pist{k}$, represented by a pointed map $\alpha : S^{N+k} \pto S^N$, let $\tilde\alpha \in \pi_{N+k}(X(f))$ be a lift, and let $a :\equiv (g_f)_*\tilde\alpha \in \pi_{N+k}(Y_f) = \Ext^{f,f+k}$; its class in $E_\infty^{f,f+k}$ is the one that detects~$\alpha$. Let $T'$ be an Adams tower for $S^{N+k}$ whose height is at least that of $T$. Then there merely is a map of towers $X'(s) \to X(s+f)$ ($s \ge 0$) extending $\tilde\alpha : X'(0) = S^{N+k} \to X(f)$. It induces $\Phi_\alpha : E_r^{s,t}(T') \to E_r^{s+f,t+f+k}(T)$ for $r \ge 1$ with:
\begin{enumerate}[label=(\roman*)]
\item $\Phi_\alpha \circ d_r = d_r \circ \Phi_\alpha$;
\item on $E_2 = \Ext$, $\Phi_\alpha(x) = a \cdot x$, the Yoneda product;
\item on $E_\infty$: if $\beta \in F^s$ is detected by $b$, then $\alpha \circ \beta \in F^{s+f}$, and its class in $E_\infty^{s+f}$ is $\Phi_\alpha(b)$.
\end{enumerate}
After the identifications of \cref{re:Nindep}, $\Phi_\alpha$ is an endomorphism of bidegree $(f,f+k)$ of the Adams spectral sequence of $S^0$.
\end{prp}
\begin{proof}
The map of towers is built as in \cref{prp:comparison}(a), starting from $\varphi_0 :\equiv \tilde\alpha$; this uses only the surjectivity of the $g'^*$ of $T'$, in degrees which contain those of the fundamental classes of $T$ at the corresponding stages. A map of towers shifted by $f$ is a map of towers $W'_\bullet \to W_{\bullet+f}$ (for negative indices, use $\tilde\alpha$ followed by structure maps), so \cite[Prop.~3.35]{Mult} gives (i). On $E_1$, $\Phi_\alpha$ is given by precomposition with $\A$-linear maps $\tilde a_s : B_{f+s} \to \Sigma^{f+k}B'_s$ that form a chain map, as in the proof of \cref{prp:comparison}(b). The composite $\varepsilon \circ \tilde a_0 : B_f \to \Sigma^{f+k}B'_0 \to \Sigma^{f+k}\F$ sends a generator $\iota_{f,j}$ to $\tilde\alpha^*g_f^*(\iota_{f,j}) \in \rH^{N+k}(S^{N+k}) = \F$, which is $\langle \iota_{f,j}, a\rangle$ (\cref{lem:kronecker}(a)). In other words, this composite is the cocycle that represents~$a$ (\cref{thm:E2}(a)), and (ii) follows from the definition of the Yoneda product. (iii) holds by construction: $\alpha \circ w'_*(\tilde\beta) = w_*(\varphi_s \tilde\beta)$, and the identification of \cref{thm:convergence}(c) is natural.
\end{proof}
We write $ab$ for $\Phi_\alpha(b)$.

\begin{exa}\label{exa:cheap}
\begin{enumerate}[label=(\alph*)]
\item $\alpha = 2$, the degree-$2$ map: $2^* = 0$ on $\rH^N(S^N)$, so $f = 1$. Its lift to $\pi_N(X(1)) = 2\ZZ$ is the generator, on which the class dual to $\Sq{1}$ is nonzero; so $2$ is detected by $h_0$, and $\Phi_2$ is multiplication by $h_0$.
\item Any $\alpha$ detected by a permanent cycle exists by \cref{thm:convergence}(c), and \cref{prp:cheap} applies to it. For instance, $\sigma \in \pist{7}$ detected by $h_3$ exists once $h_3$ is known to be a permanent cycle (\cref{s:stems}), although the octonionic Hopf fibration is not available in HoTT (it is left open in \cite{BRcd}).
\end{enumerate}
\end{exa}

\paragraph{Composition and smash products.}
First recall some of the conventions of \cite[\S 2.3]{Mult} used to avoid dealing with the coherences of the smash product. For pointed types $A$ and $B$, the equivalences
\[
\Sigma\text{-in} : \Sigma(A \wedge B) \simeq \Sigma A \wedge B, \qquad \Sigma\text{-in}_2 : \Sigma(A \wedge B) \simeq A \wedge \Sigma B
\]
move a suspension into a smash product \cite[Def.~2.24, Lemma~6.6]{Mult}, and they are natural \cite[Lemma~6.8]{Mult}. Iterating them gives equivalences
\[
\Sigma\text{-in}^n : \Sigma^n B \simeq S^n \wedge B, \qquad \Sigma\text{-in}_2^b : \Sigma^b A \simeq A \wedge S^b.
\]
The same recursion defines the equivalences $j^{p,q} : S^{p+q} \simeq S^p \wedge S^q$ of \cite[\S 2.3]{Mult}, through which maps into and out of smash products of spheres become maps between spheres. The \emph{flip} $\mathrm{flip} : \Sigma A \to \Sigma A$ exchanges the two poles and inverts the meridians. For $f : \Sigma A \pto B$ one writes $-f :\equiv f \circ \mathrm{flip}$, and $(-1)^p f$ for $f$ if $p$ is even and for $-f$ if $p$ is odd. Under $\pi_m(B) \cong \trunc{0}{S^m \pto B}$, the operation $f \mapsto -f$ is the inverse. The swap $\overline{\mathrm{swap}} : A \wedge B \to B \wedge A$ is natural, and on spheres $\overline{\mathrm{swap}} \circ j^{p,q} = (-1)^{pq} j^{q,p}$ (proof of \cite[Prop.~3.11]{Mult}). Finally, for $m \ge 1$, a self-equivalence of $S^m$ is merely homotopic to the identity or to the flip, since $\pi_m(S^m) \cong \ZZ$.

Using the maps $j^{p,q}$, we can make sense of the following statement (that we are about to prove): stably, composition of maps between spheres is the smash product, up to sign.

\begin{lem}[Composition and smash product]\label{lem:compsmash}
Let $f : S^n \pto S^a$ and $h : S^{n'} \pto S^b$ be pointed maps, with $b, n \ge 1$. Then the class of
\[
(j^{a,b})^{-1} \circ (f \wedge h) \circ j^{n,n'} : S^{n+n'} \pto S^{a+b}
\]
in $\pi_{n+n'}(S^{a+b})$ is $\pm[\Sigma^b f \circ \Sigma^n h]$. In particular, if $f$ and $h$ represent $\alpha \in \pist{k}$ and $\beta \in \pist{l}$, with $n = a+k$ and $n' = b+l$, then this map represents $\pm\,\alpha \circ \beta$.
\end{lem}
\begin{proof}
The smash product of $f$ and $h$ is the composite
\[
S^n \wedge S^{n'} \xrightarrow{\ \id \wedge h\ } S^n \wedge S^b \xrightarrow{\ f \wedge \id\ } S^a \wedge S^b,
\]
and by naturality of $\Sigma\text{-in}^n$ and $\Sigma\text{-in}_2^b$,
\[
\id \wedge h = \Sigma\text{-in}^n \circ \Sigma^n h \circ (\Sigma\text{-in}^n)^{-1}, \qquad f \wedge \id = \Sigma\text{-in}_2^b \circ \Sigma^b f \circ (\Sigma\text{-in}_2^b)^{-1}.
\]
Hence
\[
(j^{a,b})^{-1} \circ (f \wedge h) \circ j^{n,n'} = u_1 \circ \Sigma^b f \circ u_2 \circ \Sigma^n h \circ u_3,
\]
where $u_1 :\equiv (j^{a,b})^{-1} \circ \Sigma\text{-in}_2^b$, $u_2 :\equiv (\Sigma\text{-in}_2^b)^{-1} \circ \Sigma\text{-in}^n$ and $u_3 :\equiv (\Sigma\text{-in}^n)^{-1} \circ j^{n,n'}$ are self-equivalences of $S^{a+b}$, $S^{n+b}$ and $S^{n+n'}$. Each of them is merely homotopic to the identity or to the flip, and by naturality of the flip, flips can be moved past the suspensions $\Sigma^b f$ and $\Sigma^n h$ to the right end of the composite, where each of them changes the sign of the class. This gives the first claim. The second holds because $\Sigma^b f$ and $\Sigma^n h$ represent $\alpha$ and $\beta$, and their composite represents $\alpha \circ \beta$.

\emph{The ranges.} For the second claim, the maps have to be in the stable range: $a \ge k+2$ and $b \ge l+2$. Then all the suspensions above are in the stable range as well, and $\pi_{n+n'}(S^{a+b}) \cong \pist{k+l}$.
\end{proof}

\begin{lem}[Squares of odd-degree elements]\label{lem:gradedcomm}
Let $\alpha \in \pist{k}$ with $k$ odd, and $\alpha^2 :\equiv \alpha \circ \alpha \in \pist{2k}$. Then $2\alpha^2 = 0$.
\end{lem}
\begin{proof}
Choose a pointed map $f : S^n \pto S^a$ that represents $\alpha$, with $a \ge k+2$ even. Then $n :\equiv a+k$ is odd. Put
\[
g :\equiv (j^{a,a})^{-1} \circ (f \wedge f) \circ j^{n,n} : S^{2n} \pto S^{2a}.
\]
By \cref{lem:compsmash}, $[g] = \pm[X]$ with $X :\equiv \Sigma^a f \circ \Sigma^n f$, which represents $\alpha^2$. It suffices to show that $2[g] = 0$.

The swap is natural, so $\overline{\mathrm{swap}} \circ (f \wedge f) = (f \wedge f) \circ \overline{\mathrm{swap}}$. On spheres, we have $\overline{\mathrm{swap}} \circ j^{a,a} = j^{a,a}$, because $a^2$ is even, and $\overline{\mathrm{swap}} \circ j^{n,n} = j^{n,n} \circ \mathrm{flip}$, because $n^2$ is odd. Composing with $(j^{a,a})^{-1}$ on the left and with $j^{n,n}$ on the right, we get $g = g \circ \mathrm{flip}$, i.e.\ $[g] = -[g]$.
\end{proof}

\subsection{The full pairing}\label{ss:fullpairing}

In this section we construct the products on all pages of the Adams spectral sequence.

\begin{thm}[Multiplicative structure]\label{thm:mult}
For $r \ge 2$, the pages of the Adams spectral sequence of $S^0$ have products $E_r^{s,t} \otimes E_r^{s',t'} \to E_r^{s+s',t+t'}$ with the following properties.
\begin{enumerate}[label=(\alph*)]
\item On $E_2 = \Ext$ the product is the Yoneda product.
\item $d_r(xy) = d_r(x)\,y + x\,d_r(y)$, and the product on $E_{r+1}$ is the one induced by the product on~$E_r$. In particular, the products on all pages are determined by~(a), they are associative and commutative, and $1 \in E_r^{0,0}$ is a unit.
\item If $a$ detects $\alpha \in F^s$, then multiplication by $a$ is the map $\Phi_\alpha$ of \cref{prp:cheap}. If moreover $b$ detects $\beta \in F^{s'}$, then $ab$ is the class of $\alpha \circ \beta \in F^{s+s'}$ in~$E_\infty$. In particular, on~$E_\infty$ the product is induced by composition.
\end{enumerate}
\end{thm}

\paragraph{The idea.}
In \cref{prp:cheap} we multiplied by the class of an element $\alpha$ of a stable stem. We represented $\alpha$ by a map $X'(0) = S^{N'} \to X(s)$, extended this map to a map of towers $X'(\bullet) \to X(s+\bullet)$, and took the induced map of spectral sequences. In this way we can only multiply by permanent cycles. To get all products, we will consider all maps of towers at the same time. Let $M_s$ be the type of maps of towers $\varphi : X'(\bullet) \to X(s+\bullet)$. These types themselves form a tower~$M_\bullet$, and there are two natural maps:
\[
\begin{aligned}
\rho &: M_s \to \Omega^{N'}X(s), &\qquad \varphi &\mapsto \varphi_0,\\
\ev &: M_s \wedge X'(j) \to X(s+j), &\qquad (\varphi,x) &\mapsto \varphi_j(x).
\end{aligned}
\]
The map $\rho$ restricts $\varphi$ to the sphere $X'(0)$, and $\ev$ applies $\varphi$ to the points of the stages of~$T'$.

We will see that $\ev$ is a coherent pairing, and thus it induces products $E_r(M_\bullet) \otimes E_r(T') \to E_r(T)$. On the other hand, the tower $\Omega^{N'}X(\bullet)$ has the same spectral sequence as~$T$, up to a shift of the homotopy degrees by~$N'$, and we will show that $\rho$ induces isomorphisms $E_r^{s,t}(M_\bullet) \cong E_r^{s,t}(T)$ for $r \ge 2$ and $s \ge 0$. This is plausible, because we have already seen in \cref{prp:cheap} that every map $\varphi_0$ extends to a map of towers, and that from the second page on, the induced map does not depend on the extension. Together, we get the products that we are looking for:
\begin{equation}\tag{$\star$}\label{eq:zigzag}
E_r(T) \otimes E_r(T') \xleftarrow[\ \cong\ ]{\ \rho \otimes \id\ } E_r(M_\bullet) \otimes E_r(T') \xrightarrow{\ \ev\ } E_r(T), \qquad r \ge 2.
\end{equation}
For spectra, the tower $M_\bullet$ is known: it is the function object of the two towers \cite[Def.~11.7.20]{Rog21}, and \cite[\S 5.6]{Rog12} sketches a proof of Moss's theorem on the composition pairing \cite{Moss68} that uses it.

\paragraph{The tower of maps.}
Let $T$ be an Adams tower for $S^N$ of height~$K$, with the usual notation $X(s)$, $w_s$, $g_s$, $Y_s$. Let $T'$ be an Adams tower for $S^{N'}$ of height~$K'$, with the notation $X'(j)$, $w'_j$, $g'_j$, $Y'_j$. We assume that $K' > K$ and $N \ge N'+3$, and that the length of each tower is greater than its height. (By the second condition, the groups $\pi_{N+n}(X(s)) \cong \pi_{N-N'+n}(\Omega^{N'}X(s))$ in the stems $n \ge -2$ are homotopy groups of $\Omega^{N'}X(s)$ in positive degrees. The other two conditions only matter for the ranges.) As in \cref{ss:adamsss}, the stages are indexed by all integers, with identity maps outside the actual tower, and we let $Y_s$ and $Y'_j$ be the one-point type there.

\begin{de}[The tower of maps]\label{de:maptower}
For $s \in \ZZ$, let $M_s$ be the type of maps of towers from $X'(\bullet)$ to $X(s+\bullet)$. An element $\varphi : M_s$ consists of pointed maps $\varphi_j : X'(j) \pto X(s+j)$ and pointed homotopies $h_j : w_{s+j+1} \circ \varphi_{j+1} = \varphi_j \circ w'_{j+1}$, for all $j \in \ZZ$:
\[
\begin{tikzcd}[column sep=3.2em, row sep=2.4em, ampersand replacement=\&]
\cdots \arrow[r] \& X'(2) \arrow[r, "w'_2"] \arrow[d, "\varphi_2"'] \arrow[dr, phantom, "h_1" description] \& X'(1) \arrow[r, "w'_1"] \arrow[d, "\varphi_1"'] \arrow[dr, phantom, "h_0" description] \& X'(0) \mathrlap{\ = S^{N'}} \arrow[d, "\varphi_0"] \\
\cdots \arrow[r] \& X(s+2) \arrow[r, "w_{s+2}"'] \& X(s+1) \arrow[r, "w_{s+1}"'] \& X(s)
\end{tikzcd}
\]
The constant maps and homotopies form the basepoint of~$M_s$. If we compose all the maps and homotopies of an element of $M_{s+1}$ with the structure maps of~$T$, then we get an element of~$M_s$. With these maps $M_{s+1} \to M_s$, the types $M_s$ form a tower~$M_\bullet$. It is called the \emph{tower of maps} from $T'$ to~$T$.
\end{de}

The maps $\ev : M_s \wedge X'(j) \to X(s+j)$ form a pairing $M_\bullet \wedge X'(\bullet) \to X(\bullet)$. In \cref{ss:coherence} we recall from \cite{Mult} a notion of ``coherence'' that is sufficient to get products on all pages (\cref{thm:coherent}), and we show that this pairing is coherent (\cref{lem:evcoherent}). This gives us products
\[
E_r(M_\bullet) \otimes E_r(T') \longrightarrow E_r(T), \qquad d_r(x \cdot y) = d_r(x) \cdot y + x \cdot d_r(y), \qquad r \ge 1,
\]
and the product on $E_{r+1}$ is the one induced by the product on~$E_r$. (Signs do not matter, because the groups $E_r(T)$ are $\F$-vector spaces.)

\paragraph{The first page.}
Now we compute the spectral sequence of~$M_\bullet$. Its first page consists of the homotopy groups of the fibers of the maps $M_{s+1} \to M_s$, so let us find these fibers. The components of an element $\hat\varphi : M_{s+1}$ are maps $\hat\varphi_j : X'(j) \to X(s+j+1)$. If $\varphi$ is the image of $\hat\varphi$ in~$M_s$, then these maps are diagonals in the ladder of~$\varphi$:
\[
\begin{tikzcd}[column sep=3.6em, row sep=2.8em, ampersand replacement=\&]
\cdots \arrow[r] \& X'(2) \arrow[r] \arrow[d, "\varphi_2"'] \& X'(1) \arrow[r] \arrow[d, "\varphi_1"' near end] \arrow[dl, "\hat\varphi_1" description] \& X'(0) \arrow[d, "\varphi_0"] \arrow[dl, "\hat\varphi_0" description] \\
\cdots \arrow[r] \& X(s+2) \arrow[r] \& X(s+1) \arrow[r] \& X(s)
\end{tikzcd}
\]
Thus, to lift a ladder $\varphi : M_s$ to $M_{s+1}$ means to find a diagonal in each of its squares, together with homotopies in the two triangles that compose to~$h_j$.

Since the stages of $T$ are fibers, we can say when this is possible. Let $C'_j$ be the cofiber of~$w'_{j+1}$. Consider the diagram
\[
\begin{tikzcd}[column sep=3.2em, row sep=2.2em, ampersand replacement=\&]
X'(j+1) \arrow[r, "w'_{j+1}"] \arrow[d, "\varphi_{j+1}"'] \& X'(j) \arrow[r] \arrow[d, "\varphi_j"] \& C'_j \arrow[d, dashed, "g^M_s(\varphi)_j"] \\
X(s+j+1) \arrow[r, "w_{s+j+1}"'] \& X(s+j) \arrow[r, "g_{s+j}"'] \& Y_{s+j}
\end{tikzcd}
\]
Clearly, the dashed map exists.
Put $Y^M_s :\equiv \prod_j \bigl(C'_j \pto Y_{s+j}\bigr)$. We get a map $g^M_s : M_s \to Y^M_s$, which sends a ladder $\varphi$ to the family of the dashed maps.

\begin{lem}\label{lem:Mfib}
The map $M_{s+1} \to M_s$ is the fiber of $g^M_s : M_s \to Y^M_s$. In other words, to lift $\varphi$ to $M_{s+1}$ is the same as to give null-homotopies of all the maps $g^M_s(\varphi)_j$.
\end{lem}
\begin{proof}
We have to compare diagonals $\delta : X'(j) \pto X(s+j+1)$ in the $j$th square of the ladder with null-homotopies of $g^M_s(\varphi)_j$. Since $X(s+j+1)$ is the fiber of $g_{s+j}$, a map $\delta$ with a homotopy $w_{s+j+1} \circ \delta = \varphi_j$ in the lower triangle is the same as a null-homotopy of $g_{s+j} \circ \varphi_j$. A homotopy $\varphi_{j+1} = \delta \circ w'_{j+1}$ in the upper triangle, compatible with~$h_j$, then says that on $X'(j+1)$ this null-homotopy agrees with the one that comes from the lower row, i.e.\ with the one that defines the dashed map~$g^M_s(\varphi)_j$. By the universal property of the cofiber, both together are the same as a null-homotopy of~$g^M_s(\varphi)_j$.
\end{proof}

Thus, the tower $M_\bullet$ is built in the same way as an Adams tower, with $g^M_s : M_s \to Y^M_s$ in place of $g_s : X(s) \to Y_s$. The first page of its spectral sequence consists of the groups
\[
E_1^{s,t}(M_\bullet) :\equiv \pi_a(Y^M_s) \cong \prod_j \pi_a\bigl(C'_j \pto Y_{s+j}\bigr), \qquad a :\equiv N - N' + t - s \ge 1.
\]
Here only finitely many factors are nontrivial, because $Y_{s+j}$ is the one-point type for all but finitely many~$j$. We have chosen the indices in such a way that $\rho$ preserves $s$ and~$t$, and that the products add them.

Let $B_\bullet$ and $B'_\bullet$ be the resolutions of $\F$ that belong to $T$ and~$T'$ (\cref{prp:resolution}). We will now see that the elements of $E_1(M_\bullet)$ are ladders as well, but this time between $B_\bullet$ and~$B'_\bullet$. 

Let us fix $s$ and~$t$. An element of $E_1^{s,t}(M_\bullet) = \pi_a(Y^M_s)$ has a component in $\pi_a(C'_j \pto Y_{s+j})$ for every~$j$. Such a component corresponds to a tuple of cohomology classes of~$C'_j$, one for each factor of~$Y_{s+j}$, i.e.\ for each generator of the free module~$B_{s+j}$. In the stable range, $C'_j$ has the same cohomology as $Y'_j$ (\cref{lem:stable}(d)), i.e.\ $B'_j$ up to a shift of degrees. By the above definition of~$a$, each generator of $B_{s+j}$ of internal degree~$u$ gives an element of $B'_j$ of internal degree~$u-t$. Thus, we get an $\A$-linear map $f_j : B_{s+j} \to \Sigma^tB'_j$ for every~$j$:
\[
\begin{tikzcd}[column sep=2.6em, row sep=2.2em, ampersand replacement=\&]
\cdots \arrow[r] \& B_{s+2} \arrow[r, "\partial"] \arrow[d, "f_2"] \& B_{s+1} \arrow[r, "\partial"] \arrow[d, "f_1"] \& B_s \arrow[d, "f_0"] \& \\
\cdots \arrow[r] \& \Sigma^tB'_2 \arrow[r, "\partial'"'] \& \Sigma^tB'_1 \arrow[r, "\partial'"'] \& \Sigma^tB'_0 \arrow[r, "\varepsilon'"'] \& \Sigma^t\F
\end{tikzcd}
\]
The squares of this ladder do not have to commute. Let $\Hom^s(B,B')^t$ be the vector space of all such families $f = (f_j)_{j \ge 0}$ of $\A$-linear maps\footnote{We put $B_m :\equiv 0$ for $m < 0$, and we regard $B_m$ as the free module on the classes $\iota_{m,k}$. In the internal degrees that we use, this is the same.}. For $f \in \Hom^s(B,B')^t$ we define $D(f) \in \Hom^{s+1}(B,B')^t$ by
\[
D(f)_j :\equiv f_j \circ \partial_{s+j+1} + \partial'_{j+1} \circ f_{j+1} : B_{s+j+1} \to \Sigma^tB'_j.
\]
The vector spaces $\Hom^s(B,B')^t$, for $s \in \ZZ$, and the maps $D$ form the usual $\Hom$ complex of $B_\bullet$ and~$B'_\bullet$: we have $D(f) = 0$ if and only if $f$ is a chain map, and two chain maps are chain homotopic if and only if their difference is $D(h)$ for some~$h$.

\begin{restatable}[The first page of $M_\bullet$]{prp}{prpMpage}\label{prp:Mpage}
Let $t \ge -1$ and $N - N' + t - s \ge 1$.
\begin{enumerate}[label=(\alph*)]
\item There is an isomorphism $E_1^{s,t}(M_\bullet) \cong \Hom^s(B,B')^t$, and the differential $d_1$ of the spectral sequence corresponds to~$D$.
\item Let $f \in \Hom^s(B,B')^t$, and let us regard the elements of $E_1(T)$ and $E_1(T')$ as $\A$-linear maps from $B_\bullet$ and $B'_\bullet$ to~$\F$, as in \cref{thm:E2}(a). Then $\rho : E_1^{s,t}(M_\bullet) \to E_1^{s,t}(T)$ sends $f$ to $B_s \xrightarrow{f_0} \Sigma^tB'_0 \xrightarrow{\varepsilon'} \Sigma^t\F$, and the product of $f$ with $y \in E_1^{j,t'}(T')$ is the composite $y \circ f_j : B_{s+j} \to \Sigma^tB'_j \to \Sigma^{t+t'}\F$.
\end{enumerate}
\end{restatable}
The proof of~(a) is in \cref{ss:Mpagea}, and the proof of~(b) is in \cref{ss:Mpageb}.

\paragraph{The second page.}
By \cref{prp:Mpage}(a), the elements of $E_2(M_\bullet)$ are chain maps $f : B_{s+\bullet} \to \Sigma^tB'_\bullet$ up to chain homotopy. By~(b), $\rho$ sends $f$ to the class of the cocycle $\varepsilon' \circ f_0$ in $E_2(T) = \Ext_\A$. As in \cref{ss:cheap}, every cocycle $\hat a : B_s \to \Sigma^t\F$ lifts to a chain map~$f$, i.e.\ $\varepsilon' \circ f_0 = \hat a$, and up to chain homotopy this lift depends only on the class of~$\hat a$. In other words, $\rho$ is an isomorphism on the second page. It follows that the same holds for all later pages:

\begin{lem}\label{lem:rho}
For $r \ge 2$, $s \ge 0$ and $t - s \ge -1$, the map $\rho : E_r^{s,t}(M_\bullet) \to E_r^{s,t}(T)$ is an isomorphism.
\end{lem}
\begin{proof}
We have just seen this for $r = 2$. Suppose that it holds for~$r$, and let us show it for $r+1$. In the stem $t - s = -1$ there is nothing to show, because both groups are~$0$ already for $r = 2$ (\cref{lem:Extmin}(c)). Let $t - s \ge 0$. As $E_{r+1}$ is the homology of~$E_r$, we have to compare the differentials $d_r$ from and to $E_r^{s,t}$ in the two spectral sequences. The first one ends in the stem $t - s - 1 \ge -1$, where $\rho$ is an isomorphism as well. The second one starts in filtration $s - r$. If $s - r \ge 0$, then $\rho$ is an isomorphism there, too. If $s - r < 0$, then this differential is zero in both spectral sequences. For~$T$ this holds because $E_r(T)$ is zero in negative filtrations. For $M_\bullet$, let $x$ be an element of filtration $s - r$. Then $\rho(d_r(x)) = d_r(\rho(x)) = 0$, and $\rho$ is injective on $E_r^{s,t}(M_\bullet)$, so that $d_r(x) = 0$.

\emph{The ranges.} To compute $E_2^{s,t}(M_\bullet)$, we use \cref{prp:Mpage} in the filtrations $s-1$, $s$ and $s+1$, for the same~$t$. We have $t \ge s - 1 \ge -1$, and $N - N' + t - (s+1) \ge N - N' - 2 \ge 1$. The generators of $B_\bullet$ have internal degrees $\le K$, so we need the exactness of $B'_\bullet$ only in internal degrees $\le K - t \le K + 1 \le K'$.
\end{proof}

\begin{proof}[Proof of \cref{thm:mult}]
We define the product of $x \in E_r(T)$ and $y \in E_r(T')$ as in \eqref{eq:zigzag}, namely $x \cdot y :\equiv \ev_*\bigl(\rho\inv(x) \otimes y\bigr)$. By \cref{lem:rho} this makes sense, because the groups $E_r^{s,t}(T)$ with $s < 0$ or $t - s < 0$ are zero. The dimensions and the heights of $T$ and $T'$ can be as large as we like, so by \cref{re:Nindep} these are products on the pages of the Adams spectral sequence of~$S^0$.

(a) Let $x \in E_2(T)$ be the class of a cocycle $\hat a : B_s \to \Sigma^t\F$, and let $y \in E_2(T')$ be the class of a cocycle $\hat y : B'_j \to \Sigma^{t'}\F$. As we have seen before \cref{lem:rho}, $\rho\inv(x)$ is the class of a chain map~$f$ that lifts~$\hat a$. By \cref{prp:Mpage}(b), $x \cdot y$ is the class of~$\hat y \circ f_j$. But this is exactly how we defined the Yoneda product in \cref{ss:cheap}.

Part~(b) holds, because it holds for the pairing of $M_\bullet$ with~$T'$, and because $\rho$ commutes with the differentials. By (a) and~(b), the products do not depend on the choice of $T$ and~$T'$.

(c) Let $a \in E_2$ be the class that \cref{prp:cheap} assigns to a lift of~$\alpha$. It is a permanent cycle, so by~(b) multiplication by $a$ commutes with all~$d_r$. The same holds for~$\Phi_\alpha$. On $E_2$ both are the Yoneda product with~$a$, and hence they agree on all pages. The second claim was shown in \cref{prp:cheap}(iii).

\emph{The ranges.} To form the product on $E_r^{s,t} \otimes E_r^{s',t'}$, we use a tower $T$ of height $K \ge t+t'+r-1$ (\cref{re:Nindep}).
\end{proof}

\begin{re}[The classical construction]
Classically, one uses the smash product of two Adams towers. Its stages are the unions of the $X'(j) \wedge X(k)$ with $j + k = s$. In type theory, such a union is a colimit of smash products, and it takes some work to compute its cohomology and to map it to an Adams tower. The types $M_s$ are limits of the types $X'(j) \pto X(k)$ instead, and limits commute with fibers. This is why \cref{lem:Mfib} is easy.
\end{re}

\begin{re}[Beyond products]\label{re:beyond}
The next step would be Toda brackets and the corresponding Massey products in $E_2$ \cite{Moss}. We will come back to this in \cref{s:future}.
\end{re}

\section{The \texorpdfstring{$2$}{2}-primary stable stems through degree \texorpdfstring{$13$}{13}}\label{s:stems}

\subsection{Algebraic input}
The following facts about $\Ext_\A^{s,t} :\equiv \Ext_\A^{s,t}(\F,\F)$ are pure algebra over the explicitly known $\A$ (\cref{cor:Astructure}); see \cite{Bruner97}, \cite[\S 3.2]{Rav}.
\begin{enumerate}[label=(X\arabic*)]
\item\label{X1} \emph{Vanishing line} \cite{Adams66}: $\Ext^{s,t} = 0$ for $0 < t-s < U(s)$, where $U(4a) = 8a-1$, $U(4a+1) = 8a+1$, $U(4a+2) = 8a+2$, $U(4a+3) = 8a+3$. In particular, for stems $\le 14$ only $s \le 7$ matters, since $U(8) = 15$.
\item\label{X2} \emph{The chart.} In stems $t-s \le 15$ the nonzero classes are (filtration $s$ in parentheses):
stem $0$: $h_0^s$ ($s \ge 0$); stem $1$: $h_1$ (1); stem $2$: $h_1^2$ (2); stem $3$: $h_2$ (1), $h_0h_2$ (2), $h_0^2h_2 = h_1^3$ (3); stem $6$: $h_2^2$ (2); stem $7$: $h_0^kh_3$ ($k+1$), $0 \le k \le 3$; stem $8$: $h_1h_3$ (2), $c_0$ (3); stem $9$: $h_1^2h_3$ (3), $h_1c_0$ (4), $Ph_1$ (5); stem $10$: $h_1Ph_1$ (6); stem $11$: $Ph_2$ (5), $h_0Ph_2$ (6), $h_0^2Ph_2 = h_1^2Ph_1$ (7); stem $14$: $h_3^2$ (2), $h_0h_3^2$ (3), $d_0$ (4), $h_0d_0$ (5), $h_0^2d_0$ (6); stem $15$: $h_0^kh_4$ ($k+1$), $0 \le k \le 7$, and $h_1d_0$ (5). Stems $4$, $5$, $12$, $13$ are empty. Each listed class spans a copy of $\F$.
\item\label{X3} \emph{Products used:} $h_0^2h_3^2 = 0$, and the nonvanishing of the $h_0$-multiples listed in \ref{X2}. The products $h_0h_1$, $h_0^4h_3$, $h_0c_0$, $h_0Ph_1$ and $h_0^3Ph_2$ vanish by \ref{X2}, because $\Ext$ is zero in their bidegrees.
\end{enumerate}
\begin{re}[Computing $\Ext$ constructively]\label{re:extcomp}
Apart from the vanishing line, \ref{X1}--\ref{X3} concern finitely many bidegrees (internal degrees up to about $22$), and in each internal degree the computation is finite linear algebra over $\F$  (\cref{lem:minres}). A computed resolution is also easy to verify: one checks $\partial\partial = 0$, exactness by comparing ranks, and $\partial(B_{s+1}) \subseteq \Abar B_s$, degree by degree. Thus, a HoTT development could take the resolution from a computer algebra system and check it with a small program. The vanishing line \ref{X1} is a statement about all $s$. Adams's proof \cite{Adams66} is homological algebra over $\A$ and its finite subalgebras, and we expect it to be constructive, but we have not checked this.
\end{re}

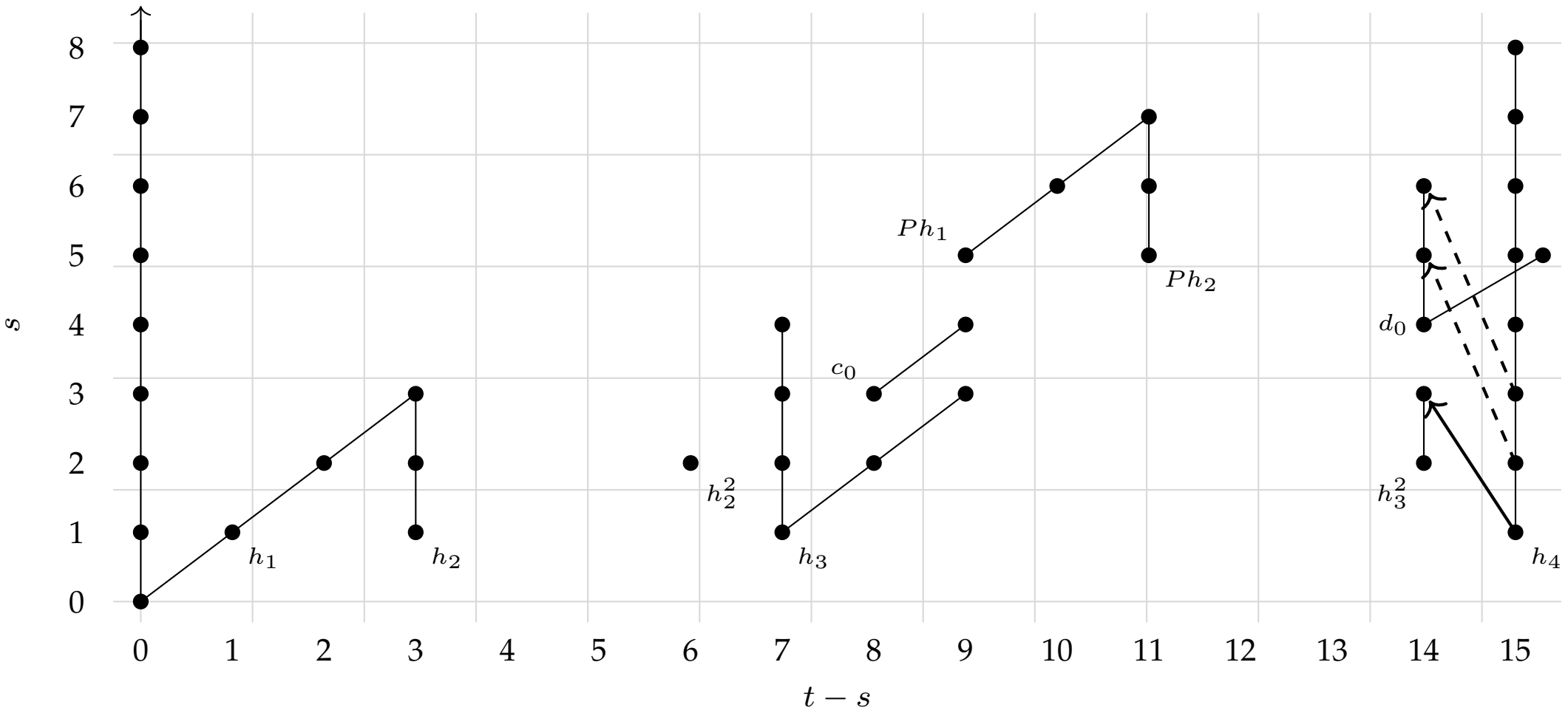
\begin{figure}[!htbp]
\centering
\begin{tikzpicture}[x=0.82cm,y=0.62cm]
  \foreach \n in {0,...,15} { \node[font=\scriptsize] at (\n,-0.7) {\n}; }
  \foreach \s in {0,...,8} { \node[font=\scriptsize] at (-0.7,\s) {\s}; }
  \draw[gray!30] (-0.3,-0.3) grid (15.5,8.5);
  \node[font=\scriptsize] at (7.6,-1.4) {$t-s$};
  \node[font=\scriptsize,rotate=90] at (-1.4,4) {$s$};
  \draw (0,0) -- (0,8.4); \draw[->] (0,8) -- (0,8.6);
  \draw (3,1) -- (3,3);
  \draw (7,1) -- (7,4);
  \draw (11,5) -- (11,7);
  \draw (14,2) -- (14,3);
  \draw (14,4) -- (14,6);
  \draw (15,1) -- (15,8);
  \draw (0,0) -- (1,1) -- (2,2) -- (3,3);
  \draw (7,1) -- (8,2) -- (9,3);
  \draw (8,3) -- (9,4);
  \draw (9,5) -- (10,6) -- (11,7);
  \draw (14,4) -- (15.3,5);
  \foreach \s in {0,...,8} { \fill (0,\s) circle (2pt); }
  \foreach \p in {(1,1),(2,2),(3,1),(3,2),(3,3),(6,2),(7,1),(7,2),(7,3),(7,4),(8,2),(8,3),(9,3),(9,4),(9,5),(10,6),(11,5),(11,6),(11,7),(14,2),(14,3),(14,4),(14,5),(14,6),(15.3,5)} { \fill \p circle (2pt); }
  \foreach \s in {1,...,8} { \fill (15,\s) circle (2pt); }
  \node[font=\tiny,below right] at (1,1) {$h_1$};
  \node[font=\tiny,below right] at (3,1) {$h_2$};
  \node[font=\tiny,below right] at (6,2) {$h_2^2$};
  \node[font=\tiny,below right] at (7,1) {$h_3$};
  \node[font=\tiny,above left] at (8,3) {$c_0$};
  \node[font=\tiny,above left] at (9,5) {$Ph_1$};
  \node[font=\tiny,below right] at (11,5) {$Ph_2$};
  \node[font=\tiny,below left] at (14,2) {$h_3^2$};
  \node[font=\tiny,left] at (14,4) {$d_0$};
  \node[font=\tiny,below right] at (15,1) {$h_4$};
  \draw[->,thick] (15,1) -- (14.06,2.9);
  \draw[->,thick,dashed] (15,2) -- (14.06,4.9);
  \draw[->,thick,dashed] (15,3) -- (14.06,5.9);
\end{tikzpicture}
\caption{The Adams $E_2$-page for $p = 2$ in stems $0$--$15$ \cite{Bruner97,Rav}. Vertical lines: multiplication by $h_0$; diagonal lines: multiplication by $h_1$. Solid arrow: $d_2(h_4) = h_0h_3^2$ (\cref{prp:d2h4}). Dashed arrows: $d_3(h_0h_4) = h_0d_0$ and $d_3(h_0^2h_4) = h_0^2d_0$, which our methods do not give (\cref{re:expensive}). In stems $\le 13$, $E_2 = E_\infty$.}
\label{fig:chart}
\end{figure}

\subsection{The computation}

\begin{thm}\label{thm:stems}
For $1 \le n \le 13$, the quotient $\pist{n}/T_{\mathrm{odd}}$ by the odd torsion, i.e.\ the $2$-primary part of $\pist{n}$, is
\[
\begin{array}{c|ccccccccccccc}
n & 1 & 2 & 3 & 4 & 5 & 6 & 7 & 8 & 9 & 10 & 11 & 12 & 13\\ \hline
\pist{n}/T_{\mathrm{odd}} & \ZZ/2 & \ZZ/2 & \ZZ/8 & 0 & 0 & \ZZ/2 & \ZZ/16 & (\ZZ/2)^2 & (\ZZ/2)^3 & \ZZ/2 & \ZZ/8 & 0 & 0
\end{array}
\]
In stem $0$, $E_\infty^{s,s} = \F h_0^s$ for all $s$, consistent with $\pist{0} = \ZZ$ and $F^s = 2^s\ZZ$. Moreover, if $y_1 \in \pist{1}$ is detected by $h_1$ (e.g.\ the Hopf map, whose suspension generates $\pi_4(S^3) \cong \ZZ/2$ \cite{Bru,LM23}) and $\nu \in \pist{3}$ by $h_2$, then $y_1^3 \equiv 4\nu$ modulo odd torsion.
\end{thm}
\begin{proof}
\emph{Differentials.} For $r \ge 2$, $d_r$ lowers the stem by $1$ and raises $s$ by $r$. Going through \ref{X2}, every class in stems $\le 14$ has $d_r = 0$ for degree reasons (the target group vanishes), except for two cases:
\begin{itemize}
\item $d_r(h_1) \in E_r^{1+r,1+r}$, which could be $h_0^{r+1}$ (stem $0$). But $h_0^{r+1}$ detects $2^{r+1}$ (\cref{exa:stem0}). In particular, it is nonzero on $E_\infty$, and no differential can hit it. Hence $d_r(h_1) = 0$.
\item $d_2(h_1h_3)$, which could be $h_0^3h_3$. The class $h_3$ is a permanent cycle (its targets, in stem $6$ with $s \ge 3$, vanish) and is not hit, so by \cref{thm:convergence}(c) some $\sigma \in F^1$ is detected by $h_3$. By \cref{prp:cheap} and the commutativity of $\Ext$ (\cref{ss:cheap}), $h_1h_3 = \Phi_\sigma(h_1)$ and $d_2(h_1h_3) = \Phi_\sigma(d_2h_1) = 0$.
\end{itemize}
No class in stems $\le 13$ is hit: the sources would lie in stems $\le 14$, and classes in stem $14$ can only hit stem $13$, which is empty. Hence $E_\infty = E_2$ in stems $\le 13$.

\emph{Extensions.} Fix $n \ge 1$ and let $s_0$ be such that $E_\infty^{s,n+s} = 0$ for $s \ge s_0$ (by \ref{X1}). By \cref{thm:convergence}, $F^{s_0} = F^{s_0+1} = \cdots = \bigcap_s F^s = T_{\mathrm{odd}}$, so $\pist{n}/T_{\mathrm{odd}}$ has a finite filtration with graded pieces $E_\infty^{s,n+s}$, and has order $2^{\dim}$, where $\dim$ is the number of classes in stem~$n$. Multiplication by $2$ maps $F^s$ to $F^{s+1}$ and acts as $h_0$ on $E_\infty$ (\cref{prp:cheap}, \cref{exa:cheap}(a)).
\begin{itemize}
\item Stems $1, 2, 6, 10$: one class, so $\ZZ/2$. Stems $4, 5, 12, 13$: none, so $0$.
\item Stems $3, 7, 11$: a generator $\nu$ (resp.\ $\sigma$, $\zeta$) detected by the bottom class $x$ has $2^k\nu$ detected by $h_0^kx \neq 0$ for all $k$ below the length of the $h_0$-tower. Hence its order mod $T_{\mathrm{odd}}$ is at least the order of $\pist{n}/T_{\mathrm{odd}}$, which is therefore cyclic: $\ZZ/8$, $\ZZ/16$, $\ZZ/8$.
\item Stem $8$: $F^2 = \pist{8}$ and $F^4 = T_{\mathrm{odd}}$. For $x \in F^2$, $2x \in F^3$ has class $h_0\cdot[x] = 0$ (as $h_0h_1h_3 = 0$), so $2x \in F^4 = T_{\mathrm{odd}}$. Thus $\pist{8}/T_{\mathrm{odd}}$ has exponent~$2$, hence is $(\ZZ/2)^2$.
\item Stem $9$: here $h_0$ kills all three classes, but a priori $2x$ could be detected in a higher filtration (a ``hidden extension''). Choose $y_1, y_2, \varepsilon$ detected by $h_1, h_1^2, c_0$ (they exist by convergence) and $\mu$ by $Ph_1$. By \cref{prp:cheap} and the commutativity of $\Ext$ (\cref{ss:cheap}), $\sigma \circ y_2$ is detected by $h_1^2h_3$ and $\varepsilon \circ y_1$ by $h_1c_0$, so these together with $\mu$ generate $\pist{9}/T_{\mathrm{odd}}$. Composition is bilinear in the stable range, and $2y_1, 2y_2 \in T_{\mathrm{odd}}$ (stems $1$, $2$), so $2(\sigma y_2) = \sigma(2y_2) \in T_{\mathrm{odd}}$ and $2(\varepsilon y_1) \in T_{\mathrm{odd}}$. Also $2\mu \in F^6 = T_{\mathrm{odd}}$. It follows that $\pist{9}/T_{\mathrm{odd}}$ is generated by three elements of order $\le 2$, and has order $8$: it is $(\ZZ/2)^3$.
\end{itemize}
Finally, $y_1^3$ is detected by $h_1^3$ (\cref{prp:cheap} twice) and $4\nu$ by $h_0^2h_2 = h_1^3$, both in $F^3$, and $F^4 = T_{\mathrm{odd}}$ in stem~$3$.
\end{proof}

\begin{prp}\label{prp:d2h4}
$d_2(h_4) = h_0h_3^2$.
\end{prp}
\begin{proof}
Let $\sigma \in F^1$ be detected by $h_3$, as above. The class $h_3^2$ is a permanent cycle (stem $13$ is empty) and is not hit (a source would lie in stem $15$ with $s \le 0$). By \cref{re:Nindep}(a) the suspensions of $\sigma$ are detected by $h_3$ in every dimension, so by \cref{prp:cheap}, $\sigma^2 :\equiv \sigma\circ\sigma \in F^2$ is detected by $h_3^2$, and $2\sigma^2 \in F^3$ has class $h_0h_3^2$ in $E_\infty^{3,17}$. By \cref{lem:gradedcomm}, $2\sigma^2 = 0$. Therefore $h_0h_3^2$ must vanish in $E_\infty$. It supports no differential (stem $13$ is empty), so it is hit, by some $d_r$ from stem $15$ in filtration $3 - r \le 1$. The only class there is $h_4$, with $r = 2$.
\end{proof}

\begin{re}[Stem $14$]\label{re:expensive}
In stem $14$, after \cref{prp:d2h4}, the classes $h_3^2$, $d_0$, $h_0d_0$, $h_0^2d_0$ are permanent cycles. The classes $h_0d_0$ and $h_0^2d_0$ can only be hit from $h_0h_4$ and $h_0^2h_4$; on these $d_2$ vanishes by $h_0$-linearity, as $h_0^2h_3^2 = 0$. In fact $d_3(h_0h_4) = h_0d_0$ and $d_3(h_0^2h_4) = h_0^2d_0$, since the $2$-primary part of $\pist{14}$ is $(\ZZ/2)^2$. Our methods do not give these two differentials. Classically, they are proved with $K$-theory, with Toda brackets, or with Steenrod operations on $\Ext$ (\cref{s:future}), and none of this has been developed in HoTT so far.
\end{re}

\section{Future work}\label{s:future}

Throughout this paper, we have worked at the prime~$2$. To get a complete calculation of many homotopy groups, an analog of our work for the case of odd primes is needed.

What happens when we take cohomology with coefficients in some~$\Fp$ for $p$ odd? Write $K_n$ for $K_n(\ZZ/p)$. In place of the Steenrod squares, we have the Bockstein homomorphism $\beta : H^n(X) \to H^{n+1}(X)$ and the \emph{reduced powers}
\[
\Pp{s} : H^n(X) \to H^{n+2s(p-1)}(X), \qquad s \ge 0,
\]
which satisfy $\Pp{s}x = x^p$ for $|x| = 2s$ \cite{SE}, \cite[\S 4.L]{Hatcher}. What we have shown in \cref{s:conv,s:squares} about the Serre spectral sequence should carry over, up to signs and units of~$\Fp$.

\begin{figure}[!tb]
\centering
\begin{tikzpicture}[x=1.6cm, y=0.8cm, >=stealth, every node/.style={font=\small}]
  \foreach \p/\h in {1/7,2/6,5/3,6/2} {\foreach \q in {1,...,\h} {\fill[pattern=north east lines, pattern color=gray!80] (\p,\q-1) rectangle ++(1,1);}}
  \foreach \p in {0,3,4} {\fill[pattern=north east lines, pattern color=gray!80] (\p,1) rectangle ++(1,1);}
  \foreach \p/\h in {0/7,1/7,2/6,3/5,4/4,5/3,6/2,7/1} {\foreach \q in {1,...,\h} {\draw[gray!60, very thin] (\p,\q-1) rectangle ++(1,1);}}
  \draw[thick] (0,0) -- (8,0);
  \draw[thick] (0,0) -- (0,7);
  \foreach \p in {0,...,7} {\node[below] at (\p+0.5,0) {\scriptsize \p};}
  \foreach \q in {0,...,6} {\node[left] at (0,\q+0.5) {\scriptsize \q};}
  \node at (0.5,0.5) {$1$};
  \node (x) at (0.5,2.5) {$x$};
  \node (bx) at (0.5,3.5) {$\beta x$};
  \node at (0.5,4.5) {$x^2$};
  \node at (0.5,5.5) {$x\,\beta x$};
  \node (x3) at (0.5,6.5) {$x^3$};
  \node (y) at (3.5,0.5) {$y$};
  \node at (3.5,2.5) {$x\,y$};
  \node at (3.5,3.5) {$\beta x\,y$};
  \node (xxy) at (3.5,4.5) {$x^2y$};
  \node (by) at (4.5,0.5) {$\beta y$};
  \node at (4.5,2.5) {$x\,\beta y$};
  \node (bxby) at (4.5,3.5) {$\beta x\,\beta y$};
  \node (Py) at (7.5,0.5) {\footnotesize $\Pp{1}y,\;y\,\beta y$};
  \draw[->, thick, densely dashed] (x3) -- node[pos=0.47, fill=white, inner sep=1pt] {\scriptsize $d_2 = 0$} (xxy);
  \draw[->, thick] (x3.east) to[out=5, in=95] node[pos=0.62, fill=white, inner sep=1.5pt] {\scriptsize $d_3 = {?}$} (bxby.north);
  \draw[->, thick] (x3.south east) .. controls (1.2,3.4) and (1.7,1.5) .. (3.4,1.5) .. controls (5.4,1.5) and (6.7,1.55) .. node[pos=0.4, fill=white, inner sep=1pt] {\scriptsize $d_6$} (7.45,0.95);
\end{tikzpicture}
\caption{The first seven rows of the spectral sequence of the path fibration of $K_3$ for $p = 3$, in total degrees $\le 7$. Here $x = e_2$ and $y = e_3$, and the hatched cells are zero. We want to define $\Pp{1}y$ by $d_6(x^3) = [\Pp{1}y]$. The Leibniz rule gives $d_2(x^3) = 3x^2y = 0$, but it does not tell us whether $d_3(x^3) = 0$. Moreover, $d_6(x^3)$ determines $\Pp{1}y$ only up to multiples of~$y\,\beta y$.}
\label{fig:oddshape}
\end{figure}
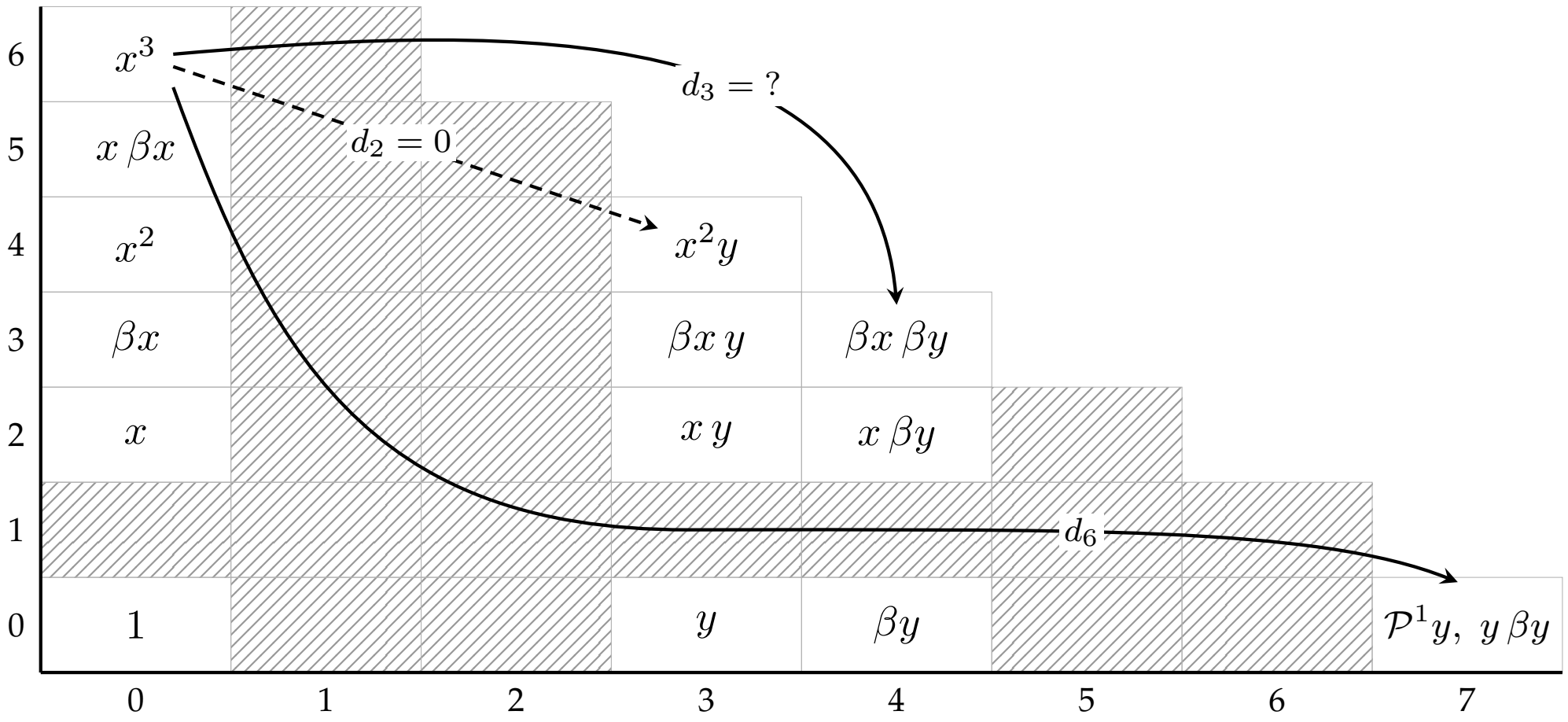

\paragraph{What fails.}
The construction by transgression does not carry over. As in \cref{de:sq}, we would put $\Pp{s}e_{2s} :\equiv e_{2s}^p$, and define $\Pp{s}e_n$ for $n > 2s$ as the transgression of~$\Pp{s}e_{n-1}$. Let us look at the first step. Put $x :\equiv e_{2s}$ and $y :\equiv e_{2s+1}$. We need to know that $x^p$ is transgressive in the path fibration of~$K_{2s+1}$. By the Leibniz rule, $d_{2s}(x^p) = p\,x^{p-1}y = 0$. For $p = 2$ this was enough, because all other differentials before the transgression vanish for dimension reasons (\cref{fig:shape}). For odd~$p$ there are other differentials that may be nonzero on~$x^p$ (\cref{fig:oddshape}), and the Leibniz rule says nothing about them, because $x$ itself does not survive to the later pages. In the example of \cref{fig:oddshape} one can compute them by hand, but we do not know a general argument. The same problem appears in the following steps, until $\Pp{s}e_{n-1}$ lies in the stable range.

That $x^p$ is transgressive is a part of Kudo's transgression theorem \cite{Kudo56}, \cite[Ch.~6]{McC}. Classically, this theorem is deduced from the properties of the reduced powers. Thus, we cannot use it to construct them.

\paragraph{How it can be fixed.}
We believe that for odd~$p$ the reduced powers should be constructed first, by Steenrod's method \cite{SE}. The idea is that a cup product of $p$ factors is invariant under cyclic permutations. In HoTT, this should give us a cup product whose factors are indexed by a $\ZZ/p$-torsor~$T$, i.e.\ a map $(T \to K_n) \to K_{pn}$, which is the usual product of $p$ factors if $T = \ZZ/p$. If we restrict it to the constant maps $T \to K_n$ and let $T$ vary, then we get a map
\[
B\ZZ/p \times K_n \longrightarrow K_{pn}
\]
that extends the $p$th power map $K_n \to K_{pn}$. The type $B\ZZ/p$ of $\ZZ/p$-torsors is a~$K_1$, and the Serre spectral sequence of $K_1(\ZZ) \to K_1(\ZZ/p) \to K_2(\ZZ)$ shows that $H^i(B\ZZ/p)$ is one-dimensional for every $i \ge 0$. By the K\"unneth theorem, the above map gives us a class in $H^{pn-i}(K_n)$ for every~$i$. Classically, the nonzero ones among these classes are $\Pp{s}e_n$ and~$\beta\Pp{s}e_n$, up to units.

For $p = 2$ this is the construction of \cite{BruSq,LjuWar}. There, the $\ZZ/2$-torsors are the two-element types, and the product comes from the \emph{unordered join} of two types. What is missing for odd~$p$, as far as we know, is a similar join of $p$ types that is invariant under cyclic permutations. This problem is also mentioned in \cite[\S VII]{LjuWar}.

Once we have the reduced powers and know that they are stable, it follows from \cref{prp:transgression} that $x^p$ is transgressive, because stable operations commute with $\delta$ and~$\pr^*$. To compute $H^\bullet(K_n)$ as in \cref{s:serre}, one also needs the second part of Kudo's theorem, which describes the differential on $x^{p-1}y$. We expect that this will need an argument of its own.

\paragraph{The Adams spectral sequence.}
From Part~\ref{part:steenrod}, the construction of the Adams spectral sequence only uses the algebra~$\A$ and \cref{cor:GEM}. Given their analogs, we expect it to carry over to odd primes. The computation of the stable stems, however, would stop earlier than in \cref{s:stems}. For $p = 3$ there is a nonzero differential already in stem~$11$ \cite[Thm.~1.2.14]{Rav}, and our argument for $d_2(h_4)$ does not apply to it. In \cref{prp:d2h4} we used that $2\sigma^2 = 0$, which holds because one can swap the two factors of $\sigma \wedge \sigma$. For $p = 3$, we expect that the cyclic symmetry of a smash product of three factors plays the same role, i.e.\ that products indexed by $\ZZ/p$-torsors will be useful here as well. (The classical proofs use secondary operations \cite{Liu62,SY61} or $K$-theory \cite{AA66}.)
\paragraph{Beyond products.}
At the prime~$2$, our computation ends in stem~$13$, because the next differentials do not follow from the multiplicative structure (\cref{re:expensive}). To get further, one could try to develop two classical tools in HoTT.

The first tool is the \emph{Toda bracket} \cite{Toda62}. Suppose that we have pointed maps $\gamma$, $\beta$, $\alpha$ and pointed null-homotopies $G$ of $\beta \circ \gamma$ and $H$ of~$\alpha \circ \beta$:
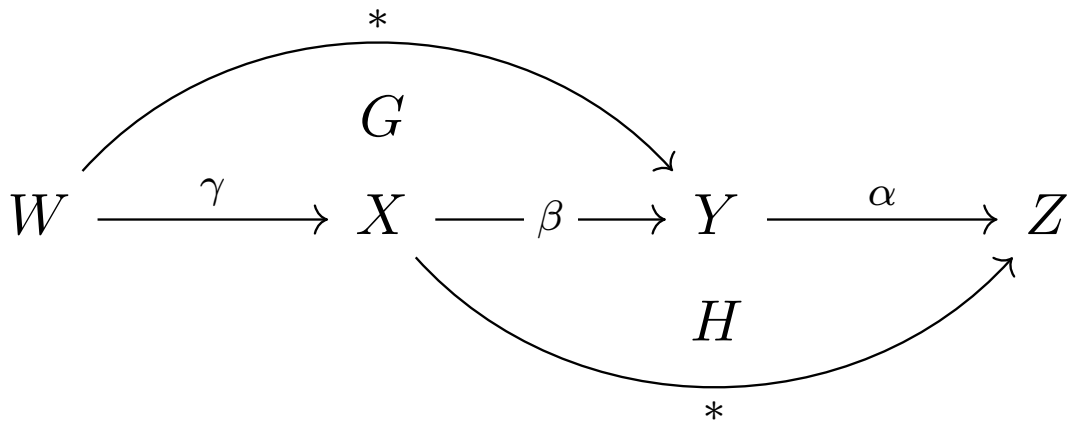
\[
\begin{tikzcd}[column sep=4em, ampersand replacement=\&]
W \arrow[r, "\gamma"] \arrow[rr, bend left=48, "\ast"] \arrow[rr, phantom, bend left=27, "G" description] \& X \arrow[r, "\beta" description] \arrow[rr, bend right=48, "\ast"'] \arrow[rr, phantom, bend right=27, "H" description] \& Y \arrow[r, "\alpha"] \& Z
\end{tikzcd}
\]
For every $w : W$, they give us two paths from $\alpha(\beta(\gamma(w)))$ to the basepoint of~$Z$, which together form a loop. In this way we get a map $W \pto \Omega Z$. The set of the classes of these maps, for all choices of $G$ and~$H$, is called the Toda bracket of $\alpha$, $\beta$ and~$\gamma$, and denoted by $\langle \alpha, \beta, \gamma\rangle$. This definition makes sense in HoTT as it stands. The corresponding operation on $\Ext$, with chain homotopies in place of null-homotopies, is called the \emph{Massey product}. For example, the class $c_0$ of \cref{fig:chart} is the Massey product $\langle h_1, h_0, h_2^2\rangle$ \cite[\S 3.4]{Rav}, and it detects an element of the Toda bracket $\langle y_1, 2, \nu^2\rangle$ \cite[p.~189]{Toda62}, where $y_1$ and~$\nu$ are as in \cref{thm:stems}. In general, the relation between the two is described by Moss's theorem \cite{Moss}. We expect that this theorem can be proved with the tower of maps $M_\bullet$ of \cref{ss:fullpairing}. The idea is to represent $\alpha$, $\beta$ and~$\gamma$ by maps of towers, and to compare the two kinds of homotopies. A homotopy between two maps of towers is a path in one of the types~$M_s$. A chain homotopy between two maps of resolutions is an element of the first page of the spectral sequence of~$M_\bullet$, because this page is the $\Hom$ complex of the resolutions (\cref{prp:Mpage}(a)). Thus, both of them can be described in terms of~$M_\bullet$.

The second tool is given by the Steenrod operations on $\Ext$ and Bruner's formulas for the differentials on them \cite[Ch.~VI]{BMMS}. Both $d_2(h_4) = h_0h_3^2$ and the above differential for $p = 3$ are special cases of these formulas. To prove them, one has to use the symmetry of the $p$-fold smash product $S^N \wedge \cdots \wedge S^N$, i.e.\ to work with its quotient by the action of $\ZZ/p$, up to homotopy, and with towers that respect this action. This leads again to products indexed by $\ZZ/p$-torsors. For $p = 2$, the unordered joins of \cite{LjuWar} may help here.

\appendix
\crefalias{section}{appendix}
\crefalias{subsection}{subappendix}
\phantomsection\label{part:appendix}
\part*{Appendix}
\addcontentsline{toc}{part}{Appendix}

\section{Finitely presented abelian groups}\label{s:fp}

An abelian group $G$ is said to be \emph{finitely presented} if there merely is an exact sequence $\ZZ^m \xrightarrow{M} \ZZ^n \to G \to 0$, with $M$ an integer matrix.

\begin{lem}\label{lem:fp}
\begin{enumerate}[label=(\alph*)]
\item (Smith normal form.) Every integer matrix $M$ can be written as $M = PDQ$ with $P$ and $Q$ invertible integer matrices and $D$ diagonal, with diagonal entries $d_1 \mid d_2 \mid \cdots$. Hence every finitely presented $G$ is merely isomorphic to $\ZZ^r \oplus \ZZ/d_1 \oplus \cdots \oplus \ZZ/d_k$ with all $d_i \ge 2$.
\item Finitely presented abelian groups are closed under kernels, cokernels and extensions.
\item If $G$ is finitely presented, then $\bigcap_k 2^kG$ is the subgroup of elements of finite odd order.
\end{enumerate}
\end{lem}
\begin{proof}
(a) Row and column operations, using division with remainder in $\ZZ$, which has decidable equality; see \cite[Ch.~V, Thm.~1.2]{MRR}.

(b) This is well known for modules over any coherent ring, i.e.\ any ring over which the kernel of every matrix is finitely generated; see \cite[Ch.~IV, Props.~4.2 and~4.4]{LQ} for a constructive proof. The ring $\ZZ$ is coherent by~(a), because $\ker(PDQ) = Q\inv(\ker D)$.

(c) By~(a), it suffices to check this for $\ZZ$ and for $\ZZ/d$. In $\ZZ$ both sides are~$0$. For $\ZZ/d$, write $d = 2^ad'$ with $d'$ odd. Then both sides are equal to $2^a(\ZZ/d)$.
\end{proof}

These facts are used in \cref{part:adams}. Part (b) shows that the homotopy groups of the stages of an Adams tower are finitely presented (\cref{prp:stageshtpy}). In the convergence theorem (\cref{thm:convergence}), part (c) identifies the elements of $\pist{n}$ that are divisible by every power of~$2$ with the elements of odd order.

\section{The Serre spectral sequence: naturality and edge maps}\label{s:natproofs}

This section contains the proofs for \cref{ss:maps,ss:edge}. For these proofs we need the details of the tower that we have drawn in \cref{ss:ss}. We follow \cite[\S\S 3.2 and~4]{Mult}, and we use the following notation:
\begin{itemize}
    \item $Y_x \equiv (F_x \to K_N)$, pointed by the constant map~$0_x$. Here $N$ is a fixed even integer, larger than all degrees under consideration.
    \item $Y^t_x$ is the $(t-1)$-connected cover of~$Y_x$ (\cref{de:cover}). Its elements are the pairs $(g,\gamma)$ with $g : Y_x$ and $\gamma : \cls{g}_{t-1} = \cls{0_x}_{t-1}$.
    \item $T^t_x : Y^{t+1}_x \to Y^t_x$ is the map $(g,\gamma) \mapsto (g,\ap_\pi(\gamma))$, where $\pi : \trunc{t}{Y_x} \to \trunc{t-1}{Y_x}$ is the projection.
    \item $Y^t \equiv \depfun{x:X}{Y^t_x}$ and $T^t \equiv \depfun{x:X}{T^t_x}$ are the stages and the structure maps of the tower whose spectral sequence is the Serre spectral sequence of~$F$.
    \item $E_1^{p,q} \equiv \pi_{\nu-1}(\Fib T^t)$ with $t \equiv N-q$ and $\nu \equiv N-p-q$, for $p+q \le N-1$. This is $E_1^{-p,N-q}$ in the indexing of \cite[\S 3.2]{Mult}. The maps $k$, $i$, $j$ and the subgroups $B_r \subseteq Z_r \subseteq E_1$ are those of \cref{ss:towerss}.
    \item $\pcol : H^q(F_{x_0}) \cong E_1^{0,q}$ and $\prow : H^p(X) \cong E_1^{p,0}$ are the identifications of the column $p = 0$ and of the row $q = 0$; we define them at the end of \cref{ss:psi}.
    \item In the situation of \cref{lem:mapss}, $\Phi_{x'} : Y_{u(x')} \to Y'_{x'}$ is precomposition with~$\varphi_{x'}$, and the objects that belong to $F'$ have a prime.
\end{itemize}
The choice of~$N$ does not matter: by the proof of \cite[Thm.~4.7]{Mult}, in any bounded range of bidegrees, the spectral sequence for any sufficiently large even~$N$ is identified with the one of \cite[Thm.~4.7]{Mult}, compatibly with the differentials and, up to signs, with the isomorphisms $\psi$ below. Statements of the form ``this element lies in $Z_r$, and $d_r$ sends its class to that class'' are invariant under such identifications, so it suffices to prove them for one fixed~$N$.

\subsection{\texorpdfstring{The identification of $E_1$}{The identification of E1}}\label{ss:psi}

Let $p, q \geq 0$ with $p+q \leq N-1$ and $q \leq N-2$. Put $t :\equiv N-q \geq 2$, $\nu :\equiv N-p-q \geq 1$ (so $\nu-1 = t-1-p$), and $A_x :\equiv \pi_t(Y_x)$. The isomorphism
\[
    \psi : H^p(X; \lambda x. H^q(F_x)) \equiv \trunc{0}{\depfun{x:X}{K_p(H^q(F_x))}} \xrightarrow{\ \sim\ } E_1^{p,q}
\]
of \cite[\S 4]{Mult} (composed with the identification \cite[Rem.~2.36]{Mult} of its target with our $E_1^{p,q}$) is the inverse of the composite of the following isomorphisms:
\begin{enumerate}
    \item[(S1)] $\Fib(T^t) \simeq \depfun{x:X}{\Fib(T^t_x)}$, $(y, \beta) \mapsto \lambda x.\, (y(x), \operatorname{happly}(\beta)(x))$;
    \item[(S2)] $\depfun{x}{f_x} : \depfun{x}{\Fib(T^t_x)} \simeq \depfun{x}{K_{t-1}(A_x)}$, where $f_x :\equiv f_t^{Y_x}$ is the pointed equivalence of \cite[\S 4]{Mult}. The type $\Fib(T^t_x)$ is $(t-2)$-connected and $(t-1)$-truncated, and $f_x$ is the unique pointed map (\cref{lem:W}) whose effect on $\pi_{t-1}$ is
    \[
        \pi_{t-1}\Fib(T^t_x) \xrightarrow{\ \delta_x\inv\ } \pi_t(Y^t_x) \xrightarrow{\ \mathrm{pr}_x\ } \pi_t(Y_x) = A_x \cong \pi_{t-1} K_{t-1}(A_x).
    \]
    Here $\delta_x$ is the boundary map of the fiber sequence $\Fib(T^t_x) \to Y^{t+1}_x \to Y^t_x$, an isomorphism because $Y^{t+1}_x$ is $t$-connected, and $\mathrm{pr}_x$ is induced by the projection $Y^t_x \to Y_x$, an isomorphism on $\pi_t$;
    \item[(S3)] $\pi_{\nu-1}\big(\depfun{x}{K_{t-1}(A_x)}\big) \cong \trunc{0}{\depfun{x}{\Omega^{\nu-1}K_{t-1}(A_x)}}$, by iterated $\operatorname{happly}$;
    \item[(S4)] $\Omega^{\nu-1}K_{t-1}(A_x) \simeq K_p(A_x)$, the composite of the maps $\Omega^{j}\sigma\inv$ (recall $\nu-1 = t-1-p$);
    \item[(S5)] $K_p(c_x) : K_p(A_x) \simeq K_p(H^q(F_x))$, where $c_x : A_x \equiv \pi_t(F_x \to K_N) \cong H^{N-t}(F_x) \equiv H^q(F_x)$ sends $\cls{\ell}$ to $\cls{\sigma^{(t)} \circ \operatorname{happly}^t(\ell)}$; here $\operatorname{happly}^t : \Omega^t(F_x \to K_N) \simeq (F_x \to \Omega^t K_N)$, and $\sigma^{(t)} : \Omega^t K_N \simeq K_{N-t}$ is the iterated $\sigma\inv$.
\end{enumerate}

We can now define $\pcol$ and $\prow$. Let $(X,x_0)$ be pointed and $1$-connected. Then $x_0 : \sgtn \to X$ is $0$-connected \cite[Lemma~7.5.11]{UF}, and $\lambda x.\,H^q(F_x)$ is a family of sets. Thus, the evaluation $\ev : H^0(X; \lambda x.\,H^q(F_x)) \equiv \depfun{x}{H^q(F_x)} \to H^q(F_{x_0})$ at~$x_0$ is a bijection \cite[Lemma~7.5.7]{UF}, and we put
\[
    \pcol :\equiv \psi \circ \ev\inv : H^q(F_{x_0}) \xrightarrow{\ \sim\ } E_1^{0,q}(X,F).
\]
If all the fibers $F_x$ are connected, then $\gamma_x : \F \to H^0(F_x) \equiv (F_x \to \F)$, $a \mapsto \lambda v.\,a$, is an isomorphism \cite[Cor.~7.5.9]{UF}, and we put
\[
    \prow : H^p(X) \xrightarrow{\ \sim\ } E_1^{p,0}(X,F), \qquad \prow(\cls{g}) :\equiv \psi\cls{\lambda x.\, K_p(\gamma_x)(g(x))}.
\]

\subsection{Naturality}\label{ss:natproofs}

\lemMapss*
\begin{proof}
    \emph{The map of towers.} We have $\Phi_{x'}(0_{u(x')}) \equiv 0_{u(x')} \circ \varphi_{x'} \equiv 0'_{x'}$ judgmentally. In general, a pointed map $h : A \to A'$ with $h(\ast) \equiv \ast$ induces maps of connected covers
    \[
        h^t : A^t \to A'^t, \qquad h^t(a, \gamma) :\equiv \big(h(a),\ \ap_{\trunc{t-1}{h}}(\gamma)\big),
    \]
    where $\trunc{t-1}{h} : \trunc{t-1}{A} \to \trunc{t-1}{A'}$ is the induced map, so that $\trunc{t-1}{h}(\cls{a}) \equiv \cls{h(a)}$; the map $h^t$ is pointed by $\refl$. The two composites $A^{t+1} \to A'^t$ send $(a, \gamma)$ to $\big(h(a), \ap_{\trunc{t-1}{h}}(\ap_\pi(\gamma))\big)$ and to $\big(h(a), \ap_{\pi'}(\ap_{\trunc{t}{h}}(\gamma))\big)$, respectively. These are identified via the naturality homotopy $\trunc{t-1}{h} \circ \pi = \pi' \circ \trunc{t}{h}$, which holds by truncation induction and is $\refl$ on elements $\cls{a}$. At the basepoint we have $\gamma \equiv \refl$, so this is a pointed homotopy. We apply this to $h \equiv \Phi_{x'}$ and get maps $\Phi^t_{x'} : Y^t_{u(x')} \to Y'^t_{x'}$ that are compatible with the structure maps. Thus, the maps
    \[
        \Phi^t : Y^t \to Y'^t, \qquad \Phi^t(s) :\equiv \lambda x'.\, \Phi^t_{x'}\big(s(u(x'))\big),
    \]
    form a map of towers $\Phi^\bullet$, with commutativity witnesses defined pointwise.

    \emph{The maps $E_r(u,\varphi)$.} Every map of towers induces a map of spectral sequences (\cref{ss:towerss}, \cite[Prop.~3.35]{Mult}). We recall how, because we need the maps in the proof of \cref{lem:natpsi}. Let $\mathrm{comm}$ be the pointed homotopy $\Phi^t \circ T^t = T'^t \circ \Phi^{t+1}$ from the first step, and let
    \[
        \Fib(\Phi) : \Fib(T^t) \to \Fib(T'^t), \qquad (y, \beta) \mapsto \big(\Phi^{t+1}(y),\ \mathrm{comm}(y)\inv \cdot \ap_{\Phi^t}(\beta)\big)
    \]
    be the induced map of fibers (recall that $\Phi^t$ is pointed by $\refl$). Together with $\Phi^{t+1}$ and $\Phi^t$ it is a map of fiber sequences, so the maps it induces on homotopy groups commute with the maps $k$, $i$ and $j$ of the exact couple (see \cite[Prop.~2.41]{Mult}, \cite[Rems.~2.36 and~2.39]{Mult}). Put $E_1(u,\varphi) :\equiv \Fib(\Phi)_*$. If $k(x)$ is the image of $y \in \pi_n(Y^{t+r})$, then $k(\Fib(\Phi)_*x)$ is the image of $\Phi^{t+r}_*y$. This shows that $E_1(u,\varphi)$ maps $Z_r$ into $Z'_r$, and
    \[
        E_r(u,\varphi)\big(d_r[x]\big) = [\Fib(\Phi)_*\, j(y)] = [j(\Phi^{t+r}_*y)] = d_r\big(E_r(u,\varphi)[x]\big).
    \]
    Similarly, $\Phi^t_*$ maps the kernel of $\pi_{n+1}(Y^t) \to \pi_{n+1}(Y^{t-r+1})$ into the kernel of $\pi_{n+1}(Y'^t) \to \pi_{n+1}(Y'^{t-r+1})$, so $E_1(u,\varphi)$ maps $B_r$ into $B'_r$. This proves~(2) and~(3). Part~(1) is \cref{lem:natpsi} below.
\end{proof}

\begin{lem}[Naturality of $\psi$]\label{lem:natpsi}
    In the situation of Lemma~\ref{lem:mapss}, let $p, q \geq 0$ with $p+q \leq N-1$ and $q \leq N-2$. Then the square
    \[\begin{tikzcd}
        H^p(X; \lambda x. H^q(F_x)) \arrow[r, "{(u,\varphi)^*}"] \arrow[d, "\psi"'] & H^p(X'; \lambda x'. H^q(F'_{x'})) \arrow[d, "\psi'"] \\
        E_1^{p,q}(X,F) \arrow[r, "{{E_1(u,\varphi)}}"] & E_1^{p,q}(X',F')
    \end{tikzcd}\]
    commutes, where $(u,\varphi)^*\cls{s} :\equiv \cls{\lambda x'.\, K_p(\varphi^*_{x'})(s(u(x')))}$ and $\varphi^*_{x'} : H^q(F_{u(x')}) \to H^q(F'_{x'})$ is $\cls{c} \mapsto \cls{c \circ \varphi_{x'}}$.
\end{lem}
\begin{proof}
    Let $t$, $\nu$, $A_x$ be as in (S1)--(S5), and let $A'_{x'} :\equiv \pi_t(Y'_{x'})$ and $\alpha_{x'} :\equiv (\Phi_{x'})_* : A_{u(x')} \to A'_{x'}$. Let $\mathrm{comm}$ and $\Fib(\Phi)$ be as in the proof of \cref{lem:mapss}, so that $E_1(u,\varphi) = \Fib(\Phi)_*$. All objects in the square are sets, so its commutativity is a proposition. We show that the five isomorphisms (S1)--(S5) for $(X,F)$ and for $(X',F')$ form five commutative squares, whose vertical maps are induced by $\Phi$ in the evident way, starting with $\Fib(\Phi)_*$.

    \emph{Square (S1).} By definition,
    \[
        \Phi^{t+1}(y) \equiv \lambda x'.\, \Phi^{t+1}_{x'}(y(u(x'))) \qquad\text{and}\qquad \mathrm{comm}(y) = \funext\big(\lambda x'.\, \mathrm{comm}_{x'}(y(u(x')))\big).
    \]
    Moreover, by path induction on $\beta$,
    \[
        \operatorname{happly}(\ap_{\Phi^t}(\beta))(x') = \ap_{\Phi^t_{x'}}\big(\operatorname{happly}(\beta)(u(x'))\big),
    \]
    and $\operatorname{happly}$ preserves concatenation and inverses. Hence (S1) for $(X',F')$, applied to $\Fib(\Phi)(y,\beta)$, gives
    \[
        \lambda x'.\, \Fib(\Phi_{x'})\big(y(u(x')),\ \operatorname{happly}(\beta)(u(x'))\big),
    \]
    where $\Fib(\Phi_{x'}) : \Fib(T^t_{u(x')}) \to \Fib(T'^t_{x'})$ is the induced map of fibers. In other words, the square
    \[
    \begin{tikzcd}[column sep=3.2em, row sep=1.9em, ampersand replacement=\&]
        \Fib(T^t) \arrow[r, "\text{(S1)}", "\simeq"'] \arrow[d, "\Fib(\Phi)"'] \& \depfun{x}{\Fib(T^t_x)} \arrow[d, "\Phi^{\Fib}"] \\
        \Fib(T'^t) \arrow[r, "\text{(S1)}", "\simeq"'] \& \depfun{x'}{\Fib(T'^t_{x'})}
    \end{tikzcd}
    \qquad \Phi^{\Fib}(w) :\equiv \lambda x'.\, \Fib(\Phi_{x'})(w(u(x'))),
    \]
    commutes by a pointed homotopy. Applying $\pi_{\nu-1}$ gives square (S1).

    \emph{Square (S2).} This is the only step with content. Fix $x' : X'$ and consider the two pointed maps
    \[
        f'_{x'} \circ \Fib(\Phi_{x'}) \quad\text{and}\quad K_{t-1}(\alpha_{x'}) \circ f_{u(x')} \quad : \quad \Fib(T^t_{u(x')}) \pto K_{t-1}(A'_{x'}).
    \]
    Their source is $(t-2)$-connected and $(t-1)$-truncated, and $t-1 \geq 1$, so by \cref{lem:W}(1) it suffices to show that they induce the same homomorphism on $\pi_{t-1}$. By (S2), $(f_x)_* = \mathrm{pr}_x \circ \delta_x\inv$ (followed by $A_x \cong \pi_{t-1}K_{t-1}(A_x)$), and $K_{t-1}(\alpha_{x'})_* = \alpha_{x'}$. We have:
    \begin{itemize}
        \item $\Fib(\Phi_{x'})_* \circ \delta_{u(x')} = \delta'_{x'} \circ (\Phi^t_{x'})_*$, by naturality of the boundary map for the map of fiber sequences
        \[
            \big(\Fib(T^t_{u(x')}) \to Y^{t+1}_{u(x')} \to Y^t_{u(x')}\big) \longrightarrow \big(\Fib(T'^t_{x'}) \to Y'^{t+1}_{x'} \to Y'^t_{x'}\big)
        \]
        given by $\Phi^{t+1}_{x'}$ and $\Phi^t_{x'}$ (\cite[Prop.~2.41]{Mult}, translated via \cite[Rems.~2.36 and~2.39]{Mult});
        \item $\mathrm{pr}'_{x'} \circ (\Phi^t_{x'})_* = \alpha_{x'} \circ \mathrm{pr}_{u(x')}$, because the first component of $\Phi^t_{x'}$ is $\Phi_{x'}$, so $\Phi^t_{x'}$ lies over $\Phi_{x'}$.
    \end{itemize}
    Hence
    \begin{align*}
        \big(f'_{x'} \circ \Fib(\Phi_{x'})\big)_*
        &= \mathrm{pr}'_{x'} \circ \delta'^{-1}_{x'} \circ \Fib(\Phi_{x'})_*
        = \mathrm{pr}'_{x'} \circ (\Phi^t_{x'})_* \circ \delta_{u(x')}\inv\\
        &= \alpha_{x'} \circ \mathrm{pr}_{u(x')} \circ \delta_{u(x')}\inv
        = \big(K_{t-1}(\alpha_{x'}) \circ f_{u(x')}\big)_*.
    \end{align*}
    By \cref{lem:W}(1) the two pointed maps are therefore equal, and since the type of such equalities is a proposition, we obtain for every $x'$ an actual pointed homotopy $G_{x'}$, not merely an inhabitant of its truncation. Then
    \[
        \lambda w.\, \funext\big(\lambda x'.\, G_{x'}(w(u(x')))\big)
    \]
    is a pointed homotopy
    \[
        \Big(\depfun{x'}{f'_{x'}}\Big) \circ \Phi^{\Fib} = \Phi^K \circ \Big(\depfun{x}{f_x}\Big), \qquad\text{where } \Phi^K(w) :\equiv \lambda x'.\, K_{t-1}(\alpha_{x'})(w(u(x'))).
    \]
    Applying $\pi_{\nu-1}$ gives square (S2).

    \emph{Square (S3).} For any map of the form $G(w) :\equiv \lambda x'.\, g_{x'}(w(u(x')))$ with $g_{x'}$ pointed by $\refl$, and for $\beta$ in the $(\nu-1)$-fold loop space of the domain of~$G$, we have $\operatorname{happly}^{\nu-1}(\Omega^{\nu-1}G(\beta)) = \lambda x'.\, \Omega^{\nu-1}g_{x'}\big(\operatorname{happly}^{\nu-1}(\beta)(u(x'))\big)$. This follows by induction on $\nu-1$ from $\operatorname{happly}(\ap_G(\beta))(x') = \ap_{g_{x'}}\big(\operatorname{happly}(\beta)(u(x'))\big)$. Applied to $G \equiv \Phi^K$, this gives square (S3), with right vertical map $\cls{\omega} \mapsto \cls{\lambda x'.\, \Omega^{\nu-1}K_{t-1}(\alpha_{x'})(\omega(u(x')))}$.

    \emph{Square (S4).} By naturality of each $\sigma$ (\cref{lem:W}(2)) and functoriality of $\Omega^j$, the map $\Omega^{\nu-1}K_{t-1}(\alpha_{x'})$ followed by the composite in (S4) equals the composite in (S4) followed by $K_p(\alpha_{x'})$; this is an equality of pointed maps from $\Omega^{\nu-1}K_{t-1}(A_{u(x')})$ to $K_p(A'_{x'})$. Again these are pointwise equalities in sets (for $p \geq 1$ by \cref{lem:W}, and for $p = 0$ between functions into the set $A'_{x'}$), which assemble by function extensionality. This shows that square (S4) commutes, with right vertical map $\cls{s} \mapsto \cls{\lambda x'.\, K_p(\alpha_{x'})(s(u(x')))}$.

    \emph{Square (S5).} We claim $c_{x'} \circ \alpha_{x'} = \varphi^*_{x'} \circ c_{u(x')}$ as homomorphisms $A_{u(x')} \to H^q(F'_{x'})$. Since $\Phi_{x'}$ is precomposition with $\varphi_{x'}$, the argument of (S3) gives $\operatorname{happly}^t(\Omega^t \Phi_{x'}(\ell)) = \operatorname{happly}^t(\ell) \circ \varphi_{x'}$ for $\ell : \Omega^t Y_{u(x')}$. Hence
    \[
        c_{x'}(\alpha_{x'}\cls{\ell}) = \cls{\sigma^{(t)} \circ \operatorname{happly}^t(\ell) \circ \varphi_{x'}} = \varphi^*_{x'}\big(c_{u(x')}\cls{\ell}\big).
    \]
    By functoriality of $K_p$, $K_p(c_{x'}) \circ K_p(\alpha_{x'}) = K_p(\varphi^*_{x'}) \circ K_p(c_{u(x')})$. Hence square (S5) commutes, with right vertical map $(u,\varphi)^*$.
\end{proof}

\lemEnds*
\begin{proof}
    (1) Let $s :\equiv \ev\inv(c) : \depfun{x}{H^q(F_x)}$, the unique section with $s(x_0) = c$. By Lemma~\ref{lem:natpsi} with $p = 0$ (where $K_0(\varphi^*_{x'}) \equiv \varphi^*_{x'}$),
    \[
        E_1(u,\varphi)(\pcol(c)) = E_1(u,\varphi)(\psi(s)) = \psi'\big(\lambda x'.\, \varphi^*_{x'}(s(u(x')))\big) = \pcol\Big(\varphi^*_{x'_0}\big(s(u(x'_0))\big)\Big).
    \]
    By the dependent action of $s$ on the path $\ptd{u}\inv : x_0 = u(x'_0)$ \cite[Lemma~2.3.4]{UF}, $s(u(x'_0))$ is the transport of $s(x_0) = c$ along $\ptd{u}\inv$ in the family $\lambda x. \trunc{0}{F_x \to K_q}$. By path induction (cf.\ \cite[(2.9.4)]{UF}), transport along a path $\rho$ in this family is $\cls{\hat c} \mapsto \cls{\hat c \circ \trp{F}{\rho\inv}}$. With $\rho \equiv \ptd{u}\inv$ we get $s(u(x'_0)) = \cls{\hat c \circ \trp{F}{\ptd{u}}}$, and therefore $\varphi^*_{x'_0}(s(u(x'_0))) = \cls{\hat c \circ \trp{F}{\ptd{u}} \circ \varphi_{x'_0}}$.

    (2) For $z = \cls{g}$ we have $\prow(z) = \psi\cls{\lambda x.\, K_p(\gamma_x)(g(x))}$, so by Lemma~\ref{lem:natpsi} and functoriality of $K_p$,
    \[
        E_1(u,\varphi)(\prow(z)) = \psi'\cls{\lambda x'.\, K_p(\varphi^*_{x'} \circ \gamma_{u(x')})(g(u(x')))}.
    \]
    Precomposing a constant function with $\varphi_{x'}$ gives a constant function: $(\lambda v.\, a) \circ \varphi_{x'} \equiv \lambda v'.\, a$, so $\varphi^*_{x'} \circ \gamma_{u(x')} = \gamma'_{x'}$. Hence $E_1(u,\varphi)(\prow(z)) = \psi'\cls{\lambda x'.\, K_p(\gamma'_{x'})(g(u(x')))} = \prow\cls{g \circ u} = \prow(u^* z)$.
\end{proof}

\subsection{Edge maps}\label{ss:edgeproofs}

\lemConstcoeff*
\begin{proof}
The family of sets $\lambda b.\,H^q(F_b)$ over the $1$-connected $B$ is constant: transport along any path $b_0 = b$ gives an isomorphism $H^q(F_0) \cong H^q(F_b)$, independent of the path since any two such paths are merely equal and the type of isomorphisms between sets is a set. Thus, $E_1^{p,q} \cong H^p(B; V)$ with constant $V = H^q(F_0)$. By \cite[Thm.~4.7(3)]{Mult}, $\prow(b)\pcol(a)$ corresponds to the cup product of $b \in H^p(B;H^0(F)) = H^p(B)$ with the section $a$ of degree~$0$. The product with local coefficients \cite[\S 4]{Mult} is induced by the pairings $\mu^{p,0} : K_p(R) \times K_0(R) \to K_p(R)$ of the ring $R :\equiv H^\bullet(F_0)$, so this cup product is the image of $b$ under the map induced by $\mu^{p,0}(-,a)$. That map is $K_p$ of $x \mapsto xa$. For $p = 0$ this is the definition. For $p \ge 1$ both are pointed maps $K_p(R) \pto K_p(R)$, so by \cref{lem:W} they are determined by their effect on $\pi_p$; applying the compatibility of the cup product with $\sigma$ in the first variable \cite[Lemma~4.1]{Mult} $p$ times identifies the effect of $\mu^{p,0}(-,a)$ on $\pi_p(K_pR) \cong R$ with that of $\mu^{0,0}(-,a)$, which is multiplication by~$a$. Restricted along the unit $\F = H^0(F_0) \to R$, we get the map $H^p(B;\F) \to H^p(B;V)$ induced by $1 \mapsto a$. Choosing a basis $a_1, \ldots, a_d$ of $V$, we get $K_p(V) \simeq K_p^d$. Since $\trunc{0}{-}$ commutes with finite products, it follows that $H^p(B;V) \cong H^p(B)^d$ via these maps.
\end{proof}

\lemEdge*
\begin{proof}
\emph{Naturality on the abutment.} Let $(u,\varphi)$ be a map from a family $F'$ over $X'$ to $F$ over $X$, as in \cref{lem:mapss}, and let $\hat u : E' \to E$, $(x',v) \mapsto (u(x'),\varphi_{x'}(v))$, be the induced map of total spaces. On the towers, the map induced by $(u,\varphi)$ (see the proof of \cref{lem:mapss}) is precomposition with the $\varphi_{x'}$ followed by functoriality of connected covers; on $Y^0 = \depfun{x}{(F_x \to K_N)} \simeq (E \to K_N)$ it is precomposition with $\hat u$, i.e.\ $\hat u^*$ on $\pi_{N-n}(Y^0) = H^n(E)$. The filtration $F^\bullet$ and the isomorphisms $F^p/F^{p+1} \cong E_\infty$ are built from the homotopy groups of the tower and the maps between them \cite[\S 3.2.3]{Mult}, so a map of towers respects them, just as it induces a morphism of exact couples \cite[Prop.~3.35]{Mult}; the same holds after the colimit over $N$ in the proof of \cite[Thm.~4.7]{Mult}. Hence
\begin{equation}\tag{$\ast$}\label{eq:abutment}
\hat u^*\bigl(F^pH^n(E)\bigr) \subseteq F^pH^n(E'), \quad\text{and on } F^p/F^{p+1} \cong E_\infty \text{ the map induced by } \hat u^* \text{ is } E_\infty(u,\varphi).
\end{equation}

\emph{Two special cases.} We first prove~(a) for the families all of whose fibers are~$\sgtn$, and~(b) for the families over~$\sgtn$. The general case will then follow by naturality. For a type $X$ consider the family $\lambda\_.\,\sgtn$ over $X$, with total space $X \times \sgtn \simeq X$. Its $E_1$ is concentrated in the row $q = 0$, so all differentials vanish, $E_\infty = E_1$, $F^pH^p(X) = H^p(X)$ and $F^{p+1}H^p(X) = 0$. Let $\theta_X$ be the composite
\[
H^p(X) \xrightarrow{\ \psi\ } E_1^{p,0} = E_\infty^{p,0} \cong F^pH^p(X) = H^p(X).
\]
It is a group automorphism, and it is natural in $X$: for $v : X' \to X$, the map of families $(v,\id_\sgtn)$ acts as $v^*$ on $E_1^{p,0}$ (under $\psi$) and on the abutment, by \eqref{eq:abutment}. We claim $\theta_X = \id$, which is~(a) for this family. Let $c = \cls{\hat c}_0$ with $\hat c : X \to K_p$, so that $c = \hat c^*(e_p)$ and $\theta_X(c) = \hat c^*\theta_{K_p}(e_p)$. For $p \ge 1$, $H^p(K_p) = \rH^p(K_p) = (K_p \pto K_p) = \{0, e_p\}$ by \cref{re:reduced} and \cref{lem:W}, and $\theta_{K_p}$ is bijective and fixes $0$, so $\theta_{K_p}(e_p) = e_p$. For $p = 0$, $K_0 = \F$, and $\gamma :\equiv \theta_{\F}(e_0) : \F \to \F$ satisfies $\theta_X(c) = \gamma \circ c$ for all $c : X \to \F$; for $X = \sgtn$ this says that $\gamma$ is the group automorphism $\theta_\sgtn$ of $H^0(\sgtn) = \F$, so $\gamma = \id$. Similarly, for a type $G$ regarded as a family over $\sgtn$, the spectral sequence is concentrated in the column $p = 0$ (\cref{lem:vanishing}), and the composite $\theta'_G : H^q(G) \xrightarrow{\pcol} E_1^{0,q} = E_\infty^{0,q} \cong F^0H^q(G) = H^q(G)$ is a natural group automorphism; the same argument, with representing object $K_q$, gives $\theta'_G = \id$, which is~(b) for this family.

\emph{The general case.} (a) The first claim, and the isomorphism $E_\infty^{p,0} \cong F^pH^p(E)$, hold for dimension reasons (\cref{fig:edges}): no differential leaves the row, and $F^{p+1}H^p(E) = 0$ because $E_\infty^{p',p-p'} = 0$ for $p' > p$. By naturality, the map of families $(\id_X, F_x \to \sgtn)$ from $F$ to $\lambda\_.\,\sgtn$ induces $E_r(\id_X) : E_r(X,\lambda\_.\,\sgtn) \to E_r(X,F)$, which is $u$ on $E_1^{p,0}$ and $\pr^*$ on the abutment, by \eqref{eq:abutment}. Since $\theta_X = \id$, the class of $x \in E_1^{p,0}(X,\lambda\_.\,\sgtn)$ in $E_\infty$ corresponds to $x \in F^pH^p(X)$. Applying $E_\infty(\id_X)$, the class of $u(x)$ corresponds to $\pr^*(x)$.

(b) By naturality, the map of families $(x_0 : \sgtn \to X,\ \id_{F_{x_0}})$, from $F_{x_0}$ regarded as a family over $\sgtn$ to $F$, induces $E_r(x_0) : E_r(X,F) \to E_r(\sgtn,F_{x_0})$. On $E_1^{0,q} \cong \depfun{x}{H^q(F_x)}$ it is evaluation at $x_0$, and on the abutment it is restriction along $v \mapsto (x_0,v)$, by \eqref{eq:abutment}. Nothing enters the column $p = 0$ (E2), so in both spectral sequences $E_\infty^{0,q} \subseteq E_1^{0,q}$ and $E_\infty(x_0)$ is the restriction of $E_1(x_0)$. It follows that the $x_0$-component of the class of $c$ is the class of the restriction $c|_{F_{x_0}}$ in $E_\infty^{0,q}(\sgtn,F_{x_0})$, and this is $c|_{F_{x_0}}$ itself because $\theta'_{F_{x_0}} = \id$.
\end{proof}

\section{The Cartan formula and the Adem relations}\label{s:cartanproofs}

\subsection{The Cartan formula}

\begin{lem}[Suspension and cross products]\label{lem:suspcross}
For pointed $A, B$ and $a \in \rH^p(A)$, $b \in \rH^q(B)$ with $p + q \ge 1$, the equivalence $\Sigma\text{-in} : \Sigma(A \wedge B) \simeq \Sigma A \wedge B$ of \cite[Def.~2.24, Lemma~6.6]{Mult} carries $s(a) \wedge b$ to $s(a \wedge b)$, where $s$ denotes the suspension isomorphisms (\cref{re:susp}).
\end{lem}
\begin{proof}
Both sides are natural in $(A,a)$ and $(B,b)$: the suspension isomorphisms and the reduced cross product are natural, and $\Sigma$-in is natural in both variables (\cite[Lemma~6.8]{Mult} for the first; the second is checked in the same way on the generators of \cite[Def.~2.24]{Mult}). Choose pointed representatives $\hat a : A \pto K_p$ and $\hat b : B \pto K_q$, so that $a = \hat a^*(e_p)$ and $b = \hat b^*(e_q)$; naturality along $\hat a$ and $\hat b$ reduces the claim to $A = K_p$, $B = K_q$, $a = e_p$, $b = e_q$. Now $\rH^j(K_m) = 0$ for $j < m$ \cite[Cor.~7.5.9]{UF} and $\rH^m(K_m) = \F e_m$ (\cref{lem:W}), and $K_q$ has finite type (\cref{thm:serre}). It follows from \cref{cor:smashkunneth} that the groups $\rH^{p+q+1}(\Sigma K_p \wedge K_q)$ and $\rH^{p+q+1}(\Sigma(K_p \wedge K_q)) \cong \rH^{p+q}(K_p \wedge K_q)$ are one-dimensional, spanned by $s(e_p) \wedge e_q$ and by $s(e_p \wedge e_q)$ respectively. The equivalence $\Sigma$-in induces an isomorphism between these two groups, so it maps the nonzero element to the nonzero element.
\end{proof}

\begin{lem}\label{lem:cartanmaps}
For $m, n \ge 1$ let $\varepsilon_m : \Sigma K_{m-1} \to K_m$ be adjoint to $\sigma_{m-1}$, and define
\[
\lambda_1 : \rH^r(K_m \wedge K_n) \xrightarrow{(\varepsilon_m \wedge \id)^*} \rH^r(\Sigma K_{m-1} \wedge K_n) \cong \rH^r(\Sigma(K_{m-1} \wedge K_n)) \xrightarrow{s\inv} \rH^{r-1}(K_{m-1} \wedge K_n),
\]
and $\lambda_2$ symmetrically, on the second factor. Then:
\begin{enumerate}[label=(\roman*)]
\item $\lambda_1(\alpha \wedge \beta) = l_m(\alpha) \wedge \beta$ and $\lambda_2(\alpha \wedge \beta) = \alpha \wedge l_n(\beta)$;
\item $\lambda_1$ and $\lambda_2$ commute with all $\Sq{i}$;
\item if $r < 2(m+n)$ and $\lambda_1(\gamma) = \lambda_2(\gamma) = 0$, then $\gamma = 0$.
\end{enumerate}
\end{lem}
\begin{proof}
(i) We have $(\varepsilon_m \wedge \id)^*(\alpha \wedge \beta) = \varepsilon_m^*(\alpha) \wedge \beta$, and $\varepsilon_m^*(\alpha) = s(l_m\alpha)$ by the definition of $l_m$ and of the suspension isomorphism (\cref{de:l,re:susp}). Now apply \cref{lem:suspcross}. (ii) holds by naturality and stability. (iii) By \cref{cor:smashkunneth}, which applies since $K_n$ has finite type, $\gamma = \sum_{a+b=r}\gamma_{a,b}$ with $\gamma_{a,b} \in \rH^a(K_m) \otimes \rH^b(K_n)$, and by (i) $\lambda_1 = \bigoplus (l_m \otimes \id)$ and $\lambda_2 = \bigoplus(\id \otimes l_n)$ preserve this decomposition. Since $a + b < 2(m+n)$, either $a < 2m$ or $b < 2n$. If $a < 2m$, then $l_m$ is injective on $\rH^a(K_m)$: for $m \ge 2$ by \cref{cor:inverse}; for $m = 1$ only $a = 1$ occurs, and $l_1(e_1) = e_0 \neq 0$. Hence $l_m \otimes \id$ is injective on that summand (all spaces are basised), and $\gamma_{a,b} = 0$. The case $b < 2n$ is symmetric.
\end{proof}

\thmCartan*
\begin{proof}
If $m = 0$ or $n = 0$ the formula is immediate. Let $m, n \ge 1$. The class $xy$ is pulled back from $\pr_1^*e_m \cdot \pr_2^*e_n \in H^{m+n}(K_m \times K_n)$, and by naturality it suffices to prove the formula for  $\pr_1^*e_m \cdot \pr_2^*e_n$. It is pulled back along $K_m \times K_n \to K_m \wedge K_n$ from $u_{m,n} :\equiv e_m \wedge e_n$, and so are the terms on the right. Thus, it suffices to prove the formula for $u_{m,n}$. Let
\[
D_{m,n,k} :\equiv \Sq{k}(e_m \wedge e_n) - \sum_{i+j=k} \Sq{i}e_m \wedge \Sq{j}e_n \in \rH^{m+n+k}(K_m \wedge K_n).
\]
We show $D_{m,n,k} = 0$ for all $m, n \ge 0$ by induction on $s :\equiv m+n-k$, for all $m, n$ simultaneously. If $m = 0$ or $n = 0$ this was treated above. If $s < 0$, both terms vanish, since $\Sq{i}e_m = 0$ for $i > m$. If $s = 0$, $\Sq{m+n}(e_m \wedge e_n) = (e_m \wedge e_n)^2 = e_m^2 \wedge e_n^2 = \Sq{m}e_m \wedge \Sq{n}e_n$, and the other terms vanish. Let $s \ge 1$ and $m, n \ge 1$. Recall the maps $\lambda_1 : \rH^r(K_m \wedge K_n) \to \rH^{r-1}(K_{m-1} \wedge K_n)$ and $\lambda_2 : \rH^r(K_m \wedge K_n) \to \rH^{r-1}(K_m \wedge K_{n-1})$ from \cref{lem:cartanmaps}. The first one applies $l_m$ to the factor~$K_m$, the second one applies $l_n$ to the factor~$K_n$, and both of them commute with the squares. Since $l_m(\Sq{i}e_m) = \Sq{i}e_{m-1}$ (\cref{prp:stable}), we get
\[
\lambda_1(D_{m,n,k}) = \Sq{k}\bigl(l_m(e_m) \wedge e_n\bigr) - \sum_{i+j=k} l_m(\Sq{i}e_m) \wedge \Sq{j}e_n = D_{m-1,n,k},
\]
and similarly $\lambda_2(D_{m,n,k}) = D_{m,n-1,k}$. Both vanish by induction, since $(m-1)+n-k = m+(n-1)-k = s-1$. As $m+n+k = 2(m+n) - s < 2(m+n)$, \cref{lem:cartanmaps}(iii) gives $D_{m,n,k} = 0$.
\end{proof}

\subsection{The Adem relations}

For an integer $N$, let $P :\equiv K_1^N$, so $H^\bullet(P) = \F[x_1, \ldots, x_N]$ (\cref{cor:RPinfty}), and $u :\equiv x_1\cdots x_N \in H^N(P)$.

\begin{thm}[Detection, {\cite[30.5.A]{FF}}]\label{thm:detection}
For $q \le N$, the map $\A^q \to H^{N+q}(P)$, $\theta \mapsto \theta(u)$, is injective.
\end{thm}
\begin{proof}
The $\Sq{I}$ with $I = (i_1, \ldots, i_k)$ admissible and $|I| = q$ form a basis of $\A^q$ (\cref{de:A}). We will show that the polynomials $\Sq{I}(u)$ have different leading monomials with respect to the lexicographic order. Then they are linearly independent, and the theorem follows.

By \cref{thm:cartan}, the total square $\mathrm{Sq} :\equiv \sum_i \Sq{i}$ is multiplicative, and $\mathrm{Sq}(x_j^{2^l}) = x_j^{2^l} + x_j^{2^{l+1}}$. Thus, if all exponents of a monomial $w$ are powers of~$2$, then $\Sq{i}(w)$ is the sum of all monomials that we get from $w$ by doubling a set of exponents whose sum is~$i$. For example, $\Sq{2}(x_1^2x_2x_3) = x_1^4x_2x_3 + x_1^2x_2^2x_3^2$, because we can double either the exponent~$2$ or the two exponents~$1$.

Put $j_l :\equiv i_l - 2i_{l+1} \ge 0$ for $l \le k$, where $i_{k+1} :\equiv 0$. We claim that the leading monomial $w_I$ of $\Sq{I}(u)$ has the exponents
\[
\underbrace{2^k, \ldots, 2^k}_{j_k},\ \underbrace{2^{k-1}, \ldots, 2^{k-1}}_{j_{k-1}},\ \ldots,\ \underbrace{2, \ldots, 2}_{j_1},\ 1, \ldots, 1.
\]
Note that $j_1 + \cdots + j_k = i_1 - i_2 - \cdots - i_k \le q \le N$, so there are enough variables. Since the numbers $j_l$ determine~$I$, the claim implies that the leading monomials are different.

We prove the claim by induction on~$k$. Let $I' :\equiv (i_2, \ldots, i_k)$. The exponents $> 1$ of $w_{I'}$ add up to $2j_2 + 4j_3 + \cdots + 2^{k-1}j_k = 2i_2$. If we double all of them and $j_1 = i_1 - 2i_2$ of the exponents~$1$, then we get~$w_I$. Thus, $w_I$ is the leading monomial of $\Sq{i_1}(w_{I'})$, because we have doubled the first exponents, as many as possible. Now let $w \neq w_{I'}$ be another monomial of $\Sq{I'}(u)$. At the first place where $w$ and $w_{I'}$ differ, the exponent of $w$ is at most half of that of $w_{I'}$, and the latter is doubled in~$w_I$. It follows that all monomials of $\Sq{i_1}(w)$ are smaller than~$w_I$.
\end{proof}

\thmAdem*
\begin{proof}
Let $P_t :\equiv \sum_i t^i \Sq{i} : H^\bullet(X) \to H^\bullet(X)[t]$. We first show the Bullett--Macdonald identity $P_{s^2+st} \circ P_{t^2} = P_{t^2+st} \circ P_{s^2}$ \cite{BM}. The coefficient of $s^it^j$ on either side is an element of $\A^{(i+j)/2}$, so by \cref{thm:detection} it suffices to check the identity on $u \in H^N(P)$ for large~$N$. By \cref{thm:cartan}, $P_t$ is a ring homomorphism, so both sides are ring homomorphisms and it suffices to evaluate on the $x_j$. Since $P_w(x) = x + wx^2$ for $|x| = 1$, both sides give
\[
x + (s^2+st+t^2)\,x^2 + (s^4t^2 + s^2t^4)\,x^4 .
\]
Comparing coefficients in this identity gives the Adem relations; this step is pure algebra in $\A[s,t]$ \cite{BM}, \cite[\S 4.L]{Hatcher}.
\end{proof}

\section{Independence of the dimension and the height}\label{s:Nproofs}

This section contains the proof of \cref{re:Nindep}. To compare towers in dimensions $N$ and $N+1$, we loop a tower in dimension $N+1$. The loop spaces of its stages form a tower in the sense of \cref{ss:towerss}. The following lemma builds an Adams tower on the base $\Omega S^{N+1}$, in the sense of \cref{re:otherX} (\cref{de:tower} with $\Omega S^{N+1}$ in place of $S^N$), whose stages are equivalent to these loop spaces. Its minimality rests on the cohomology of loop spaces in the stable range.

\begin{lem}[The looped tower]\label{lem:looptower}
Let $T'$ be an Adams tower of height $K$ and length $S$ in dimension $N+1$, with stages $X'(s)$, products $Y'_s = \prod_j K_{m'_{s,j}}$, fundamental classes $\iota'_{s,j}$ and maps $g'_s$. Then there are an Adams tower $T''$ of height $K$ and length $S$ in dimension $N$ on the base $X''(0) :\equiv \Omega S^{N+1}$, with products $Y''_s :\equiv \prod_j K_{m'_{s,j}-1}$, fundamental classes $\iota''_{s,j}$ and maps $g''_s$, and pointed equivalences $e_s : X''(s) \simeq \Omega X'(s)$ with $e_0 \equiv \id$ and $(\Omega w'_{s+1}) \circ e_{s+1} = e_s \circ w''_{s+1}$, such that:
\begin{enumerate}[label=(\alph*)]
\item $g_s''^*(\iota''_{s,j}) = e_s^*\,\sigma^*\bigl(g_s'^*(\iota'_{s,j})\bigr)$, where $\sigma^* : \rH^{d+1}(X'(s)) \to \rH^d(\Omega X'(s))$ is the cohomology suspension;
\item for all $r \ge 1$ there are isomorphisms $E_r^{s,t}(T'') \cong E_r^{s,t}(T')$ commuting with the differentials, which on $E_2$ are the identity of $\Ext$; and for every stem $n$, the isomorphism $\pi_{N+n}(\Omega S^{N+1}) \cong \pi_{N+n+1}(S^{N+1})$ maps $F^s(T'') :\equiv \im\bigl(\pi_{N+n}(X''(s)) \to \pi_{N+n}(\Omega S^{N+1})\bigr)$ onto $F^s(T')$, compatibly with the maps $F^s \to E_\infty$ of \cref{lem:towerfil}.
\end{enumerate}
The tower $T''$ is called the \emph{looped tower} of $T'$.
\end{lem}
\begin{proof}
\emph{Cohomology of loop spaces.} For an $N$-connected pointed type $Z$, the cohomology suspension $\sigma^* : \rH^{d+1}(Z) \to \rH^d(\Omega Z)$ is an isomorphism for $d \le 2N-1$ (\cref{lem:stable}(a)), and it commutes with the Steenrod squares (\cref{lem:suspstable}). In other words, it is an isomorphism of $\A$-modules in these degrees. We use this for $Z = S^{N+1}$, for the stages $Z = X'(s)$, and for the $Z = Y'_s$. For $Z = S^{N+1}$ it says that $\rH^\bullet(\Omega S^{N+1})$ is $\F$ in degree $N$ and zero in the other degrees $\le 2N-1$.

\emph{The construction.} Let $\bar\sigma_s : \Omega Y'_s \simeq Y''_s$ be the product of the pointed equivalences $\sigma\inv : \Omega K_{m'_{s,j}} \simeq K_{m'_{s,j}-1}$. We define $X''(s)$, $g''_s$ and $e_s$ by induction on $s$, starting with $X''(0) :\equiv \Omega S^{N+1}$ and $e_0 :\equiv \id$. Given $X''(s)$ and $e_s$, put
\[
g''_s :\equiv \bar\sigma_s \circ \Omega g'_s \circ e_s : X''(s) \pto Y''_s, \qquad X''(s+1) :\equiv \fib(g''_s),
\]
with $w''_{s+1}$ the projection. Since $\bar\sigma_s$ and $e_s$ are pointed equivalences, $\fib(g''_s) \simeq \fib(\Omega g'_s)$; and $\fib(\Omega g'_s) \simeq \Omega\fib(g'_s) = \Omega X'(s+1)$, since loop spaces and fibers commute. Let $e_{s+1}$ be the composite of these two equivalences. Both commute with the projections to $X''(s)$ and to $\Omega X'(s)$, which gives $(\Omega w'_{s+1}) \circ e_{s+1} = e_s \circ w''_{s+1}$.

\emph{(a), and $T''$ is an Adams tower.} The $j$th component of $g''_s$ is $\sigma\inv \circ \Omega(\mathrm{pr}_j \circ g'_s) \circ e_s$, and by the definition of $\sigma^*$ (\cref{ss:ss}) its class is $e_s^*\sigma^*(g_s'^*\iota'_{s,j})$. This gives part (a). By the first step, $e_s^* \circ \sigma^* : \rH^{d+1}(X'(s)) \to \rH^d(X''(s))$ is an isomorphism of $\A$-modules in the degrees concerned, so it induces an isomorphism on indecomposables. By (a), it maps the classes $g_s'^*(\iota'_{s,j})$, which form a basis of $Q\rH^\bullet(X'(s))$ in degrees $\le c'_s$ by minimality of $T'$, to the classes $g_s''^*(\iota''_{s,j})$. This means that these form a basis of $Q\rH^\bullet(X''(s))$ in degrees $\le c'_s - 1 = c_s$, which is the minimality of $T''$. The factors $K_{m'_{s,j}-1}$ of $Y''_s$ have the degrees that a tower of height $K$ in dimension $N$ requires (see the ranges below). The base $\Omega S^{N+1}$ is $(N-1)$-connected, its homotopy groups are finitely presented \cite{BC,BLMM}, and its cohomology groups in the degrees used are finite-dimensional by the first step, as \cref{re:otherX} requires. Moreover $\Sigma^{-N}\rH^\bullet(\Omega S^{N+1}) = \F$ in these degrees, so the second page of $T''$ is again $\Ext_\A(\F,\F)$ (\cref{thm:E2}).

\emph{(b).} The equivalences $e_s$ and $\bar\sigma_s$, together with the isomorphisms $\pi_k(\Omega A) \cong \pi_{k+1}(A)$, carry the long exact sequences \eqref{eq:stagehtpy} of $T''$ to those of $T'$, up to sign \cite[Lemma~8.4.4]{UF}, with the same indexing: $E_1^{s,t}(T'') = \pi_{N+t-s}(Y''_s) \cong \pi_{N+1+t-s}(Y'_s) = E_1^{s,t}(T')$. Signs change neither kernels nor images, so by \cref{ss:towerss} we get isomorphisms of all pages, compatible with the differentials. In the same way the isomorphism $\pi_{N+n}(\Omega S^{N+1}) \cong \pi_{N+n+1}(S^{N+1})$ maps $F^s(T'')$ onto $F^s(T')$, compatibly with the maps to $E_\infty$, which are defined by the same groups and maps. On $E_1$, the identification preserves the pairings with the fundamental classes (\cref{lem:kronecker}(a) and~(c)). Thus, under \cref{thm:E2}(a) it is dual to the isomorphisms $\beta_s :\equiv (\bar\sigma_s\inv)^* \circ \sigma^* : B'_s \to B''_s$, which send $\iota'_{s,j}$ to $\iota''_{s,j}$. They form a chain map over $\id_{\F}$, by (a), the naturality of $\sigma^*$ and of the inclusions of the fibers, and the characterization $\sigma^*\tau = i^*$ of~$\tau$, as in the proof of \cref{prp:comparison}(b). Hence on $E_2 = \Ext$ the isomorphism is the identity (\cref{lem:Extmin}(a)).

\emph{The ranges.} The factors $K_{m'}$ of $T'$ satisfy $N+1 \le m' \le (N+1)+K-s$, so the factors $K_{m'-1}$ of $T''$ satisfy $N \le m'-1 \le N+K-s = c_s$. All cohomological degrees used are $\le c'_s = c_s + 1 \le N+K+1 \le 2N-4$, so the first step applies to them.
\end{proof}

\prpNindep*
\begin{proof}
(a) \emph{Existence.} The proof of \cref{prp:comparison}(a) applies to $T$ and $T''$, although $T''$ is on another base: it uses only that $g_s^*$ is surjective in degrees $\le c_s$ and that the $Y''_s$ are products of Eilenberg--Mac Lane spaces.

\emph{Connectivity.} Induction on $s$. The map $\varphi_0 = \eta$ is $(2N-2)$-connected by Freudenthal \cite[Thm.~8.6.4]{UF}. Suppose $\varphi_s$ is $(2N-2)$-connected. Then $\varphi_s^*$ is an isomorphism on $\rH^\bullet$, hence on $Q\rH^\bullet$, in degrees $\le c_s$. Let $\psi_s : Y_s \to Y''_s$ be the map that belongs to $\varphi$ (\cref{de:towermap}), so that $g_s^* \circ \psi_s^* = \varphi_s^* \circ g_s''^*$. By minimality, the classes $g_s^*(\iota_{s,j})$ form a basis of $Q\rH^\bullet(X(s))$ in degrees $\le c_s$, i.e.\ $g_s^*$ induces an isomorphism on $Q\rH^\bullet$ in these degrees. The same holds for $g_s''^*$, because $T''$ is minimal as well (\cref{lem:looptower}). It follows that $\psi_s^*$ induces an isomorphism on $Q\rH^\bullet$ in degrees $\le c_s$. By \cref{lem:kronecker}(a) and~(d), the map $(\psi_s)_*$ is dual to it. Thus, $\psi_s$ is a map between finite products of Eilenberg--Mac Lane spaces that induces isomorphisms on all homotopy groups, hence an equivalence \cite[\S 8.8]{UF}. Consequently $X(s+1) = \fib(g_s) \simeq \fib(\psi_s g_s) \simeq \fib(g''_s \varphi_s)$, which is the pullback of $X''(s+1) \to X''(s)$ along $\varphi_s$, and under this identification $\varphi_{s+1}$ is the projection. Thus, $\varphi_{s+1}$ is a base change of $\varphi_s$, has the same fibers, and is $(2N-2)$-connected.

\emph{Consequences.} Since every $\psi_s$ is an equivalence, $\varphi$ is an isomorphism on $E_1^{s,t} \cong \pi_{N+t-s}(Y_s)$ (\cref{ss:adamsss}), hence on all $E_r$. On $E_2 = \Ext$ it is induced by a chain map over $\eta^* = \id_{\F}$, as in the proof of \cref{prp:comparison}(b), so it is the identity of $\Ext$. Finally, $\varphi_s$ is surjective on $\pi_{N+n}$, and $w'' \circ \varphi_s = \eta \circ w$ for the composites $w$, $w''$ down to stage~$0$. It follows that $\eta_*$ maps $F^s(T)$ onto $F^s(T'')$. The maps $F^s \to E_\infty$ are defined by $(g_s)_*$ and $w_*$, which $\varphi$ preserves. Composing with \cref{lem:looptower}(b) gives the claims about $T'$; the composite of $\eta_*$ with $\pi_{N+n}(\Omega S^{N+1}) \cong \pi_{N+n+1}(S^{N+1})$ is the suspension isomorphism.

\emph{The ranges.} A $(2N-2)$-connected map induces isomorphisms on $\rH^d$ for $d \le 2N-2$ \cite[\S 7.5]{UF}, which contains all degrees $\le c_s$, and surjections on $\pi_{N+n}$ for $N+n \le 2N-1$. The factors of $Y_s$ and $Y''_s$ have degrees between $N$ and $c_s < 2N$, as required in \cref{lem:kronecker}(d). Finally, $\eta_*$ is the suspension isomorphism for $n \le N-2$ \cite[Thm.~8.6.4]{UF}.

(b) The same induction, now starting from $\varphi_0 = \id$, shows that every $\varphi_s$ is $c_s$-connected. If $\varphi_s$ is, then $\varphi_s^*$ is an isomorphism on $\rH^\bullet$ in degrees $\le c_s$, and the argument of (a) shows that $\psi_s : Y'_s \to Y_s$ restricts to an equivalence on the product of those factors of $Y'_s$ that have degree $\le c_s$. The classes $\psi_s^*(\iota_k)$ only involve these factors, since $\rH^m(Y'_s)$ only involves factors of degree $\le m$. Thus, $\psi_s$ is, up to equivalence, the projection away from the factors of degree $> c_s$. The fibers of $\varphi_{s+1}$, $\varphi_s$ and $\psi_s$ form a fiber sequence, and the connectivity of the last two bounds that of $\fib(\varphi_{s+1})$. Hence $\varphi$ induces isomorphisms on the homotopy groups of the stages and of the $Y_s$ in a range of degrees. This gives $F^s(T') = F^s(T)$. It also gives isomorphisms on $Z_r$, $B_r$ and $E_r^{s,t}$, compatible with $d_r$: by \cref{ss:towerss,ss:adamsss}, these are defined from the groups $\pi_h(Y_s)$, $\pi_{h-1}(X(s+1))$, $\pi_{h-1}(X(s+r))$, $\pi_h(X(s))$, $\pi_h(X(s-r+1))$ and $\pi_{h-1}(Y_{s+r})$, where $h :\equiv N+t-s$, and the maps between them.

\emph{The ranges.} The fiber of $\psi_s$ is the product of the factors of degree $\ge c_s+1$, so it is $c_s$-connected, and the fiber sequence shows that $\fib(\varphi_{s+1})$ is $(c_s-1)$-connected; and $c_s - 1 = c_{s+1}$. Hence $\varphi_s$ and $\psi_s$ induce isomorphisms on $\pi_k$ for $k \le c_s$. For $F^s$ this is needed for $k = N+n$, i.e.\ for $n \le K-s$. For $E_r^{s,t}$ it is needed for the groups above, i.e.\ for $h \le c_s$ and $h-1 \le c_{s+r}$, since $c_{s'}$ decreases with~$s'$; both hold if $t+r \le K+1$.
\end{proof}

\section{The tower of maps}\label{s:Mpageproof}

This section contains the technical part of \cref{ss:fullpairing}, whose notation we keep. First, we show that the evaluation of maps of towers is a coherent pairing. Then we prove \cref{prp:Mpage}.

\subsection{Coherent pairings}\label{ss:coherence}

Let $W_\bullet$, $X_\bullet$ and $Y_\bullet$ be towers. In this subsection we denote all structure maps by a bar, i.e.\ $\bar w : W_p$ is the image of $w : W_{p+1}$, and similarly for $X_\bullet$ and~$Y_\bullet$. The image of a path $\gamma$ under a structure map is denoted by~$\bar\gamma$.

\begin{de}[Coherent pairing, {\cite[Def.~3.25]{Mult}}]\label{de:coherent}
A \emph{pairing} $W_\bullet \wedge X_\bullet \to Y_\bullet$ consists of pointed maps $W_p \wedge X_q \pto Y_{p+q}$, $(w,x) \mapsto w \cdot x$, for all $p, q \in \ZZ$. It is called \emph{coherent} if it comes with the following homotopies.
\begin{enumerate}[label=(\alph*)]
\item For all $p$ and $q$, pointed homotopies $L$ and $R$ that make the following squares commute:
\[
\begin{tikzcd}[column sep=2.4em, row sep=1.9em, ampersand replacement=\&]
W_{p+1} \wedge X_q \arrow[r] \arrow[d] \arrow[dr, phantom, "L" description] \& Y_{p+q+1} \arrow[d] \\
W_p \wedge X_q \arrow[r] \& Y_{p+q}
\end{tikzcd}
\qquad\qquad
\begin{tikzcd}[column sep=2.4em, row sep=1.9em, ampersand replacement=\&]
W_p \wedge X_{q+1} \arrow[r] \arrow[d] \arrow[dr, phantom, "R" description] \& Y_{p+q+1} \arrow[d] \\
W_p \wedge X_q \arrow[r] \& Y_{p+q}
\end{tikzcd}
\]
In terms of elements, these are paths $L(w,x) : \overline{w \cdot x} = \bar w \cdot x$ and $R(w,x) : \overline{w \cdot x} = w \cdot \bar x$.
\item For $w : W_{p+1}$ and $x : X_{q+1}$, a homotopy that fills the following square of paths in~$Y_{p+q}$:
\begin{equation}\tag{$\square$}\label{eq:cohsquare}
\begin{tikzcd}[column sep=4em, row sep=2.1em, ampersand replacement=\&]
\overline{\overline{w \cdot x}} \arrow[r, equal, "\overline{L(w,x)}"] \arrow[d, equal, "\overline{R(w,x)}"'] \& \overline{\bar w \cdot x} \arrow[d, equal, "{R(\bar w,x)}"] \\
\overline{w \cdot \bar x} \arrow[r, equal, "{L(w,\bar x)}"'] \& \bar w \cdot \bar x
\end{tikzcd}
\end{equation}
\end{enumerate}
\end{de}

In other words, the pairing is compatible with the structure maps of all three towers, and if we apply the structure maps to both factors, it does not matter with which factor we start. (In \cite{Mult}, the data of~(b) are drawn as a cube with the squares of~(a) as its faces.) This notion of coherence is sufficient to get products on the pages of the spectral sequences:

\begin{thm}[{\cite[Thm.~3.26]{Mult}}]\label{thm:coherent}
A coherent pairing $W_\bullet \wedge X_\bullet \to Y_\bullet$ induces products $E_r(W_\bullet) \otimes E_r(X_\bullet) \to E_r(Y_\bullet)$ for all $r \ge 1$. They satisfy the Leibniz rule, and the product on $E_{r+1}$ is the one induced by the product on~$E_r$.
\end{thm}

The idea is that the boundary of a product $x \cdot y$ consists of the two parts $\partial x \cdot y$ and $x \cdot \partial y$, which meet in $\partial x \cdot \partial y$. The homotopies $L$ and $R$ allow us to lift the two parts to the next stage of~$Y_\bullet$, and~(b) allows us to glue the two lifts.

\begin{lem}[Evaluation is a coherent pairing]\label{lem:evcoherent}
The maps $\ev : M_s \wedge X'(j) \pto X(s+j)$, $(\varphi,x) \mapsto \varphi_j(x)$, form a coherent pairing $M_\bullet \wedge X'(\bullet) \to X(\bullet)$.
\end{lem}
\begin{proof}
We exhibit the homotopies required by \cref{de:coherent}.

Recall from \cref{de:maptower} how the structure maps of $M_\bullet$ are defined. If $\varphi : M_{s+1}$ consists of the maps $\varphi_j$ and the homotopies~$h_j$, then $\bar\varphi : M_s$ consists of the maps $\bar\varphi_j$ and the homotopies~$\bar h_j$ with
\[
\bar\varphi_j(x) :\equiv \overline{\varphi_j(x)} \qquad\text{and}\qquad \bar h_j(x) :\equiv \overline{h_j(x)}.
\]

\emph{The homotopy $L$.} Let $\varphi : M_{s+1}$ and $x : X'(j)$. We need a path from $\overline{\varphi_j(x)}$ to $\bar\varphi_j(x)$. These two elements are equal by definition, and we put $L(\varphi,x) :\equiv \refl$.

\emph{The homotopy $R$.} Let $\varphi : M_s$ and $x : X'(j+1)$. We need a path from $\overline{\varphi_{j+1}(x)}$ to $\varphi_j(\bar x)$. The homotopy $h_j$ is a part of~$\varphi$ and consists of such paths. Thus, we put $R(\varphi,x) :\equiv h_j(x)$.

\emph{The square \eqref{eq:cohsquare}.} Let $\varphi : M_{s+1}$ and $x : X'(j+1)$. The square is
\[
\begin{tikzcd}[column sep=4em, row sep=2.1em, ampersand replacement=\&]
\overline{\overline{\varphi_{j+1}(x)}} \arrow[r, equal, "\refl"] \arrow[d, equal, "\overline{h_j(x)}"'] \& \overline{\bar\varphi_{j+1}(x)} \arrow[d, equal, "\bar h_j(x)"] \\
\overline{\varphi_j(\bar x)} \arrow[r, equal, "\refl"'] \& \bar\varphi_j(\bar x)
\end{tikzcd}
\]
and its two vertical sides are equal by the definition of~$\bar h_j$.

Finally, $L$ and $R$ are pointed: in the variable~$x$, because the maps $\varphi_j$ and the homotopies $h_j$ are pointed, and in the variable~$\varphi$, because the basepoint of $M_s$ consists of constant maps and homotopies.
\end{proof}

\subsection{\texorpdfstring{The first page of $M_\bullet$}{The first page of the tower of maps}}\label{ss:Mpagea}

In this subsection we prove \cref{prp:Mpage}(a).

\prpMpage*
\begin{proof}[Proof of (a)]
\emph{The isomorphism.} An element of $\pi_a(Y^M_s)$ is given by pointed maps $x_j : C'_j \pto \Omega^aY_{s+j}$, up to homotopy. For $b \in \rH^d(Y_{s+j})$ let $\sigma^ab \in \rH^{d-a}(\Omega^aY_{s+j})$ be the $a$-fold cohomology suspension of~$b$. Let $q'_j : C'_j \to Y'_j$ be the map that \cref{lem:stable}(d) assigns to $g'_j : X'(j) \to Y'_j$. It extends~$g'_j$, and it induces isomorphisms on cohomology in the stable range. Thus, we can define $f_j(b) \in \rH^{d-a}(Y'_j)$ by
\begin{equation}\tag{$\ast\ast$}\label{eq:fi}
q_j'^*\bigl(f_j(b)\bigr) = x_j^*(\sigma^ab).
\end{equation}
In terms of the resolutions, $b \in B_{s+j}$ has internal degree $d - N + s + j$, and $f_j(b) \in B'_j$ has internal degree $d - a - N' + j$, which is lower by~$t$. In this way we get a map $f_j : B_{s+j} \to \Sigma^tB'_j$. It is $\A$-linear, because $\sigma^a$, $x_j^*$ and $q_j'^*$ commute with the Steenrod squares. Now $\Omega^aY_{s+j}$ is a product of Eilenberg--Mac Lane spaces, so the map $x_j$ is determined by the classes $x_j^*(\sigma^a\iota_{s+j,k})$, and these can be arbitrary. As $B_{s+j}$ is free on the classes~$\iota_{s+j,k}$, this says that $(x_j)_j \mapsto (f_j)_j$ is an isomorphism.

\emph{The differential.} By \cref{lem:Mfib}, $d_1$ is induced by the composite $\Omega Y^M_s \to M_{s+1} \to Y^M_{s+1}$ of the inclusion of the fiber with~$g^M_{s+1}$. We compute it on the points of $\Omega Y^M_s$, i.e.\ for $a = 1$. For $a > 1$, the computation is the same, with the types $X(k)$ and $Y_k$ replaced by their $(a-1)$-fold loop spaces, because $\Omega^{a-1}M_s$ is the type of maps of towers from $X'(\bullet)$ to $\Omega^{a-1}X(s+\bullet)$. Let $(x_j : C'_j \pto \Omega Y_{s+j})_j$ be an element of $\Omega Y^M_s$, and let $\bar x_j$ be the restriction of $x_j$ to~$X'(j)$. By the proof of \cref{lem:Mfib}, the image of this element in $M_{s+1}$ is the map of towers $\varphi$ with
\[
\varphi_j :\equiv i_{s+j} \circ \bar x_j : X'(j) \longrightarrow \Omega Y_{s+j} \longrightarrow X(s+j+1).
\]
We have to find the dashed map in the following diagram:
\[
\begin{tikzcd}[column sep=3.4em, row sep=1.8em, ampersand replacement=\&]
X'(j+1) \arrow[r, "w'_{j+1}"] \arrow[d, "\bar x_{j+1}"'] \& X'(j) \arrow[r] \arrow[d, "\bar x_j"'] \& C'_j \arrow[dl, "x_j"] \arrow[dd, dashed, "g^M_{s+1}(\varphi)_j"] \\
\Omega Y_{s+j+1} \arrow[d, "i_{s+j+1}"'] \& \Omega Y_{s+j} \arrow[d, "i_{s+j}"'] \& \\
X(s+j+2) \arrow[r, "w_{s+j+2}"'] \& X(s+j+1) \arrow[r, "g_{s+j+1}"'] \& Y_{s+j+1}
\end{tikzcd}
\]%
Here $w_{s+j+2} \circ \varphi_{j+1}$ is constant, because $w_{s+j+2} \circ i_{s+j+1}$ is, and $\varphi_j \circ w'_{j+1}$ is null, because $\bar x_j$ extends to~$C'_j$; this gives the homotopies~$h_j$. The $j$th component of $g^M_{s+1}(\varphi)$ is the map $C'_j \to Y_{s+j+1}$ given by $g_{s+j+1} \circ \varphi_j$ and a null-homotopy of $g_{s+j+1} \circ \varphi_j \circ w'_{j+1}$. At a point $u : X'(j+1)$, this null-homotopy is the composite of two paths: the first one is the path given by the extension of $\bar x_j$ to~$C'_j$. The second one comes from the point $\varphi_{j+1}(u)$ of $X(s+j+2) = \fib(g_{s+j+1})$. Such a point is a pair $(z,p)$ with $z : X(s+j+1)$ and $p : g_{s+j+1}(z) = \ast$, and we take the path~$p$. As $\varphi_{j+1}(u) = i_{s+j+1}(\bar x_{j+1}(u))$, this path is the loop~$\bar x_{j+1}(u)$. In other words, the $j$th component of $g^M_{s+1}(\varphi)$ is the sum of the two maps
\[
C'_j \xrightarrow{\ x_j\ } \Omega Y_{s+j} \xrightarrow{\ i_{s+j}\ } X(s+j+1) \xrightarrow{\ g_{s+j+1}\ } Y_{s+j+1}
\qquad\text{and}\qquad
C'_j \longrightarrow \Sigma X'(j+1) \longrightarrow Y_{s+j+1},
\]
where the last map is adjoint to $\bar x_{j+1} : X'(j+1) \to \Omega Y_{s+j+1}$.

Let $b \in \rH^\bullet(Y_{s+j+1})$. The first map pulls $b$ back to
\[
x_j^*\,i_{s+j}^*\,g_{s+j+1}^*(b) = x_j^*\,\sigma^*\,\tau_{s+j}\,g_{s+j+1}^*(b) = x_j^*\,\sigma^*(\partial b) = q_j'^*\bigl(f_j(\partial b)\bigr).
\]
The second one pulls $b$ back to $\delta'_j(\bar x_{j+1}^*\sigma^*b)$, where $\delta'_j : \rH^{d-1}(X'(j+1)) \to \rH^d(C'_j)$ is the connecting map. By \eqref{eq:fi}, $\bar x_{j+1}^*\sigma^*b$ is the restriction of $q_{j+1}'^*(f_{j+1}(b))$ to $X'(j+1)$, i.e.\ $g_{j+1}'^*(f_{j+1}(b))$. By \cref{lem:stable}(d), we get
\[
\delta'_j\,g_{j+1}'^*(f_{j+1}(b)) = q_j'^*\,\tau'_j\,g_{j+1}'^*(f_{j+1}(b)) = q_j'^*\bigl(\partial' f_{j+1}(b)\bigr).
\]
This shows that the $j$th component of $d_1(f)$ sends $b$ to $f_j(\partial b) + \partial' f_{j+1}(b)$, i.e.\ $d_1(f) = D(f)$.

\emph{The ranges.} The generators of $B_{s+j}$ have internal degrees $\le K$. Thus, the elements of $B'_j$ that occur have internal degrees $\le K - t \le K+1 \le K'$, and cohomological degrees $\le N'+K' \le 2N'-5$, where \cref{lem:stable}(d) applies.
\end{proof}

\subsection{\texorpdfstring{The map $\rho$ and the products}{The map rho and the products}}\label{ss:Mpageb}

In this subsection we prove \cref{prp:Mpage}(b). It says that on the first page, $\rho$ sends $f$ to the composite $B_s \xrightarrow{f_0} \Sigma^tB'_0 \xrightarrow{\varepsilon'} \Sigma^t\F$, and that the product of $f$ with $y$ is the composite~$y \circ f_j$.

\begin{proof}[Proof of \cref{prp:Mpage}(b)]
\emph{The map $\rho$.} For a family $(x_j)_j : Y^M_s$ let $\bar x_0$ be the restriction of $x_0 : C'_0 \pto Y_s$ to $X'(0) = S^{N'}$. Consider the following diagram:
\[
\begin{tikzcd}[column sep=3em, row sep=1.9em, ampersand replacement=\&]
M_{s+1} \arrow[r] \arrow[d, "\rho"'] \& M_s \arrow[r, "g^M_s"] \arrow[d, "\rho"'] \& Y^M_s \arrow[d, "(x_j)_j \,\mapsto\, \bar x_0"] \\
\Omega^{N'}X(s+1) \arrow[r] \& \Omega^{N'}X(s) \arrow[r, "g_s \circ -"'] \& \Omega^{N'}Y_s
\end{tikzcd}
\]
The square on the right commutes, because the restriction of $g^M_s(\varphi)_0$ to $X'(0)$ is $g_s \circ \varphi_0$ by definition. Both rows are fiber sequences (for the upper one, see \cref{lem:Mfib}), so this square induces a map from $M_{s+1}$ to $\Omega^{N'}X(s+1)$. We claim that this map is again~$\rho$. Indeed, by the proof of \cref{lem:Mfib}, a lift $\hat\varphi : M_{s+1}$ of $\varphi : M_s$ corresponds to null-homotopies of the maps $g^M_s(\varphi)_j$. The restriction of the one for $j = 0$ to $X'(0)$ is a null-homotopy of $g_s \circ \varphi_0$, and it corresponds to the lift $\hat\varphi_0 : X'(0) \to X(s+1)$ of~$\varphi_0$. Thus, the induced map sends $\hat\varphi$ to $\hat\varphi_0 = \rho(\hat\varphi)$.

It follows that on the first page, $\rho$ is given by the map on the right: it sends $x = (x_j)_j \in \pi_a(Y^M_s)$ to $\bar x_0 : S^{N'} \pto \Omega^aY_s$, regarded as an element of $\pi_{N'+a}(Y_s)$. Let $f = (f_j)_j$ be the family of $\A$-linear maps $f_j : B_{s+j} \to \Sigma^tB'_j$ that corresponds to~$x$ by~(a). Recall that the map $q'_0 : C'_0 \to Y'_0$ extends $g'_0 : X'(0) \to Y'_0$. If we restrict \eqref{eq:fi} for $j = 0$ to~$X'(0)$, we get $\bar x_0^*(\sigma^ab) = g_0'^*(f_0(b))$ for any $b \in B_s$, and thus
\[
\langle b, \rho(x)\rangle = \langle \sigma^ab, \bar x_0\rangle = \bar x_0^*(\sigma^ab) = g_0'^*(f_0(b)) = \varepsilon'(f_0(b))
\]
by \cref{lem:kronecker}(c). Under the isomorphisms of \cref{thm:E2}(a), this says that $\rho(x)$ is $\varepsilon' \circ f_0$.

\emph{The products.} The evaluation of maps of towers is compatible with the evaluation of maps on the cofibers: the square
\[
\begin{tikzcd}[column sep=3em, row sep=1.7em, ampersand replacement=\&]
M_s \wedge X'(j) \arrow[r] \arrow[d] \& X(s+j) \arrow[d, "g_{s+j}"] \\
Y^M_s \wedge C'_j \arrow[r] \& Y_{s+j}
\end{tikzcd}
\]
commutes by the construction of~$g^M_s$. We want to use the bottom row to compute the product on the first page.

However, this product is not defined with the homotopy groups of $Y^M_s$, $Y'_j$ and~$Y_{s+j}$, but with the relative homotopy groups $\pi_a(M_s, M_{s+1})$, $\pi_m(X'(j), X'(j+1))$ and $\pi_{a+m}(X(s+j), X(s+j+1))$ (see the proof of \cite[Thm.~3.26]{Mult}). Thus, we need maps of pairs, i.e.\ commutative squares
\[
\begin{tikzcd}[column sep=1.9em, row sep=1.7em, ampersand replacement=\&]
M_{s+1} \arrow[r] \arrow[d] \& \sgtn \arrow[d] \\
M_s \arrow[r, "g^M_s"'] \& Y^M_s
\end{tikzcd}
\qquad\quad
\begin{tikzcd}[column sep=1.9em, row sep=1.7em, ampersand replacement=\&]
X'(j+1) \arrow[r] \arrow[d] \& \sgtn \arrow[d] \\
X'(j) \arrow[r] \& C'_j
\end{tikzcd}
\qquad\quad
\begin{tikzcd}[column sep=1.9em, row sep=1.7em, ampersand replacement=\&]
X(s+j+1) \arrow[r] \arrow[d] \& \sgtn \arrow[d] \\
X(s+j) \arrow[r, "g_{s+j}"'] \& Y_{s+j}.
\end{tikzcd}
\]
The homotopies in these squares are null-homotopies of the composites from the upper left to the lower right corner. The first and the last square are pullbacks, and they induce the isomorphisms $\pi_a(M_s, M_{s+1}) \cong \pi_a(Y^M_s)$ and $\pi_{a+m}(X(s+j), X(s+j+1)) \cong \pi_{a+m}(Y_{s+j})$ that we have used to describe the first pages. The null-homotopies are compatible with the two pairings: this is how we defined $g^M_s$ on the cofibers, and how we identified $M_{s+1}$ with the fiber of~$g^M_s$ in \cref{lem:Mfib}. As the product of relative homotopy groups is natural with respect to maps of pairs \cite[Prop.~3.10]{Mult}, we can compute the product of $x \in \pi_a(Y^M_s)$ and $y \in \pi_m(Y'_j)$ in the bottom row, if we replace $y$ by its image $\bar y$ under
\[
\pi_m(Y'_j) \cong \pi_m(X'(j), X'(j+1)) \longrightarrow \pi_m(C'_j, \sgtn) = \pi_m(C'_j).
\]
Note that $(q'_j)_*(\bar y) = y$, because the second square, followed by the map $q'_j : C'_j \to Y'_j$, is the pullback square that defines $X'(j+1) :\equiv \fib(g'_j)$, and this square induces the isomorphism $\pi_m(X'(j), X'(j+1)) \cong \pi_m(Y'_j)$.

The product is the composite $S^a \wedge S^m \to Y^M_s \wedge C'_j \to Y_{s+j}$ of the smash product of $x$ and $\bar y$ with the evaluation \cite[Prop.~3.14]{Mult}. In other words, it is $(x_j)_*(\bar y) \in \pi_m(\Omega^aY_{s+j}) = \pi_{m+a}(Y_{s+j})$. For $b \in B_{s+j}$ we get, by \cref{lem:kronecker}(a) and~(c) and by \eqref{eq:fi},
\[
\langle b, x \cdot y\rangle = \langle \sigma^ab, (x_j)_*\bar y\rangle = \langle x_j^*\sigma^ab, \bar y\rangle = \langle q_j'^*(f_j(b)), \bar y\rangle = \langle f_j(b), y\rangle.
\]
Under the isomorphisms of \cref{thm:E2}(a), this says that $x \cdot y$ is $y \circ f_j$.
\end{proof}

\end{document}